\documentclass[11pt,a4paper,twoside]{article}
\usepackage[T1]{fontenc}
\usepackage{lmodern}
\usepackage[margin=25mm,headheight=14pt,headsep=13pt,footskip=28pt]{geometry}
\usepackage{amsmath,amssymb,amsthm}
\usepackage{microtype}
\usepackage{graphicx}
\graphicspath{{figures/}}
\usepackage{tikz}
\usepackage{fancyhdr}
\usepackage{needspace}
\definecolor{link}{rgb}{0.06,0.19,0.27}
\usepackage[colorlinks=true,linkcolor=link,citecolor=link,urlcolor=link,
 bookmarksnumbered=true,bookmarksopen=true,bookmarksopenlevel=1]{hyperref}
\hypersetup{pdftitle={Sharp stability thresholds for sinusoidal n-jets on the beta-plane},
 pdfauthor={Adrian Constantin, Zhiwu Lin, Hao Zhu},
 pdfsubject={Barotropic instability in a channel and comparison with spherical jets}}
\newtheorem{theorem}{Theorem}[section]
\newtheorem{lemma}[theorem]{Lemma}
\newtheorem{proposition}[theorem]{Proposition}
\newtheorem{corollary}[theorem]{Corollary}
\numberwithin{equation}{section}
\newcommand{\dd}{\mathrm d}
\newcommand{\B}{\mathcal B}
\newcommand{\E}{\mathcal E}
\newcommand{\C}{\mathcal C}
\newcommand{\ip}[2]{\langle #1,#2\rangle}
\newcommand{\kap}{\varkappa}
\newcommand{\eps}{\varepsilon}
\newcommand{\ran}{\operatorname{ran}}
\newcommand{\R}{\mathbb R}

\newcommand{\Bres}{B_{\rm resp}}
\newcommand{\sgn}{\operatorname{sgn}}

\allowdisplaybreaks[2]
\begin{document}
\thispagestyle{plain}
\begin{center}
{\LARGE\bfseries Sharp stability thresholds for sinusoidal\\[3pt]
$n$-jets on the $\beta$-plane\par}
\vspace{12pt}
{\large Adrian Constantin\textsuperscript{1}\qquad
 Zhiwu Lin\textsuperscript{2}\qquad
 Hao Zhu\textsuperscript{3}\par}
\vspace{6pt}
{\small
 \textsuperscript{1}Faculty of Mathematics, University of Vienna, Austria\\
 \textsuperscript{2}School of Mathematical Sciences, Fudan University, Shanghai, China\\
 \textsuperscript{3}School of Mathematics, Nanjing University, China\par}
\end{center}

\begin{abstract}
A universal variational principle governs the stability thresholds of sinusoidal \(n\)-jets in a \(\beta\)-plane channel and Legendre \(n\)-jets on the rotating sphere. The negative index of the linearized energy selects a weighted Sturm--Liouville eigenvalue whose infimum over exterior phase speeds gives the magnitude of each modal threshold.

Despite this universal structure, the two problems differ in four fundamental respects.
First, each global threshold on the sphere coincides with that of a particular Fourier mode. In the channel, every fixed wavenumber becomes stable before \(|\beta|\) reaches the Rayleigh--Kuo bound. Yet for \(|\beta|\) just below this bound, the unstable wavenumbers form \(n-1\) disjoint bands. For odd \(n\), the negative threshold on the sphere always exceeds the positive one in magnitude, whereas in the channel this ordering reverses as the wavenumber increases.
Second, for \(n\ge4\), two discrete eigenvalues collide outside the essential spectrum at both channel thresholds. On the sphere, both thresholds are edge contacts for even \(n\ge4\). For odd \(n\ge3\), the negative threshold is an edge contact and the positive one an exterior collision. The pattern reverses for long waves in the channel 3-jet.
Third, the 2-jet is always stable on the sphere but can be unstable on the \(\beta\)-plane. For \(n=2\) with either sign of \(\beta\) and for \(n=3\) with \(\beta>0\), instability in the channel arises through edge contact at or below a common normalized critical wavenumber and through an exterior collision above it.
Finally, the \(n\) channel extrema produce quadratic edge singularities. Matching at velocity zeros controls the curvature of exterior eigenvalue curves. By contrast, the spherical proof uses endpoint and quadratic form estimates in harmonic sectors and treats interior resonances, including trapped modes for some odd degrees.
\end{abstract}

\section{Introduction}\label{sec:intro}

Rayleigh's inflection-point criterion \cite{Rayleigh} gives a necessary
condition for exponential instability of an inviscid parallel flow.
For a zonal current $U(y)$ on the $\beta$-plane, Kuo's extension
\cite{Kuo} requires the meridional gradient of absolute vorticity,
$\beta-U''(y)$, to change sign. This condition is independent of the
wavelength of the perturbation. Which wavelengths can grow? For a
given wavelength, how strong must the current be for instability to
set in?

These questions arise naturally for alternating eastward and westward
jets. Rhines \cite{Rhines} studied how the planetary vorticity gradient
affects the transfer of energy to large scales. The formation of zonal
jets in barotropic turbulence was studied, for instance, in
\cite{SZS,VM}. Here we consider the stability of an established current.
In the channel simulations of Senior, Zhai, and Stevens \cite{SZS},
narrow eastward jets alternate with broader westward jets. Our sinusoidal
profile assigns the same width and peak speed to every jet. It retains
the repeated reversals of the current, so that a wave can travel at
the local fluid velocity at several distinct latitudes.
Balmforth and Piccolo~\cite{BP} studied the critical layers on either
side of a single jet at the onset of meandering.

For each positive zonal wavenumber we determine the full interval of
instability in $\beta$. The main difficulty is to rule out a return
to stability after the first growing mode appears. For a train of
$n$ jets, the linearized energy can have as many as $n-1$ negative
directions. Several neutral modes can account for these directions
simultaneously. We must therefore track their contributions throughout
the interval, including those of modes at the edge of the velocity
range.

The threshold formula has the same structure as for Legendre jets
on the rotating sphere \cite{CGLZ,CLZ}. In both geometries the
negative index of the energy selects a single eigenvalue of a weighted
Sturm--Liouville problem. Its infimum over exterior phase speeds gives
the magnitude of the modal threshold for each orientation of the
current. The geometry affects how instability begins. For even
$n\ge4$, two discrete eigenvalues collide outside the essential
spectrum in the channel, whereas on the sphere a discrete eigenvalue
reaches the edge of the essential spectrum. We compare the two
problems in Section~\ref{sec:comparison}.

Let $\alpha>0$ denote the zonal wavenumber. For $n\ge3$, the unstable
region in the $(\alpha,\beta)$ half-plane consists of overlapping
lobes arranged in layers (Figure~\ref{diag:figstretched}). The region
is connected and contractible, yet its horizontal sections split into
exactly $n-1$ disjoint bands as $|\beta|$ approaches the Rayleigh--Kuo
bound from below. We describe how the stable gaps open and how the
allowed Fourier modes of a periodic channel sample the bands.

\subsection{The channel problem}

Let $x$ and $y$ denote the zonal and meridional coordinates and
$\tau$ the time. The channel walls lie at $y=\pm d$, where $d>0$.
Let $\vec u=(u_1,u_2)$ denote the fluid velocity, with zonal component
$u_1$ and meridional component $u_2$.
The inviscid barotropic vorticity equation on the $\beta$-plane~\cite{Pedlosky} is
\begin{equation}\label{beta:eq}
 (\partial_\tau+\vec u\cdot\nabla)(\omega_{\rm tot}+\beta y)=0,
 \qquad \nabla\cdot\vec u=0,\qquad
 \omega_{\rm tot}=\partial_x u_2-\partial_y u_1 .
\end{equation}
Here $\beta$ is the meridional derivative of the Coriolis parameter,
and impermeability requires $u_2=0$ at both walls. We consider the
steady flow $(U(y),0)$ with
\begin{equation}\label{profile}
 U(y)=\sin(k_n(y+d)),\qquad k_n=\frac{n\pi}{2d},\qquad
 \kappa=k_n^2,\qquad n\in\mathbb N,\quad n\ge2 .
\end{equation}
Each half-period represents one jet. We normalize the peak speed to
one and allow both signs of $\beta$ to account for the two orientations
of the current relative to the planetary vorticity gradient.

Write the perturbation velocity as $(\partial_y\psi,-\partial_x\psi)$.
For a zonal wavenumber $\alpha>0$, define $D_\alpha=-\partial_y^2+\alpha^2$
on $H^2(-d,d)\cap H^1_0(-d,d)$. If $\psi_{\rm ph}$ denotes the corresponding
Fourier coefficient of the stream function, then the vorticity coefficient
$\omega=D_\alpha\psi_{\rm ph}\in L^2(-d,d)$ satisfies
\begin{equation}\label{evolution}
 \partial_\tau\omega=-i\alpha\big[U-(\beta+\kappa U)D_\alpha^{-1}\big]\omega .
\end{equation}
Here we have used $U''=-\kappa U$. For every nonzero Fourier mode,
impermeability forces the stream function to vanish at both walls.
A normal mode proportional to $e^{i\alpha(x-c_{\rm ph}\tau)}$ satisfies
the Rayleigh--Kuo equation
\begin{equation}\label{physical}
 (U-c_{\rm ph})(-\psi_{\rm ph}''+\alpha^2\psi_{\rm ph})=(\beta+\kappa U)\psi_{\rm ph},
 \qquad \psi_{\rm ph}(-d)=\psi_{\rm ph}(d)=0 .
\end{equation}
The mode grows exponentially if $\operatorname{Im}c_{\rm ph}>0$.
We call the Fourier block spectrally stable if the spectrum of the
generator in \eqref{evolution} lies on the imaginary axis. This
definition allows Jordan blocks at neutral eigenvalues. We write
$N_{\rm grow}$ for the number of growing eigenvalues, counted with
algebraic multiplicity.
For results on linear inviscid damping, see Wei, Zhang, and
Zhao~\cite{WZZhao} for periodic Kolmogorov flow and Wei, Zhang, and
Zhu~\cite{WZZhu} for shear flows on the $\beta$-plane.

For the profile \eqref{profile}, the Rayleigh--Kuo condition reduces
to $|\beta|<\kappa$. At the distinguished speed $c_*=-\beta/\kappa$,
the quotient in the Rayleigh--Kuo equation simplifies to
\[
                 \frac{\beta-U''}{U-c_*}=\kappa
\]
by continuous extension across the zeros of the denominator.
At $c_*$ the operator on stream functions is $D_\alpha-\kappa I$.
Thus $c_*$ is an eigenvalue precisely when this operator has a
nontrivial kernel. To count its strictly negative eigenvalues, set
\begin{equation}\label{active}
 A=\frac{\alpha^2}{\kappa},\qquad
 N=N_\alpha=\#\{j\ge1:A+j^2/n^2<1\}.
\end{equation}
We call a wavenumber \emph{active} if $N\ge1$, or equivalently if
$0<A<1-n^{-2}$. The strict inequality in \eqref{active} excludes
the zero eigenvalue at each wavenumber where the index changes.

\subsection{Main results}

For $s>1$ and $V_0=U$ or $-U$, let
$\mu_1(s;V_0)<\mu_2(s;V_0)<\cdots$ denote the eigenvalues of
\begin{equation}\label{weighted}
 -\big((s+V_0)^2w'\big)'+\alpha^2(s+V_0)^2w
       =\mu(s+V_0)w,\qquad w(-d)=w(d)=0 .
\end{equation}
We suppress the dependence on $\alpha$. Both weights are strictly
positive, so \eqref{weighted} is a regular Sturm--Liouville problem.
Its spectral parameter is the Coriolis gradient for the chosen
orientation of the current.

\begin{theorem}[Signed thresholds at fixed wavenumber]\label{thm:threshold}
If $A\ge1-n^{-2}$, the block is spectrally stable for every real $\beta$.
If $0<A<1-n^{-2}$, define
\begin{equation}\label{physicalB}
 {\quad \beta_{\rm cr}^-=-\inf_{s>1}\mu_N(s;-U),\qquad
              \beta_{\rm cr}^+=\inf_{s>1}\mu_N(s;U).\quad}
\end{equation}
Then $-\kappa<\beta_{\rm cr}^-<0<\beta_{\rm cr}^+<\kappa$.
Growth occurs exactly for $\beta_{\rm cr}^-<\beta<\beta_{\rm cr}^+$.
Both endpoints and the two exterior half-lines are spectrally stable.
For even $n$ one has $\beta_{\rm cr}^-=-\beta_{\rm cr}^+$.
\end{theorem}

Thus the index $N$ in \eqref{active} selects the only eigenvalue
needed to compute either threshold. To express the result in terms
of the current amplitude, consider the dimensional velocity $M U$,
$M>0$, at a fixed positive planetary gradient $\beta_0$. Dividing the mode
equation by $M$ replaces $\beta$ by $\beta_0/M$ and rescales the
phase speed by $1/M$. For $-M U$ we also reverse the sign of the
gradient and reflect the phase speed across the imaginary axis.
For an active wavenumber the critical amplitudes are therefore
\[
 M_{\rm cr}(U)=\frac{\beta_0}{\beta_{\rm cr}^+},\qquad
 M_{\rm cr}(-U)=\frac{\beta_0}{|\beta_{\rm cr}^-|}.
\]
For either orientation, growth occurs precisely when the amplitude
exceeds its critical value. Both critical amplitudes lie strictly
above the Rayleigh--Kuo bound $\beta_0/\kappa$.

We now fix $\beta$ and vary $\alpha$. Let $\xi_j(\beta,c)$ denote
the $j$th Dirichlet eigenvalue on $(-d,d)$ of the operator
\[
             -\partial_y^2-\frac{\beta+\kappa U}{U-c},
             \qquad c\in\mathbb R,\quad |c|>1 .
\]
Set $[z]_+=\max\{z,0\}$ and
\begin{equation}\label{bandends}
 L_j(\beta)=\sup_{|c|>1}[-\xi_j(\beta,c)]_+\in[0,+\infty],
 \qquad R_j=\kappa-\left(\frac{j\pi}{2d}\right)^2 .
\end{equation}
In particular, $R_n=0$. We call $(L_j,R_j)$ the band of label $j$
and count overlapping bands separately. We regard $(L_j,R_j)$ as
empty whenever $L_j\ge R_j$, including the case $L_j=+\infty$.

\begin{theorem}[Instability bands at fixed $\beta$]\label{cor:bands}
The set of unstable squared wavenumbers is
\begin{equation}\label{bands}
 {\qquad \{\alpha^2:\alpha>0,\ N_{\rm grow}>0\}
       =\bigcup_{j=1}^{n-1}(L_j(\beta),R_j).\qquad}
\end{equation}
For even $n$ the algebraic count equals the number of bands
containing $\alpha^2$. More precisely,
\[
 N_{\rm grow}(\alpha,\beta)=
 \sum_{j=1}^{n-1}\mathbf 1_{\{L_j(\beta)<\alpha^2<R_j\}}.
\]
For either parity $N_{\rm grow}(\alpha,0)=N_\alpha$.
\end{theorem}

The right endpoints are the squared wavenumbers at which $N$
changes and are independent of $\beta$. A wave
at the endpoint of one band can still grow if it lies inside
another band. The next corollary describes how the bands separate
as the magnitude of the gradient approaches the Rayleigh--Kuo bound.

\begin{corollary}[Separation of bands and jumps of the thresholds]\label{cor:jumps}
For $|\beta|<\kappa$ and $1\le j<n$,
\begin{equation}\label{width}
 0\le L_j(\beta)\le
 \big[R_j-\tfrac12(\kappa-|\beta|)\big]_+,\qquad
 \lim_{|\beta|\uparrow\kappa} L_j(\beta)=R_j .
\end{equation}
At $\beta=0$ the unstable set in \eqref{bands} is $(0,R_1)$.
For $|\beta|$ sufficiently close to $\kappa$ from below it has
exactly $n-1$ connected components.

As functions of $\alpha^2$, both magnitudes $|\beta_{\rm cr}^\pm|$
are strictly increasing and locally Lipschitz on each interval
$R_{j+1}<\alpha^2<R_j$. There
\begin{equation}\label{jumpleft}
 0<\kappa-|\beta_{\rm cr}^\pm|\le 2(R_j-\alpha^2).
\end{equation}
At $\alpha^2=R_j$, $2\le j<n$, each magnitude drops from its left limit
$\kappa$ to a strictly smaller value and is continuous from the right.
\end{corollary}

When the zonal wavenumber varies continuously, the Rayleigh--Kuo
condition is therefore sufficient for the existence of \emph{some}
growing wave. A fixed zonal period $L_x$ restricts the wavenumbers
to $2\pi m/L_x$, $m=1,2,\ldots$, of which only finitely many are
active. As $|\beta|$ approaches $\kappa$ from below, every mode of
this period becomes stable even though the continuous problem still
has $n-1$ disjoint instability bands.

How does instability first arise as the magnitude of the gradient
decreases from the stable side? Write $\sigma=+1$ for positive
gradients and $\sigma=-1$ for negative gradients. In the corresponding
infimum in \eqref{physicalB}, the physical phase speed is
$c_{\rm ph}=-\sigma s$. We call a real speed \emph{exterior} if
$|c_{\rm ph}|>1$. At a \emph{quadratic collision}, two simple exterior
modes of opposite energy signs coalesce at a double contact. On the
unstable side their speeds form a nonreal conjugate pair, exactly
one of which gives growth at the prescribed positive wavenumber.
We define the energy form in Section~\ref{sec:variational}.

\begin{theorem}[Onset of instability]\label{thm:onset}
Fix an active wavenumber. For $n\ge4$ in either orientation, and
for $n=3$ with $\sigma=-1$, the infimum in \eqref{physicalB} is
attained at a unique $s>1$. Instability begins through a quadratic
collision.

For $n=2$ in either orientation and for $n=3$ with $\sigma=+1$,
the same constant $A_*\in(0,1/4)$ separates two regimes.
\begin{itemize}
\item If $0<A\le A_*$, the infimum is approached only as
$s\downarrow1$. The growing speeds converge to the edge
$c_{\rm ph}=-\sigma$ at the threshold. The edge eigenspace has
dimension one for $n=2$ and two for $n=3$. Its energy is negative
definite for $A<A_*$ and vanishes identically at $A=A_*$.
\item If $A>A_*$, the infimum is attained at a unique $s>1$
and instability begins through a quadratic collision.
\end{itemize}
The constant is characterized by \eqref{on:critical} and has
numerical value $A_*\simeq0.0600594821$.
\end{theorem}

At a collision, the phase speed lies strictly outside the range of
the fluid velocity. At the velocity edge, the leading coefficient
in \eqref{physical} has quadratic zeros at one or more jet centers.
The two threshold arcs nevertheless meet with a common first
derivative. Proposition~\ref{diag:regularity} describes the regularity
of the boundary at this transition.

\subsection{Comparison with jets on the rotating sphere}\label{sec:comparison}

\paragraph{A universal threshold formula.}
On the unit sphere, let $z=\sin\theta$, where $\theta$ is the
latitude. Throughout this comparison, $\omega$ denotes the signed
rotation rate. For $n\ge3$ we adopt the normalization of the
companion paper \cite{CLZ},
\begin{equation}\label{cmp:sphere}
 K_n=n(n+1),\qquad
 \Psi_n(z)=-\frac{\sqrt{2n+1}}{K_n}P_n(z),\qquad
 W_n(z)=\Psi_n'(z),\qquad P_n(1)=1 ,
\end{equation}
where $P_n$ is the Legendre polynomial of degree $n$.
We take $W_n$ to be positive westward. The phase-speed equation
involves the eastward angular velocity $-W_n$, whose range is the
essential spectrum in the phase-speed variable. Write
\[
 M_n=\frac{\sqrt{2n+1}}2,\qquad b_n=\max W_n,\qquad
 \ran W_n=[-M_n,b_n].
\]
Thus $b_n=M_n$ for even $n$ and $b_n<M_n$ for odd $n\ge3$.
The analogue of $\beta+\kappa U$ on the sphere is the gradient
$2\omega-K_nW_n$ of absolute vorticity with respect to $z$.

For a positive longitudinal Fourier order $k$, the coefficient of
the energy form in harmonic degree $\ell\ge k$ is
$K_n^{-1}-[\ell(\ell+1)]^{-1}$. It is negative precisely in
degrees $k,\ldots,n-1$ when $k<n$ and vanishes in degree $n$
whenever that degree is present. Thus for $k<n$ the negative index
$n-k$ plays the role of $N_\alpha$ in \eqref{active}.
Every order $k\ge n$ is spectrally stable for all $\omega$, just
as every wavenumber $\alpha\ge\sqrt{R_1}$ is stable for all $\beta$.
The zonal order $k=0$ is stationary.

To compare the two eigenvalue problems, set $\sigma=\pm1$,
$V=\sigma W_n$, $e_\sigma=\max V$, $r>e_\sigma$,
$D=r-V$ and $p(z)=1-z^2$. The corresponding exterior speed in the
laboratory frame is $-\sigma r$. Let $\nu_{j,k}(r;V)$ denote the
eigenvalues, in increasing order, of
\begin{equation}\label{cmp:pencil}
 -\big(p^2D^2w'\big)' +(k^2-1)D^2w
             =2(\nu-r)pD w,\qquad -1<z<1 .
\end{equation}
We require $\Phi=\sqrt p\,D w$ to have finite spherical Dirichlet
integral and square-integrable vorticity, that is,
\[
 \int_{-1}^1\left(p|\Phi'|^2+\frac{k^2}{p}|\Phi|^2\right)\dd z<\infty,
 \qquad
 \Delta_k\Phi=(p\Phi')'-\frac{k^2}{p}\Phi\in L^2(-1,1).
\]
These conditions at the poles replace the wall conditions in
\eqref{weighted}. To derive the weights, we start from the
spherical Rayleigh equation at this speed,
\[
 -D\Delta_k\Phi=(2\sigma\omega-K_nV)\Phi .
\]
Set $g=\sqrt p\,D$. Since $(pV)''=-K_nV$, we have
$-\Delta_1 g=\sqrt p\,(2r-K_nV)$. Substituting $\Phi=gw$ and using
\[
 -g\Delta_k(gw)=-(pg^2w')'-g(\Delta_1g)w
                   +(k^2-1)g^2w/p
\]
gives \eqref{cmp:pencil} with $\nu=\sigma\omega$.
In the channel the corresponding substitution is
$\psi_{\rm ph}=(s+\sigma U)w$ at $c_{\rm ph}=-\sigma s$.
The identity $U''=-\kappa U$ cancels the shear term, yielding
\eqref{weighted} with $V_0=\sigma U$ and $\mu=\sigma\beta$.

The spherical 3-jet was studied in \cite{CGLZ}. The companion
paper \cite[Theorem~1.1, Remark~1.2 and Proposition~2.1]{CLZ}
gives the general formula and its specialization to degree three.
With the sign convention of \eqref{physicalB}, the two modal
thresholds take the following form.
\begin{equation}\label{cmp:thresholds}
 \begin{aligned}
 \sigma\beta_{\rm cr}^{\sigma}(\alpha)
   &=\inf_{s>1}\mu_{N_\alpha}(s;\sigma U),
     &&0<\alpha<\sqrt{R_1},\\
 \sigma\omega_k^{\sigma}(n)
   &=\inf_{r>e_\sigma}\nu_{n-k,k}(r;\sigma W_n),
     &&1\le k<n .
 \end{aligned}
\end{equation}
In both problems the negative index selects the last eigenvalue needed to
account for all negative directions. The magnitude of the threshold is the
infimum of this single eigenvalue over the exterior speeds in the given
orientation. The same dependence on the negative index in both geometries
suggests that this principle may extend to other jet profiles.

\paragraph{From a Fourier mode to the whole flow.}
On the sphere, the thresholds in the full space of mean-zero
vorticities are
\begin{equation}\label{cmp:global}
 \sigma\omega_{\rm cr}^{\sigma}(n)
     =\max_{1\le k<n}\sigma\omega_k^{\sigma}(n),\qquad
 0<\sigma\omega_{\rm cr}^{\sigma}(n)<\tfrac12 K_ne_\sigma .
\end{equation}
A growing perturbation exists precisely when
$\omega_{\rm cr}^-(n)<\omega<\omega_{\rm cr}^+(n)$.
The order of a growing mode may vary with $\omega$. The spherical
one- and 2-jets are stable at every rotation rate
\cite[Remark~1.2(iii)]{CLZ}. The two geometries thus differ
already for two jets.

In the channel, Theorem~\ref{thm:threshold} determines the full
instability interval for \emph{each} active wavenumber. For a zonal
period $L_x$, set $\alpha_m=2\pi m/L_x$ and
$\mathcal I=\{m\ge1:\alpha_m^2<R_1\}$. If $\mathcal I$ is nonempty,
the thresholds for the periodic channel satisfy
\begin{equation}\label{cmp:periodic}
 \sigma\beta_{{\rm cr},L_x}^{\sigma}
   =\max_{m\in\mathcal I}\sigma\beta_{\rm cr}^{\sigma}(\alpha_m)
   <\kappa .
\end{equation}
Indeed, the finitely many modal instability intervals all contain
zero. Their union is therefore an open interval, and the flow is
stable at both endpoints. If $\mathcal I$ is empty, the channel is
stable for every $\beta$.

These stability conclusions hold for the full periodic $L^2$ vorticity
operator. The zero Fourier component of vorticity is stationary,
since incompressibility and the wall conditions force the mean
meridional velocity to vanish. When reconstructing velocity we fix
the total zonal flux to determine the constant horizontal component.
For $m\in\mathbb Z\setminus\{0\}$, write the generator in
\eqref{evolution} as $G_m=-i\alpha_m U+K_m$. Then
\[
 K_m=i\alpha_m(\beta+\kappa U)D_{|\alpha_m|}^{-1},\qquad
 \|K_m\|\le\frac{|\alpha_m|(|\beta|+\kappa)}
                    {\alpha_m^2+(\pi/(2d))^2}\longrightarrow0
 \quad (|m|\to\infty).
\]
For $\Re\lambda\ne0$ the multiplication resolvents have norm at
most $1/|\Re\lambda|$. A Neumann series therefore bounds
$\|(\lambda-G_m)^{-1}\|$ by $2/|\Re\lambda|$ for all sufficiently
large $|m|$. If all blocks are stable, the remaining finitely many
resolvents are bounded as well. Set $G_0=0$. For every square-summable
sequence $(f_m)$ in $L^2(-d,d)$, both $z_m=(\lambda-G_m)^{-1}f_m$
and $G_m z_m=\lambda z_m-f_m$ are square summable. This gives a
bounded inverse on the direct sum with its natural domain.

Thus, whenever there are active modes, each sharp threshold lies
strictly inside the corresponding sign-change bound on both the
sphere and the periodic channel.
When $\alpha$ varies continuously, \eqref{jumpleft} gives
\[
 \sup_{0<\alpha<\sqrt{R_1}}\sigma\beta_{\rm cr}^{\sigma}(\alpha)
 =\lim_{\alpha\uparrow\sqrt{R_1}}
      \sigma\beta_{\rm cr}^{\sigma}(\alpha)=\kappa .
\]
No single wavenumber attains this supremum.

\paragraph{Which orientation is more stable?}
On the $\beta$-plane, as on the sphere, reflection interchanges
the two orientations for even $n$.
Consequently, in each geometry the thresholds have equal magnitude
whenever they exist. For odd $n=2p+1\ge3$, the ordering in the
channel \emph{reverses} as the wavenumber increases. More precisely,
\begin{equation}\label{cmp:order}
 \begin{aligned}
 \beta_{\rm cr}^+(\alpha)&<|\beta_{\rm cr}^-(\alpha)|
   &&\text{if }0<\alpha^2<R_{p+1} &&(N_\alpha>p),\\
 \beta_{\rm cr}^+(\alpha)&>|\beta_{\rm cr}^-(\alpha)|
   &&\text{if }R_{p+1}\le\alpha^2<R_1 &&(N_\alpha\le p).
 \end{aligned}
\end{equation}
The reversal occurs at a jump in both thresholds. We prove
\eqref{cmp:order} by comparing the two interface matrices in
\hyperref[sec:odd-order-proof]{Section~\ref*{sec:loss}}.
Both orderings also occur for the full periodic problem. To see
this, choose two periods for which $\alpha_1^2/\kappa$ equals
$1/4$ and $3/4$, respectively. In each case only $m=1$ is active, and
\[
 \tfrac14<1-\frac{(p+1)^2}{(2p+1)^2}<\tfrac34
             <1-\frac{1}{(2p+1)^2}.
\]
For the first period, $|\beta_{{\rm cr},L_x}^-|$ is the larger
magnitude. For the second, $\beta_{{\rm cr},L_x}^+$ is larger.
At a fixed positive planetary gradient, the critical amplitude
for $U$ is therefore greater than that for $-U$ in the first
channel and smaller in the second.

On the sphere, for every odd $n\ge3$ the magnitude of the negative
threshold exceeds even the positive Rayleigh bound,
\begin{equation}\label{cmp:sphere-order}
 |\omega_{\rm cr}^-(n)|>\tfrac12 K_n b_n>\omega_{\rm cr}^+(n).
\end{equation}
Indeed, for odd $n\ge5$, the estimates in
\cite[Proposition~6.1 and (8.18)]{CLZ} give $b_n\le M_n/2$ and
\[
 |\omega_{\rm cr}^-(n)|\ge|\omega_{n-1}^-(n)|
       >\tfrac12 K_n M_n-n(M_n+b_n).
\]
Subtracting $K_nb_n/2$ from the right-hand side gives
\[
 \frac n2\big((n-1)M_n-(n+3)b_n\big)
       \ge\frac{n(n-5)}4 M_n\ge0 .
\]
For $n=3$ one has $b_3=\sqrt7/8$ and
$|\omega_{\rm cr}^-(3)|=33\sqrt7/16>6b_3$.
The second inequality in \eqref{cmp:sphere-order} follows from
\eqref{cmp:global}. To apply \cite{CGLZ}, we must account for
the factor $-\sqrt7/24$ relating $\Psi_3$ in \eqref{cmp:sphere}
to the stream function $2P_3$ used there. This factor reverses the
signs of the rotation rates \cite[Section~2.1]{CLZ}.
For example, the five-jet has $M_5=\sqrt{11}/2$ and
$b_5=\sqrt{11}/12$. The estimates just proved yield
\[
 \omega_{\rm cr}^-(5)<-\frac{55\sqrt{11}}{12}<-10,\qquad
 \omega_{\rm cr}^+(5)<\frac{5\sqrt{11}}4<10 .
\]
Thus the same five-jet is unstable at $\omega=-10$ and spectrally
stable at $\omega=10$ \cite[Section~1.2]{CLZ}.

\paragraph{How instability begins.}
Starting in the stable regime, decrease $|\beta|$ or $|\omega|$
while keeping the sign fixed. At an \emph{edge contact}, a
discrete eigenvalue reaches an endpoint of the essential spectrum.
At an \emph{exterior collision}, two discrete eigenvalues of
opposite energy meet outside the essential spectrum, and their
phase speeds leave the real axis as a conjugate pair.
Table~\ref{tab:cmp-onset} compares the channel classification in
Theorem~\ref{thm:onset} with the spherical results
\cite{CGLZ,CLZ}. The spherical entries refer to orders that attain
the maximum in \eqref{cmp:global}.

\begin{table}[!htb]
\centering
\caption{Onset of instability at the two signed thresholds.
In the channel, $A=\alpha^2/\kappa$ lies in the active range and
$A_*\simeq0.0600594821$. The signs are those of $\beta$ in the
channel and of $\omega$ on the sphere, with the normalization
in \eqref{cmp:sphere}.}
\label{tab:cmp-onset}
\medskip
\small
\renewcommand{\arraystretch}{1.2}
\begin{tabular*}{\linewidth}{@{\extracolsep{\fill}}llll@{}}
\hline
Geometry & Degree and wavenumber & Negative threshold & Positive threshold\\
\hline
$\beta$-plane & $n=2,\quad 0<A\le A_*$ & Edge contact & Edge contact\\
 & $n=2,\quad A>A_*$ & Exterior collision & Exterior collision\\
 & $n=3,\quad 0<A\le A_*$ & Exterior collision & Edge contact\\
 & $n=3,\quad A>A_*$ & Exterior collision & Exterior collision\\
 & $n\ge4$ & Exterior collision & Exterior collision\\
\hline
Sphere & Even $n\ge4$ & Edge contact & Edge contact\\
 & Odd $n\ge3$ & Edge contact & Exterior collision\\
\hline
\end{tabular*}
\end{table}

The location of the infimum in \eqref{cmp:thresholds} distinguishes
the two mechanisms. At an edge contact, every minimizing sequence
approaches the endpoint of the exterior speed interval. The
eigenvalue curve is continuous and tends to infinity with the speed
magnitude. In the channel this follows from Proposition~\ref{prop:var},
and on the sphere the growth follows from $\nu_{j,k}\ge r$ in
\eqref{cmp:pencil}. Thus every level just above the infimum
intersects the curve. As the level decreases to the infimum, the
corresponding speeds approach the edge. In the channel,
$s\downarrow1$ and $c_{\rm ph}\to-\sigma$. At edge onset there is one edge mode for $n=2$.
For $n=3$ at the positive threshold, edge onset gives two such modes,
one in each reflection class. At a spherical edge contact,
$r\downarrow M_n$ and the speed tends to $-\sigma M_n$
\cite[Remark~1.2]{CLZ}.

At a channel collision, set $b=|\beta|/\kappa$ and
$b_N(s)=\mu_N(s;\sigma U)/\kappa$. Write $B=b_N(s_*)$ for the
minimum, attained at the unique minimizer $s_*>1$. On the unstable
side, the local equation $b_N(s)=b$ gives the expansion
\[
 \operatorname{Im}c_{\rm ph}
     =\sqrt{\frac{2(B-b)}{b_N''(s_*)}}+O(B-b)
       \qquad (b\uparrow B).
\]
Just beyond the collision there is a single growing mode. At the threshold the
double eigenvalue has a Jordan chain of length two
(Lemma~\ref{lem:contact} and Section~\ref{sec:onset}).
The same square-root law and Jordan chain occur at the positive
spherical threshold for odd $n\ge5$. In fact, the infimum is
attained at a unique $r_*>b_n$ for each order $1\le k<n$ at its
own positive threshold \cite[Theorem~H.1]{CLZ}. For the spherical
3-jet, the negative threshold corresponds to an edge contact
in order one and the positive threshold to a collision in order
two \cite{CGLZ,CLZ}. Thus for three jets and $0<A\le A_*$,
the two signs exchange roles as we pass from the channel to the sphere.

\begin{figure}[p]
 \centering
 \includegraphics[width=\linewidth]{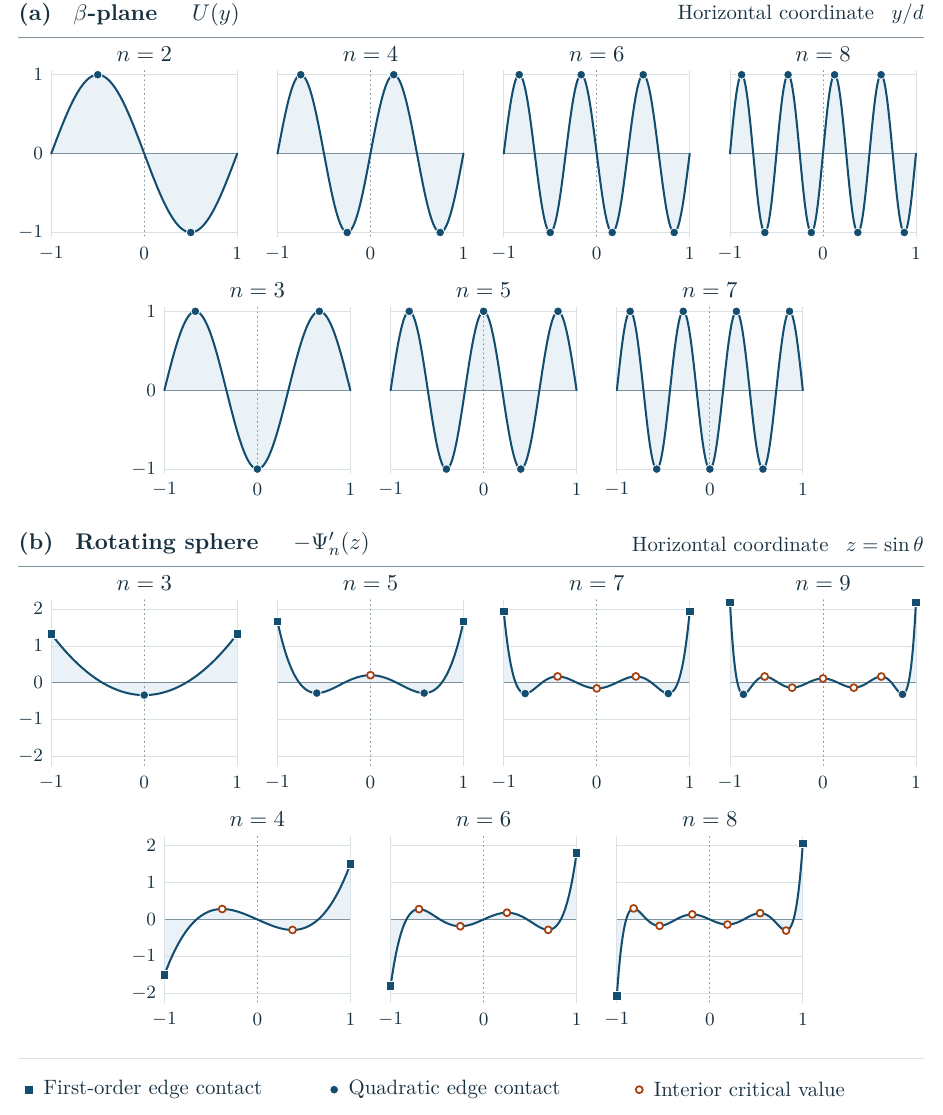}
 \caption{Velocity profiles on the $\beta$-plane ($2\le n\le8$)
 and on the sphere ($3\le n\le9$). The spherical profiles show the
 eastward angular velocity $-W_n=-\Psi_n'$, whose range is the
 essential spectrum in the phase-speed variable. The tangential
 velocity includes an additional factor $\sqrt{1-z^2}$. Each family
 has a common vertical scale. Filled symbols indicate where the
 velocity attains either endpoint of its range. Squares and disks
 denote simple and double zeros, respectively, of the difference
 between the velocity and that endpoint. Open circles mark extrema
 whose values lie strictly inside the range. For the spherical
 seven-jet, the two off-equatorial open circles bound the interval
 supporting a trapped mode of order two.}
 \label{fig:profiles}
\end{figure}

\paragraph{The velocity profiles and their singularities.}
Figure~\ref{fig:profiles} shows the velocities that enter the
phase-speed equations. A critical point in the interior of the
spatial domain need not have a critical \emph{value} in the interior
of the velocity range. In the channel, all $n$ jet centers lie
strictly between the walls, yet $U$ attains an endpoint of its
range at each center. Indeed, for $0\le j<n$,
\[
 y_j=-d+\frac{(2j+1)d}{n},\qquad U'(y_j)=0,\qquad
 U(y_j+h)=(-1)^j\left(1-\tfrac12\kappa h^2+O(h^4)\right).
\]
These are all the critical points. Hence $U-1$ has
$\lceil n/2\rceil$ quadratic zeros and $U+1$ has
$\lfloor n/2\rfloor$ quadratic zeros. The pattern in the channel
profiles thus holds for arbitrary $n$. For a single half-period
($n=1$), the only critical point is a quadratic maximum.

On the sphere, the order of a zero is measured in $z=\sin\theta$.
The differentiated Legendre equation gives
\[
 (1-z^2)W_n''-4zW_n'+(K_n-2)W_n=0,\qquad
 |W_n'(\pm1)|=\tfrac14(K_n-2)M_n .
\]
Thus, if the velocity attains an endpoint of its range at a pole,
the corresponding zero is simple. At an interior critical point,
uniqueness for this equation implies that $W_n$ cannot vanish,
so $W_n''\ne0$. To order the extrema, we use the identity
\cite[Lemma~3.1 and Proposition~6.1]{CLZ}
\[
 \frac{\dd}{\dd z}\left(W_n^2+
          \frac{1-z^2}{K_n-2}(W_n')^2\right)
       =\frac{6z}{K_n-2}(W_n')^2 .
\]
The expression in parentheses equals $W_n^2$ at every critical
point and at the poles. Thus successive extrema increase in
absolute value from the equator towards either pole.

For even $n\ge4$, $W_n$ is odd and attains the two endpoints of its range
at opposite poles. At each pole the difference between the velocity and
its endpoint value has a simple zero. The values at all $n-2$ interior
critical points lie strictly inside the range. For odd $n\ge5$, $W_n$ is
even and attains its minimum $-M_n$ at both poles. It attains its maximum
$b_n$ at precisely two latitudes $z=\pm z_*$, where $z_*$ is the largest
zero of $P_n''$. Thus the minimum gives two simple zeros and the maximum
two quadratic zeros, independently of $n$. The remaining $n-4$ critical
points have values strictly inside the range. For $n=3$,
$W_3(z)=\sqrt7(1-5z^2)/8$ has a single quadratic maximum at the equator.

\paragraph{Consequences for the proofs.}
In the channel, every crossing of an interior velocity level is
simple. For $|\beta|<\kappa$ and $c_{\rm ph}\in(-1,1)$ with
$c_{\rm ph}\ne c_*$, square-integrable vorticity forces the stream
function to vanish at every crossing. Positivity of the quadratic
form on one side implies that the stream function vanishes
throughout that side. The zero Cauchy data then propagate across
the crossing (Section~\ref{sec:reals}). At $c_*$ the apparent
singularity cancels. When $\alpha^2=R_j$, the resulting Dirichlet
mode lies in the energy kernel and has no generalized extension.
Thus no interior resonant neutral mode contributes to the index.

At an endpoint of the channel velocity range, the quadratic zeros
split the limiting problem into intervals whose number grows
with $n$. The inverse-square singularity at a jet center allows a
mode to be supported on a single interval. We must determine
which limiting solutions have square-integrable vorticity,
compute their energy signs and identify the exterior eigenvalue
labels they replace (Section~\ref{sec:edge}). Counting both a
limiting mode and its exterior continuation would change the
stability conclusion.

On the sphere, interior resonances include degree-$n$ harmonics and
rotational modes of order one. For odd $n$, two symmetric double
zeros at an interior velocity level may also support a mode trapped
between the corresponding critical latitudes. The stream function
and its first derivative vanish at both latitudes, so the mode
extends by zero whenever its vorticity is square integrable.
There are $(n-5)/2$ candidate pairs for odd $n\ge5$. The five-jet
has none, whereas the seven-jet admits a trapped mode of order two
\cite[Theorems~3.7 and~6.4 and Proposition~6.3]{CLZ}.

\paragraph{A common local integrability test.}
Although the quadratic zeros occur at different velocity levels
in the two problems, the same exponent determines whether a
solution on a single interval extends by zero to an admissible mode.
For a channel edge mode, let $b=|\beta|/\kappa<1$ and denote by
$x$ the distance from a zero of $1+\sigma U$ in the coordinate
$t=k_n(y+d)$. Since $1+\sigma U=x^2/2+O(x^4)$, the stream function
satisfies the local equation
\[
 -f''+\left(\frac{2(1-b)}{x^2}+O(1)\right)f=0 .
\]
The regular solution has leading term proportional to $x^\rho$,
where $\rho(\rho-1)=2(1-b)$ and $\rho>1$. Thus $f''\in L^2$ near
the cut precisely when $\rho>3/2$, equivalently $b<5/8$.

On the sphere, take a pair $\pm a$ of interior critical latitudes
with common speed $c_a=-W_n(a)$. Set $h=W_n+c_a$ and
$C_a=(K_n-2)|c_a|$, and let $\epsilon_a$ denote the constant sign
of $h$ on $(-a,a)$. The component problem in
\cite[(6.7)--(6.8) and Lemma~6.2]{CLZ} takes the form
\[
 -(p^2h^2G')'+(k^2-1)h^2G=\lambda p|h|G,\qquad
 \omega=-c_a-\tfrac12\epsilon_a\lambda .
\]
For a positive eigenvalue $\lambda$ of this problem, the candidate
stream function for a trapped mode is $\Phi=\sqrt p\,hG$ on
$(-a,a)$ and zero elsewhere. At either cut, set $x=a-|z|$.
The differentiated Legendre equation gives $p|h|=C_ax^2/2+O(x^3)$.
Substituting the leading power $x^{\rho-2}$ for $G$ then gives
\[
 (\rho-2)(\rho+1)=-2\lambda/C_a,\qquad
 \rho(\rho-1)=2(1-\lambda/C_a).
\]
Every such eigenvalue lies below $9C_a/8$, and the integrability
condition $\int_{-a}^a p|h||G|^2\,\dd z<\infty$ selects the larger
root $\rho>1/2$. The reconstructed stream function $\Phi$ has
leading power $x^\rho$. Its extension by zero has square-integrable
vorticity if and only if $\rho>3/2$. At $\rho=3/2$ the squared
norm diverges logarithmically. At $\rho=1$ the leading term has
zero second derivative inside the interval, but the jump in the
first derivative produces a point mass at the cut. The spherical
condition $\lambda/C_a<5/8$ thus corresponds to the channel
condition $b<5/8$. This local test determines the admissibility
of a given interval eigenfunction. Establishing its existence and
computing its contribution to the index require separate arguments.

\paragraph{Estimates for exterior modes.}
For exterior speeds associated with a polar edge, the spherical
problem admits the bound $(1-z^2)|D'|\le2D$ \cite[Remark~8.2]{CLZ}.
At the upper edge $b_n$ of $W_n$ for odd $n\ge5$, however,
$b_n-W_n$ vanishes quadratically at $z_*$, its derivative vanishes
only linearly, and $1-z_*^2>0$. Consequently, the ratio
$(1-z^2)|D'|/D$ has no uniform bound as $r\downarrow b_n$.
The spherical argument at this edge uses a quadratic form and a
restriction to even harmonic degrees. In the channel, we estimate
the curvature of the exterior eigenvalue curves by matching
solutions at the zeros of $U$. Thus the common threshold formula
requires different estimates and different classifications of
neutral modes in the two geometries.

\subsection{Relation to previous work}

For the nonrotating problem, Lin \cite{Lin} established a sharp
instability criterion for a class of inviscid shear flows that includes
\eqref{profile}. The algebraic count at $\beta=0$ follows from the
Hamiltonian argument of Lin and Xu \cite[Section~4]{LX}.
Proposition~\ref{prop:index} gives a direct proof for every positive
wavenumber, including the resonant values. In this setting the negative
index alone determines the number of growing modes. When $\beta\ne0$,
neutral modes with real phase speeds can account for part or even all
of the index. The shear-modified Rossby waves studied by
Drazin, Beaumont, and Coaker \cite{DBC} lead to a regular
Sturm--Liouville problem when their phase speeds are exterior.

For a hyperbolic-tangent shear layer, Howard and Drazin~\cite{HD}
derived a neutral curve, and Dickinson and Clare~\cite{DC} computed
the unstable modes numerically. For the Bickley jet, Lipps~\cite{Lipps}
found neutral curves for both parities, and Engevik~\cite{Engevik}
obtained further curves in both bounded and unbounded domains.

Lin, Yang, and Zhu \cite{LYZ} developed a Hamiltonian approach to
barotropic instability and determined the stability diagram for
$U(y)=(1+\cos\pi y)/2$ on $[-1,1]$. For this profile the velocity
attains its minimum at both walls and the energy form has at most one
negative direction. In \eqref{profile} the velocity vanishes at both
walls, even for $n=2$. Thus a phase shift of the sinusoid changes
the boundary value problem. For larger $n$ we must also account for
several independent negative directions and for neutral modes supported
on disjoint intervals. Related questions about exterior speeds and the
limiting behavior of Rayleigh--Kuo eigenvalues arise in the study of
traveling waves \cite{LWZZ}.

For $|\beta|<\kappa$, the cancellation at $c_*$ allows us to apply
the local instability result of \cite[Sections~2--3]{LYZ}. It yields
instability immediately below the short-wave cutoff $\sqrt{R_1}$ and
stability at and above it.
Tung~\cite{Tung} studied sufficient conditions for instability when
the absolute vorticity gradient has several zeros. Deguchi, Hirota, and Dowling \cite{DHD}
also gave variational criteria for the existence of an unstable
wavenumber for alternating jets. To determine the full instability
diagram, we must follow the spectrum throughout $0<\alpha^2<R_1$.
Local bifurcation analysis alone cannot rule out a return of a phase
speed to the real axis or a further transition to stability on a
subinterval.

Both mechanisms of onset already occur for the spherical 3-jet
\cite{CGLZ}. In the channel, the meridional boundary conditions help
determine which mechanism occurs. The exceptional two- and 3-jet
cases in Theorem~\ref{thm:onset} lead to the same problem on a boundary
interval of length $3\pi/2$ in the rescaled meridional coordinate.
This is why the transition occurs at the same normalized wavenumber.

\Needspace{6\baselineskip}
\subsection{Proof strategy}

In Section~\ref{diag:section} we deduce the geometry of the stability
diagram from the main theorems. We describe its vertical boundary
segments and stable gaps, compare thresholds for even degrees, and
derive an arithmetic criterion for growth when the zonal period is
twice the channel width.
The proof of the main theorems has two parts. In
Sections~\ref{sec:variational}--\ref{sec:odd} we reduce the spectral
count to a curvature estimate for certain exterior eigenvalue curves
(Proposition~\ref{prop:curvature}). We prove this estimate in
Sections~\ref{sec:construction}--\ref{ord}.

\emph{The index and the last active curve.}
Set $b=|\beta|/\kappa$, take $\sigma=+1$ at $\beta=0$, and write
\[
 b_j(s)=\frac{\mu_j(s;\sigma U)}{\kappa},\qquad
 B=\inf_{s>1}b_N(s).
\]
We call $j=N$ the \emph{terminal label}. Each intersection $b_j(s)=b$
corresponds to an exterior neutral mode. In Section~\ref{sec:index}
we prove that, for $0\le b<1$,
\[
       N_{\rm grow}+K_{\rm ext}+K_{\rm edge}=N .
\]
Here $N_{\rm grow}$ counts the exponentially growing modes with
algebraic multiplicity. After removing the kernel of the energy form,
$K_{\rm ext}$ and $K_{\rm edge}$ count the nonpositive energy
directions associated with neutral modes outside the essential
spectrum and at its edge, respectively. Their precise definitions
are given in Sections~\ref{sec:reals} and~\ref{sec:index}.
This is the Hamiltonian index identity
\cite{LYZ,LZ} in the form needed here. If $B<b<1$, the first $N$
curves all lie below $b$ at a common value of $s$.
Each curve tends to infinity and must therefore cross this level
from below. These crossings exhaust the index, leaving no growing
modes. Continuity then gives stability at $B$ as well.

\emph{The missing direction.}
If $b<B$, the terminal curve never meets the prescribed level. The index
identity forces growth unless a lower curve contributes more than
once or an edge mode supplies an additional direction. In
Section~\ref{sec:edge} we classify the edge modes that contribute
to the index and identify the exterior labels they replace.
Proposition~\ref{prop:curvature} gives positive curvature at the
stationary contacts needed for the count. Each of the corresponding
curves has at most one minimum and contributes at most one direction.
Consequently, at least one direction must correspond to a growing
mode. In Section~\ref{sec:odd} we carry out this count and determine
the nature of the terminal contact.

For odd $n$, reflection about the center of the channel allows us
to count only in the symmetry class of label $N$. For example, if
$n=5$ and $0<A<9/25$, then $N=4$. The active antisymmetric labels
are $2$ and $4$. Below $B$, label $4$ has no contact, so we need a
curvature estimate only for label $2$. If the two boundary cells
support edge modes of nonpositive energy, their antisymmetric
combination contributes one direction and label $2$ has no exterior
contact. This is the simplest case in which the count requires both
the edge analysis and the curvature estimate.

\emph{Curvature and the zeros of the current.}
For an exterior mode, prescribe the values of the stream function at
the zeros of $U$. On each intervening half-period, the Dirichlet form
is strictly positive on functions that vanish at the endpoints. The
prescribed values therefore determine a unique minimizing lift.
Minimizing on each half-period reduces the form to a symmetric
tridiagonal matrix with a constant diagonal and alternating
off-diagonal entries. For fixed nonzero junction data the reduced
form is strictly convex in $-1/(s-b)$. To deduce curvature of an
eigenvalue curve, we must also account for the variation of its eigenvector.
In Section~\ref{sec:construction} we compute this contribution and
bound it in terms of two scalar transmission coefficients.

For odd $n$ in the positive orientation, the smallest singular value of
the coupling matrix can be exponentially small in $n$. We treat the
corresponding branch in Section~\ref{wallall}, using a constrained
variational test for the low degrees. In Section~\ref{ord} we treat the
other lower branches. For the intermediate range of frequencies we retain
the value of the mode at a velocity minimum as an additional boundary
datum. This preserves information about the interaction between
neighboring half-periods that separate estimates would lose. We conclude
that section with the proof of Proposition~\ref{prop:curvature}. For odd
jets the appendix gives a uniform bound on the ratio in the curvature
estimate and constructs negative subspaces adapted to the physical mode.

\section{The stability diagram and its consequences}\label{diag:section}

The main theorems determine the stability boundary in the parameter
half-plane. We show how its vertical segments give rise to stable
gaps and how rational grids determine the ordering of the thresholds
for even degrees. When the zonal period is twice the channel width,
we derive an arithmetic criterion for growth at large even degrees
in a specified regime near the Rayleigh--Kuo bound.

\subsection{Normalized instability regions}\label{diag:geometry}

The change of variables
\begin{equation}\label{diag:coordinates}
 X=\frac{\alpha}{k_n},\qquad Y=\frac{\beta}{k_n^2},\qquad
 X_j=\sqrt{1-\frac{j^2}{n^2}}\quad(1\le j\le n)
\end{equation}
removes the dependence on the channel width. In these coordinates,
$X_n=0$ and $X_1$ is the short-wave cutoff. For $A=\alpha^2/\kappa$,
we normalize the weighted eigenvalues by setting
$b_{j,n}^\sigma(s;A)=\mu_j(s;\sigma U)/\kappa$ in \eqref{weighted}.
For $0<X<X_1$, define
\begin{equation}\label{diag:threshold}
 T_n^\sigma(X)=\inf_{s>1}b_{N(X),n}^\sigma(s;X^2),
 \qquad N(X)=\left\lceil n\sqrt{1-X^2}\right\rceil-1 .
\end{equation}
Thus $0<T_n^\sigma<1$. For convenience, we set $T_n^\sigma=0$ for
$X\ge X_1$. By Theorem~\ref{thm:threshold}, the open region of
instability is
\begin{equation}\label{diag:unstable-set}
 \mathcal U_n=
 \big\{(X,Y):0<X<X_1,\ -T_n^-(X)<Y<T_n^+(X)\big\}.
\end{equation}
For even $n$, $T_n^+=T_n^-$, so the diagram is symmetric about
$Y=0$. For odd $n$, we distinguish the two orientations.

\begin{figure}[p]
 \centering
 \includegraphics[width=\textwidth]{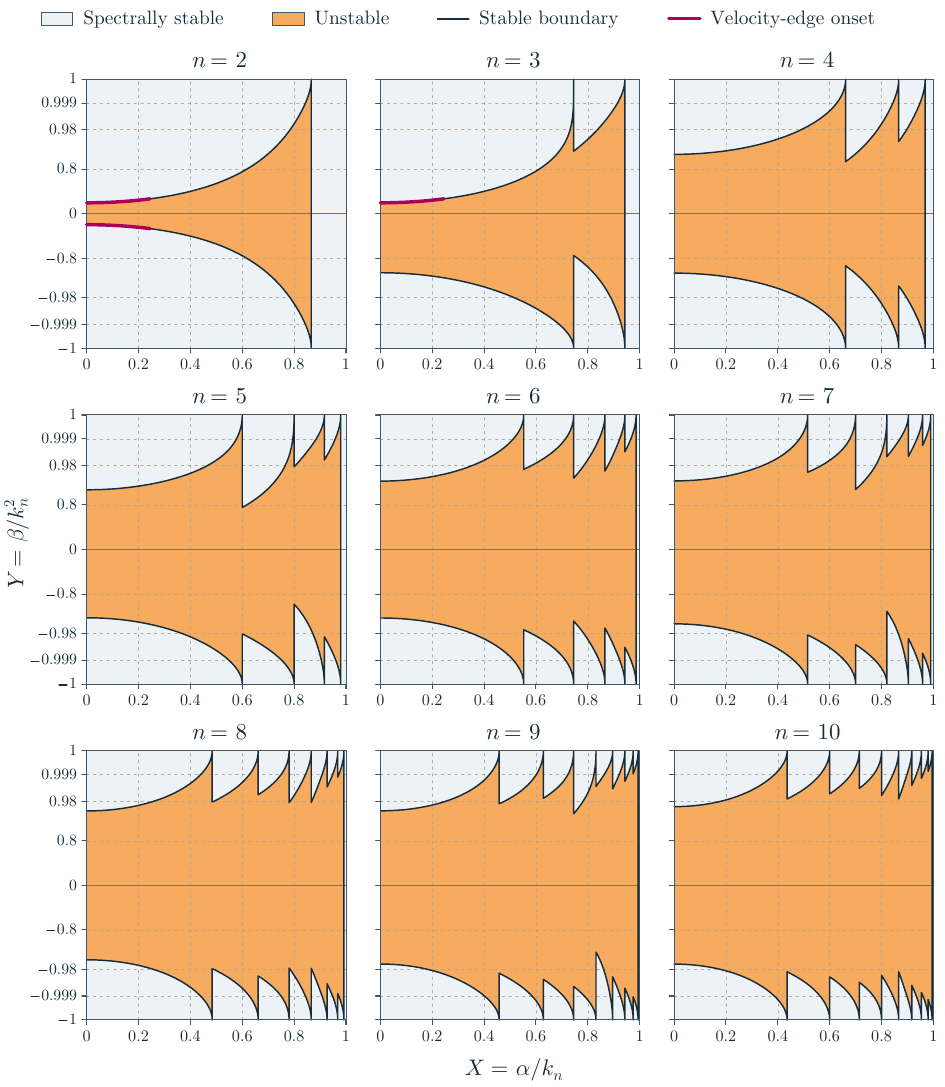}
\caption{Normalized stability diagrams for $n=2,\ldots,10$.
The horizontal coordinate is $X=\alpha/k_n$. The vertical axis
uses the scale \eqref{diag:vertical-stretch}, with ticks labelled
by the signed normalized Coriolis gradient $Y=\beta/k_n^2$.
Orange indicates instability and the pale shading indicates spectral
stability. All exposed boundary curves and vertical segments with
$X>0$ are stable. Magenta marks onset at the velocity edge for
$n=2$ in both orientations and for $n=3$ on the positive side,
up to $X=\sqrt{A_*}\simeq0.24507036$. The tips lie at
$X_j=\sqrt{1-j^2/n^2}$. The curves were computed numerically
from the boundary formulas in this section.}
 \label{diag:figstretched}
\end{figure}

Figure~\ref{diag:figstretched} shows the layered pattern of lobes
for $n=2,\ldots,10$. The orange region is unstable, whereas
the pale region and the exposed boundary segments are stable.
The magenta arcs correspond to the exceptional cases of onset at
the velocity edge in Theorem~\ref{thm:onset}.

To make the narrow stable gaps near the Rayleigh--Kuo bounds
visible, we rescale the vertical axis by the increasing map
\begin{equation}\label{diag:vertical-stretch}
 \Phi(Y)=\sgn(Y)\big[1-(1-|Y|)^{1/4}\big],\qquad |Y|\le1,
\end{equation}
but label the ticks with the original values of $Y$.
The instability criterion is still \eqref{diag:unstable-set}.
Thus equal vertical distances need not correspond to equal changes in $Y$.
The values shown at $X=0$ are limits from positive wavenumbers.

\subsection{Analytical expression for the stability boundary}\label{diag:analytic}

In the scaled variables, $b_{j,n}^\sigma(s;A)$ is the $j$th
eigenvalue of the regular Dirichlet problem
\begin{equation}\label{diag:scaled-pencil}
 \begin{gathered}
 -\big((s+\sigma\sin t)^2w'\big)'
       +A(s+\sigma\sin t)^2w
   =b_{j,n}^\sigma(s;A)(s+\sigma\sin t)w,\\
 0<t<n\pi,\qquad w(0)=w(n\pi)=0 .
 \end{gathered}
\end{equation}
Here $s>1$ and $\sigma\in\{+1,-1\}$. Scaling \eqref{weighted}
gives $b_{j,n}^\sigma=\mu_j(s;\sigma U)/\kappa$.

When the infimum in \eqref{diag:threshold} is attained, the minimizing
speed is a double zero of a scalar function at the threshold. Define the
Dirichlet determinant by
\begin{equation}\label{diag:determinant}
 \begin{gathered}
 -z''+\left[A-1+\frac{s-b}{s+\sigma\sin t}\right]z=0,
 \qquad z(0)=0,\quad z'(0)=1,\\
 \mathcal D_n^\sigma(A,b,s)=z(n\pi).
 \end{gathered}
\end{equation}
This determinant is real analytic for $s>1$. At a collision point
on a threshold curve, $A=X^2$, $b=T_n^\sigma(X)$ and the minimizing
speed $s>1$ satisfy
\begin{equation}\label{diag:contact}
 \mathcal D_n^\sigma(A,b,s)=0,\qquad
 \partial_s\mathcal D_n^\sigma(A,b,s)=0 .
\end{equation}
The number of interior zeros of $z$ is $N(X)-1$, which identifies
the terminal Sturm label. By Theorem~\ref{thm:onset}, the minimizing
contact is unique and quadratic.

Suppose the collision occurs in the interior of an interval on
which the active index is constant. We show that \eqref{diag:contact}
locally determines the threshold and the minimizing speed as real
analytic functions of $A$. At a zero of the Dirichlet determinant,
differentiating the equation and integrating the resulting Wronskian
identity gives
\[
 \mathcal D_b
   =\frac{1}{z'(n\pi)}
       \int_0^{n\pi}\frac{z(t)^2}{s+\sigma\sin t}\,\dd t\ne0.
\]
Along the neutral eigenvalue curve at its minimum,
\[
 \mathcal D_{ss}
    =-\mathcal D_b\,\partial_s^2 b_{N(X),n}^\sigma(s;A),
 \qquad \mathcal D_b\mathcal D_{ss}<0 .
\]
The Jacobian of \eqref{diag:contact} with respect to $(b,s)$ is
therefore invertible. The analytic implicit function theorem gives
$b=b(A)$ and $s=s(A)$. Since the Sturm label remains $N(X)$
locally, we have $b(A)\ge T_n^\sigma(\sqrt A)$. To prove the
reverse inequality, observe that the contact remains a strict
quadratic minimum. For $b$ just below $b(A)$, two nonreal conjugate
speeds emerge, one corresponding to a growing mode, as shown in
Section~\ref{sec:onset}. Letting $b\uparrow b(A)$ in
Theorem~\ref{thm:threshold} gives $T_n^\sigma(\sqrt A)\ge b(A)$.
Thus the local analytic branch coincides with the threshold.

On the exceptional arcs where instability sets in at the velocity
edge, a hypergeometric equation determines the threshold.
For $n=2$ in either orientation and for $n=3$ with $\sigma=+1$,
let $0<X\le\sqrt{A_*}$ and put
\[
 q=\sqrt{1-X^2},\qquad z_L=\frac{2+\sqrt2}{4}.
\]
The threshold then satisfies
\begin{equation}\label{diag:hypergeometric-edge}
 {}_2F_1\!\left(\nu-2q,\nu+2q;\nu+\tfrac12;z_L\right)=0,
 \qquad T_n^\sigma(X)=1-\frac{\nu(\nu-1)}2 .
\end{equation}
We select the ground-state root $3/2<\nu<2$ by requiring that the
regular solution
\[
 F(u)=(\sin u)^\nu\,
 {}_2F_1\!\left(\nu-2q,\nu+2q;\nu+\tfrac12;
                         \frac{1-\cos u}{2}\right)
\]
be positive on $0<u<3\pi/4$ and vanish at $3\pi/4$. On the long
boundary cell it satisfies the equation
$-F''+\nu(\nu-1)\csc^2u\,F=4q^2F$
as in Section~\ref{sec:edge}. At $q=1$ its series reduces to
\eqref{on:series}.

The ground-state eigenvalue is simple and depends analytically on
$\nu(\nu-1)$. Its derivative is strictly positive by the eigenvalue
variation formula. Thus the root $\nu$ of the hypergeometric
equation in \eqref{diag:hypergeometric-edge} continues analytically
through the join at $X=\sqrt{A_*}$, as does the edge height
$1-\nu(\nu-1)/2$. The onset mechanism changes there, strictly
inside an interval on which $N$ is constant. Beyond the join
the threshold follows the collision arc.

\begin{proposition}[Regularity of the stability boundary]\label{diag:regularity}
For $1\le j<n$ and $\sigma=\pm1$, the function $T_n^\sigma$
is strictly increasing and of class $C^1$ on $(X_{j+1},X_j)$.
It is real analytic there except at the exceptional joins.
For $n=2$ in either orientation and for $n=3$ with $\sigma=+1$,
the edge and collision arcs meet at $X_*=\sqrt{A_*}$. At each
such join the threshold is not real analytic. Its derivative is
\begin{equation}\label{diag:common-slope}
 (T_n^\sigma)'(X_*)=\frac{4X_*}{E'(g_c)}>0,
\end{equation}
where $E(g)$ is the lowest eigenvalue of
$-\partial_x^2+g\csc^2x$ on $(0,3\pi/4)$ with the Friedrichs
condition at zero and Dirichlet data at $3\pi/4$, and $g_c$
is defined by \eqref{on:critical}.
\end{proposition}

We prove the regularity assertion at the join in
Section~\ref{sec:join}. The endpoints $X_j$ mark changes in the
active index. The vertical segments
\eqref{diag:vertical-pieces} complete the boundary at these points.

\paragraph{Numerical evaluation of the diagrams.}
To compute a collision arc, we fix $X$ and write $N=N(X)$ and
$b_N(s)=b_{N,n}^\sigma(s;X^2)$. For each trial speed $s>1$, we
construct the tridiagonal interface matrix of Section~\ref{sec:loss}.
If the matrix has fewer than $N$ negative eigenvalues at $b=1$,
we set $[1-b_N(s)]_+=0$. Otherwise, we determine $1-b_N(s)$
by bisection, counting negative eigenvalues at each step.
We then maximize $[1-b_N(s)]_+$ with respect to $\log(s-1)$.
Near a velocity minimum the change of variable
$x=\sqrt{2(s-1)}\sinh y$, with $x$ the distance from the minimum,
resolves the narrow region where $s+V$ is small.
We integrate by the fourth-order Runge--Kutta method and apply
Richardson extrapolation on nested meshes. We compute the edge
arcs from \eqref{diag:hypergeometric-edge} and use the analytic
formulas for the tip positions $X_j$, the one-sided limits
$T_n^\sigma(X_j-)=1$ and the vertical segments. We interpolate
linearly in the displayed coordinates $(X,\Phi(Y))$. Writing
$\Delta X_j=X_j-X_{j+1}$, we sample each interval at
$X=X_{j+1}+\Delta X_j[1-(1-k/M)^2]$ for $0\le k\le M$,
where $M=\lceil45+95\Delta X_j\rceil$. We also include the
exceptional joins and the points in Table~\ref{tab:checks}.
To obtain the limiting value at $X=0$, we set $A=0$ in the
infimum for $j=n-1$. Indeed, for each fixed $s>1$ the eigenvalue
is continuous and increasing in $A$, so we may take the infima
over small $A>0$ and over $s>1$ in either order.

\begin{table}[tbp]
\centering
\caption{Exterior contacts computed by shooting, with $b=|Y|$.
The last column gives the absolute difference between the
shooting and finite-difference approximations to $b$.}\label{tab:checks}
\medskip
\small
\renewcommand{\arraystretch}{1.1}
\begin{tabular}{@{}rccrccc@{}}
\hline
$n$ & $\sigma$ & $X$ & $N$ & $s$ & $b$ & $|\Delta b|$\\
\hline
2 & $+$ & .50 & 1 & 1.00647299 & .63942744 & $2.80\cdot10^{-5}$\\
3 & $+$ & .50 & 2 & 1.00029510 & .64014018 & $2.93\cdot10^{-5}$\\
3 & $-$ & .50 & 2 & 1.02083230 & .97705810 & $4.12\cdot10^{-6}$\\
4 & $+$ & .50 & 3 & 1.01529133 & .98203601 & $4.57\cdot10^{-6}$\\
5 & $+$ & .50 & 4 & 1.01013313 & .98723763 & $5.04\cdot10^{-6}$\\
5 & $-$ & .50 & 4 & 1.00368014 & .99612397 & $2.05\cdot10^{-6}$\\
7 & $+$ & .72 & 4 & 1.02122293 & .92866945 & $8.83\cdot10^{-6}$\\
9 & $-$ & .72 & 6 & 1.00040058 & .99960049 & $8.51\cdot10^{-7}$\\
10 & $+$ & .72 & 6 & 1.00528397 & .99460660 & $9.99\cdot10^{-7}$\\
\hline
\end{tabular}
\end{table}

Table~\ref{tab:checks} reports an independent check on the full
interval $(0,n\pi)$. We first use centered second differences
with mesh size $\pi/128$ and a tridiagonal Sturm count to locate
the minimum of the $N$th neutral curve.
Starting from this approximation, we solve \eqref{diag:contact}
by Newton iteration. At each step, we integrate
\eqref{diag:determinant} and its variational equations by the
fourth-order Runge--Kutta method. In each case, the solution has
$N-1$ interior zeros and $\mathcal D_b\mathcal D_{ss}<0$.
Refining the shooting mesh from $\pi/512$ to $\pi/1024$ changes
$b$ by less than $2\cdot10^{-10}$ in every row. The nine values
of $b$ obtained from the interface matrix agree with the shooting
values to within $10^{-9}$. The stability classification follows
from Theorems~\ref{thm:threshold} and~\ref{thm:onset}.

\subsection{The vertical boundary segments}\label{diag:vertical-section}

The strict inequality in the definition of the active index
determines the value at each tip. We have $N(X)=j$ on
$(X_{j+1},X_j)$, but $N(X_j)=j-1$ for $2\le j<n$.
We denote the minimum height of each vertical segment, measured
from the horizontal axis, by
\begin{equation}\label{diag:jump-heights}
 \tau_{1,n}^\sigma=0,\qquad
 \tau_{j,n}^\sigma=T_n^\sigma(X_j)
   =\inf_{s>1}b_{j-1,n}^\sigma(s;X_j^2)
       \quad(2\le j<n).
\end{equation}

\begin{proposition}[Curved and vertical boundary pieces]\label{diag:boundary-prop}
On each interval $(X_{j+1},X_j)$ the function $T_n^\sigma$ is
strictly increasing and locally Lipschitz, with
\begin{equation}\label{diag:tip-bound}
 0<1-T_n^\sigma(X)\le2(X_j^2-X^2),\qquad
 \lim_{X\uparrow X_j}T_n^\sigma(X)=1 .
\end{equation}
At $X_j$, $2\le j<n$, it is continuous from the right and its
downward jump has height
\begin{equation}\label{diag:jump-bound}
 \Delta_{j,n}^\sigma=1-\tau_{j,n}^\sigma,
 \qquad
 0<\Delta_{j,n}^\sigma
       \le\frac{2(2j-1)}{n^2}<1 .
\end{equation}
In the physical parameter half-plane $\mathbb H=\{X>0\}$, the
entire boundary is
\begin{equation}\label{diag:full-boundary}
 \partial_{\mathbb H}\mathcal U_n
   =\bigcup_{\sigma=\pm1}\ \bigcup_{j=1}^{n-1}
       \big(\Gamma_{j,n}^\sigma\cup\mathcal V_{j,n}^\sigma\big),
\end{equation}
where
\begin{align}
 \Gamma_{j,n}^\sigma
   &=\{(X,\sigma T_n^\sigma(X)):X_{j+1}<X<X_j\},
       \label{diag:graph-pieces}\\
 \mathcal V_{j,n}^\sigma
   &=\{(X_j,\sigma b):\tau_{j,n}^\sigma\le b\le1\}.
       \label{diag:vertical-pieces}
\end{align}
In particular the cutoff contributes the whole segment
$\{X_1\}\times[-1,1]$. All points in \eqref{diag:full-boundary}
are spectrally stable.
\end{proposition}

\begin{proof}
The monotonicity, continuity and estimate \eqref{diag:tip-bound}
are Corollary~\ref{cor:jumps} after division by $\kappa$.
Apply its estimate on $(X_j,X_{j-1})$ and take $X\downarrow X_j$
to obtain
$1-\tau_{j,n}^\sigma\le2(X_{j-1}^2-X_j^2)
=2(2j-1)/n^2$. Away from the $X_j$ the boundary consists of the
two continuous threshold graphs. At $X_j$ the one-sided limits
are $1$ and $\tau_{j,n}^\sigma$; the closed interval between
them is therefore boundary. Points strictly between the two
thresholds at $X_j$ remain interior to $\mathcal U_n$.
At $X_1$ the left limits are $\pm1$ and the entire right-hand
region is stable. These observations give every piece of
\eqref{diag:full-boundary}, including its endpoints. Stability
follows from Theorem~\ref{thm:threshold} and the inactive cutoff.
\end{proof}

In the original parameters the vertical pieces are therefore
\begin{equation}\label{diag:physical-vertical}
 \alpha=\frac{\pi}{2d}\sqrt{n^2-j^2},\qquad
 \beta=\sigma k_n^2 b,\qquad
 \tau_{j,n}^\sigma\le b\le1,\quad 1\le j<n.
\end{equation}
At each of these wavenumbers, the cancellation speed
$c_*=-\beta/\kappa$ corresponds to the neutral stream function
\[
 \psi_j(y)=\sin\!\left(\frac{j\pi(y+d)}{2d}\right),
 \qquad D_\alpha\psi_j=\kappa\psi_j.
\]
Thus the negative index drops by one, and the corresponding
neutral direction has zero energy.

Each vertical segment records a change in the active index at
$X_j$. In general, its interior does not correspond to a family
of exterior double contacts. Plotting only the threshold curves
would therefore leave the boundary incomplete.

The axis $X=0$ plays a different role because the definition of
a mode requires $\alpha>0$. If we take the boundary in the
whole plane, we must also include
\[
 \{0\}\times[-\ell_n^-,\ell_n^+],\qquad
 \ell_n^\sigma=\lim_{X\downarrow0}T_n^\sigma(X)\in[0,1).
\]
Monotonicity on $(0,X_{n-1})$ ensures that these limits exist.
The segment on the axis belongs to the closure of the unstable
region at zero wavenumber.

\subsection{The birth of stable gaps and the geometry of the diagram}\label{diag:gap-geometry}

For $0\le b<1$, let $c_n(\sigma b)$ denote the number of
connected components of the unstable region along the horizontal
line $Y=\sigma b$. Then
\begin{equation}\label{diag:component-count}
 c_n(\sigma b)
    =1+\#\{j\in\{2,\ldots,n-1\}:b\ge\tau_{j,n}^\sigma\}.
\end{equation}
Indeed, on each interval $(X_{j+1},X_j)$ the threshold increases
strictly to one, so the unstable wavenumbers form a single nonempty
interval there. The intervals on either side of $X_j$ join precisely
when $b<\tau_{j,n}^\sigma$. At equality, $X_j$ is stable
and already separates them. Thus the section at
$Y=0$ is $(0,X_1)$, whereas sections sufficiently close to
$Y=1$ or $Y=-1$ from within the strip have exactly $n-1$
components. For $|Y|\ge1$ the section is empty.

More precisely, for $2\le j<n$ and
$\tau_{j,n}^\sigma\le b<1$, let $Z_{j,n}^\sigma(b)$ be the unique
point in $[X_j,X_{j-1})$ with $T_n^\sigma(Z_{j,n}^\sigma(b))=b$.
The bounded stable gap born at $X_j$ is exactly
\begin{equation}\label{diag:gap-interval}
 [X_j,Z_{j,n}^\sigma(b)],\qquad
 Z_{j,n}^\sigma(\tau_{j,n}^\sigma)=X_j,\qquad
 \lim_{b\uparrow1}Z_{j,n}^\sigma(b)=X_{j-1}.
\end{equation}
Both endpoints are stable. The gap first appears as a single
stable wavenumber and then expands to the right. Since the
threshold branch on that side is continuous and strictly increasing,
the width increases continuously and strictly from zero to the
limiting value $X_{j-1}-X_j$. Ordering the heights $\tau_{j,n}^\sigma$
gives the order in which the gaps open. Gaps at equal heights open
simultaneously. The index $j$ specifies the position $X_j$.

Although the horizontal sections may split into several bands,
the full unstable region $\mathcal U_n$ is connected and contractible.
Indeed, the homotopy $(X,Y)\mapsto(X,(1-u)Y)$, $0\le u\le1$,
stays in \eqref{diag:unstable-set} and gives a strong deformation
retraction onto the interval $(0,X_1)\times\{0\}$. Thus all the
bands remain connected through the central region of instability.
For $n\ge3$, the existence of disconnected horizontal sections
also shows that $\mathcal U_n$ is nonconvex.

\paragraph{Comparison between even degrees.}
We now vary the degree while keeping the normalized wavenumber
$X=\alpha/k_n$ fixed. For even $n$, we write $T_n=T_n^+=T_n^-$
and retain the convention $T_n=0$ at and above the short-wave cutoff.

\begin{proposition}[Exact order and adjacent rises]\label{diag:even-order}
Fix $0<X<1$, and put
\[
 q=\sqrt{1-X^2},\qquad r_n=\frac{\lceil nq\rceil-1}{n}.
\]
For any even $n,N\ge2$,
\begin{equation}\label{diag:exact-order}
 \operatorname{sgn}\big(T_N(X)-T_n(X)\big)
       =\operatorname{sgn}(r_N-r_n).
\end{equation}
Set
\[
 \vartheta=2q-(\lceil2q\rceil-1)\in(0,1],\qquad
 a_p=\lceil p\vartheta\rceil-1,\qquad
 \varepsilon_p=\mathbf1_{\{T_{2p+2}(X)>T_{2p}(X)\}} .
\]
Here $p$ labels the jet degree $2p$. Then
\begin{equation}\label{diag:rise-word}
 \begin{aligned}
 \varepsilon_p&=\lceil(p+1)\vartheta\rceil-\lceil p\vartheta\rceil,
 & a_p&=\sum_{i=1}^{p-1}\varepsilon_i,\\
 \operatorname{sgn}\big(T_{2j}(X)-T_{2i}(X)\big)
    &=\operatorname{sgn}(ia_j-ja_i).
 \end{aligned}
\end{equation}
Thus the first $P-1$ rise indicators determine every comparison
among $T_2(X),\ldots,T_{2P}(X)$. For all $p,K\ge1$,
\[
 \left|\sum_{i=p}^{p+K-1}\varepsilon_i-K\vartheta\right|<1.
\]
For irrational $\vartheta$ this is a Sturmian sequence: it has
exactly $K+1$ distinct blocks of length $K$. For rational
$\vartheta=u/v$ in lowest terms, it is periodic with least period $v$.
\end{proposition}
\begin{proof}
Let $L=\operatorname{lcm}(n,N)$. Since an even-degree interval
contains full periods, a Dirichlet eigenfunction of the weighted
pencil \eqref{diag:scaled-pencil} on $(0,d\pi)$, $d=n,N$, extends
to $(0,L\pi)$ by repeating it with derivative-matching amplitudes.
Its $Lj/d-1$ interior zeros give
$b_{j,d}^+(s;X^2)=b_{Lj/d,L}^+(s;X^2)$ by Sturm oscillation.
Equal $r_d$ therefore give equal thresholds. A zero index is
immediate from positivity of every active threshold.

Suppose $0<r_n<r_N$ and write $K=Lr_N$.
The coercive bound in Proposition~\ref{prop:var} keeps the minimizing
speeds for $b_{K,L}^+$ bounded. At a limit $s>1$, simplicity puts
the smaller level strictly below $T_N$. At a limit $s=1$,
the terminal-index convention gives $K<L/2$ if $q\le1/2$.
If $q>1/2$, both terminal ratios are at least $1/2$, so
$K=Lr_N>L/2$. In either case \eqref{edge:heights} gives edge
height $1$, contradicting $T_N<1$. Thus the higher threshold
has an interior minimizer and $T_n<T_N$.
Interchanging the indices proves \eqref{diag:exact-order}.

Writing $c=\lceil2q\rceil-1$ gives $r_{2p}=c/2+a_p/(2p)$.
The increment $a_{p+1}-a_p$ is zero or one, and
$p(a_{p+1}-a_p)-a_p>0$ exactly when it is one.
This proves \eqref{diag:rise-word}, since $a_1=0$.
The discrepancy bound follows by telescoping, using
$0<p\vartheta-a_p\le1$.
For irrational $\vartheta$, the prefixes of a length-$K$ block
have counts $\lfloor\{p\vartheta\}+j\vartheta\rfloor$,
$1\le j\le K$. Their $K$ distinct breakpoints and density of
$\{p\vartheta\}$ give exactly $K+1$ blocks.
For rational $\vartheta=u/v$, translation by $v$ preserves the
word, and its rise frequency $u/v$ forces every period to be
divisible by $v$.
\end{proof}

At fixed $X$, the sequence records whether the threshold increases
from one even degree to the next. Shifting the sequence by one
symbol advances the degree by two. For the terminology of symbolic dynamics,
see \cite[Chapter~2]{Lothaire}.

The ordering of the thresholds gives the exact nesting criterion
\begin{equation}\label{diag:even-nesting}
 \mathcal U_n\subseteq\mathcal U_N
       \quad\Longleftrightarrow\quad n\mid N
       \qquad(n,N\ \text{even}).
\end{equation}
Indeed, $r_n$ is the largest nonnegative point of the grid
$n^{-1}\mathbb Z$ strictly below $q$. If $n\mid N$, grid inclusion
gives $r_N\ge r_n$, so \eqref{diag:exact-order} implies the desired
nesting.
If $n\nmid N$, choose $q$ just above $1/n$ and below both $2/n$
and the next point of $N^{-1}\mathbb Z$. Then
$r_n=1/n>\lfloor N/n\rfloor/N=r_N$, so $T_n>T_N$ and the
inclusion fails.
In particular, Figure~\ref{diag:figstretched} contains the chains
$\mathcal U_2\subseteq\mathcal U_4\subseteq\mathcal U_8$ and
$\mathcal U_2\subseteq\mathcal U_6$.

\subsection{Arithmetic selection on a fixed periodic channel}\label{diag:arithmetic}

In the normalized diagrams, $X=\alpha/k_n$ varies continuously.
On a channel of zonal period $L_x=4d$, the allowed Fourier modes
lie on the vertical lines $X=m/n$, since $\alpha_m=m\pi/(2d)$
and $A=m^2/n^2$. For the near-critical scaling considered below,
representations as sums of two squares determine which modes grow
once the degree is sufficiently large.
Throughout this subsection, $n$ is even, so both signs of $\beta$
give the same threshold by Theorem~\ref{thm:threshold}.

Set $t=k_n(y+d)$ and $b=|\beta|/k_n^2\in(0,1)$. On $(0,n\pi)$
with Dirichlet boundary conditions, define
\begin{equation}\label{diag:arithlambda}
 P_{s,b}(t)=\frac{s-b}{s+\sin t},\qquad
 \Lambda_{n,j}(b)=\inf_{s>1}\lambda_j(-\partial_t^2+P_{s,b}).
\end{equation}
For $1\le m<n$, put
\begin{equation}\label{diag:arithdefect}
 j_m=\left\lceil\sqrt{n^2-m^2}\right\rceil-1,\qquad
 \Delta_{n,m}=n^2-m^2-j_m^2\in\mathbb N.
\end{equation}
Here $j_m=N_{\alpha_m}$ is the negative index defined by the
strict inequality in \eqref{active}. By Theorem~\ref{thm:threshold}
in the equivalent form \eqref{signm}, the $m$th Fourier block
admits a growing mode if and only if
\begin{equation}\label{diag:arithcriterion}
       \Lambda_{n,j_m}(b)>1-\frac{m^2}{n^2}.
\end{equation}
The blocks $m\ge n$ are stable. The ceiling in
\eqref{diag:arithdefect} ensures that the index is strictly below
the square root even when $n^2-m^2$ is a perfect square.

\begin{lemma}[Uniform estimate near the Rayleigh--Kuo bound]\label{diag:arithuniform}
Put $\mu=\sqrt{1-b^2}$. There are absolute constants $C,\epsilon>0$
such that, if $n\mu\le\epsilon$, then
\begin{equation}\label{diag:arithestimate}
 \left|\Lambda_{n,j}(b)-\frac{j^2}{n^2}-\mu\right|
       \le Cn\mu^2,\qquad 1\le j<n.
\end{equation}
\end{lemma}
\begin{proof}
First let $V\ge0$ be bounded and $2\pi$-periodic, with mean $M$,
$\int_0^{2\pi}V(t)\cos t\,\dd t=0$, and $nM$ sufficiently small.
We claim that the $j$th channel eigenvalue is $j^2/n^2+M+O(nM^2)$,
uniformly for $1\le j<n$ and all such $V$.

Write $r=j/n$. If $r\ne1/2$, the channel level is the first
($r<1/2$) or second ($r>1/2$) one-period eigenvalue with boundary
multiplier $e^{2\pi i r}$. Indeed, at this eigenvalue the one-period
transfer matrix has eigenvalues $e^{\pm2\pi i r}$, so its
$(n/2)$th power is $(-1)^jI$. The level is therefore a channel
Dirichlet eigenvalue. The nonreal multiplier makes the one-period
eigenvalue simple, as is every channel Dirichlet eigenvalue.
Thus its channel index cannot change along $uV$, $0\le u\le1$.
For $r=1/2$, repeating the one-period Dirichlet ground state with
derivative-matching amplitudes gives $n/2-1$ interior zeros, hence
the channel level $j=n/2$ by Sturm oscillation~\cite{Zettl}.

For $r\ne1/2$, use the periodic gauge
$A_r=(-i\partial_t+r)^2$, $e_0=(2\pi)^{-1/2}$, and the orthogonal
projection $Q$ off $e_0$. The other free levels satisfy
$|(r+\ell)^2-r^2|\ge2/n$ for $\ell\in\mathbb Z\setminus\{0\}$.
Positivity and one-period Sobolev embedding give
$\|V\|_{H^1\to H^{-1}}\le CM$. For the min--max upper bound~\cite[\S XIII.1]{RS},
use $\operatorname{span}\{e_0\}$ when $r<1/2$ and
$\operatorname{span}\{e_{-1},e_0\}$ when $r>1/2$, where
$e_{-1}=(2\pi)^{-1/2}e^{-it}$. Every $L^2$-normalized vector $f$
in the respective trial space satisfies
$\ip{A_r f}{f}\le r^2$ and $\|f\|_\infty^2\le1/\pi$, hence
$\int_0^{2\pi}V|f|^2\,\dd t\le2M$. Positivity of $V$ supplies
the lower bound, so $r^2\le E\le r^2+2M$. Choose the absolute
upper bound on $nM$ small enough that $2M\le1/n$. The distance
from $E$ to every complementary free level is then at least $1/n$.
Since the remaining denominators grow quadratically in $|\ell|$,
the Fourier basis gives
\[
 \|(Q(A_r-E)Q)^{-1}\|_{H^{-1}\to H^1}
 =\sup_{\ell\ne0}\frac{1+\ell^2}{|(r+\ell)^2-E|}\le Cn
\]
on $e_0^\perp$. Composing this inverse with $QVQ$ on $H^1$
costs at most $CnM$ in operator norm. Decreasing the absolute
bound on $nM$ if necessary, the Neumann series gives the same
$O(n)$ resolvent bound for $G_E=(Q(A_r+V-E)Q)^{-1}$.
In particular the eigenfunction has a nonzero $e_0$ component.
Eliminating its complementary component yields
\[
 E-r^2=M-\langle QVe_0,G_EQVe_0\rangle=M+O(nM^2).
\]
For $r=1/2$ let $\phi(t)=\pi^{-1/2}\sin(t/2)$ be the normalized
\emph{free} one-period Dirichlet ground state. Its spectral gap is
$3/4$. The cosine moment assumption gives
\[
 \ip{V\phi}{\phi}=(2\pi)^{-1}\int_0^{2\pi} V(1-\cos t)\,\dd t=M .
\]
Thus $1/4\le E\le1/4+M$ by min--max. On the complement of $\phi$
the free resolvent is now uniformly bounded from $H^{-1}$ to
$H^1_0$ for small $M$. The same elimination gives
$E=1/4+M+O(M^2)$. This proves the claim for all $1\le j<n$.

The cosine moment of $P_{s,b}$ is the integral of
$(s-b)\partial_t\log(s+\sin t)$ and hence vanishes. Its mean is
$M(s,b)=(s-b)/\sqrt{s^2-1}\ge\mu$, with equality at $s=1/b$.
Apply the claim to $(\mu/M(s,b))P_{s,b}$ and use min--max to
bound $\lambda_j(-\partial_t^2+P_{s,b})$ from below, uniformly
for every $s>1$. Apply it
to $P_{1/b,b}$ for the upper bound. Taking the infimum over $s>1$
proves \eqref{diag:arithestimate}.
\end{proof}

\begin{proposition}[An exact arithmetic selection rule]\label{diag:arithselection}
Fix $2<\gamma<9/2$ and take
\begin{equation}\label{diag:arithbeta}
             \frac{|\beta_n|}{k_n^2}=1-\frac{\gamma}{n^4}.
\end{equation}
For all sufficiently large even $n$, the $m$th positive Fourier
block grows if and only if
\begin{equation}\label{diag:arithsquares}
                 n^2-2=m^2+j^2\qquad\text{for some }j\ge1.
\end{equation}
The number of positive Fourier blocks admitting growth is consequently
$r_2(n^2-2)/4$, where $r_2(a)$ counts ordered signed representations
of $a$ as a sum of two integer squares.
\end{proposition}
\begin{proof}
For $b=1-\gamma/n^4$, Lemma~\ref{diag:arithuniform} gives, simultaneously
for $1\le m<n$,
\begin{equation}\label{diag:arithmargin}
 \Lambda_{n,j_m}(b)-\left(1-\frac{m^2}{n^2}\right)
 =\frac1{n^2}\left(\sqrt{2\gamma}-\Delta_{n,m}+O_\gamma(n^{-1})\right).
\end{equation}
Since $2<\sqrt{2\gamma}<3$, \eqref{diag:arithcriterion} selects exactly
$\Delta_{n,m}=1,2$ for all sufficiently large $n$.
The value 1 is impossible: $n^2-1\equiv3\pmod4$ is not a sum
of two squares. Thus growth is equivalent to \eqref{diag:arithsquares}.
Conversely a representation in \eqref{diag:arithsquares} has
$j^2<j^2+2<(j+1)^2$, so $j=j_m$ as required.
Since $(n-1)^2<n^2-2<n^2$, neither coordinate of a representation
can vanish. Each positive ordered pair gives four signed pairs
and selects exactly one Fourier block, proving the count.
\end{proof}

\begin{corollary}[Stable degrees and Pell exceptions]\label{diag:arithsparse}
For the family \eqref{diag:arithbeta}, the set of degrees at which
every allowed Fourier block is stable has natural density one
relative to the even positive integers.
In particular, every sufficiently large degree divisible by 4 is stable.
Nevertheless there are infinitely many unstable degrees:
all sufficiently large terms of
\begin{equation}\label{diag:arithpell}
        n_k+a_k\sqrt2=(2+\sqrt2)(3+2\sqrt2)^k,\qquad k\ge0,
\end{equation}
have a growing block $m=a_k$. Their neighboring even degrees
$n_k-2$ and $n_k+2$ are stable once $k$ is sufficiently large.
\end{corollary}
\begin{proof}
If $4\mid n$, then $n^2-2\equiv6\pmod8$, which is not a sum
of two squares. These degrees are eventually stable.
Taking norms in \eqref{diag:arithpell} gives $n_k^2-2a_k^2=2$,
so $m=j=a_k$ satisfies \eqref{diag:arithsquares}.
The recurrence $(n,a)\mapsto(3n+4a,2n+3a)$ increases $n$ and
preserves $n\equiv2\pmod4$; hence the two neighboring even
degrees are multiples of 4.

For density one, let $\mathcal A$ be the even degrees for which
\eqref{diag:arithsquares} is solvable. For each prime
$p\equiv7\pmod8$, the congruence $x^2\equiv2\pmod p$ has two
simple roots. Exactly $2(p-1)$ classes modulo $p^2$ therefore
have $p\mid n^2-2$ but $p^2\nmid n^2-2$. None can belong to
$\mathcal A$: since $-1$ is a nonsquare modulo $p$, divisibility
of $m^2+j^2$ by $p$ forces $p\mid m,j$. For any finite set $F$
of such primes, the Chinese remainder theorem gives the relative
upper density bound
\begin{equation}\label{diag:arithsieve}
 \overline d_{2\mathbb N}(\mathcal A)
 \le\prod_{p\in F}\left(1-\frac{2(p-1)}{p^2}\right).
\end{equation}
The reciprocal primes in this progression satisfy
$\sum_{p\equiv7\ (8)}p^{-1}=\infty$
by the argument of Dirichlet \cite[\S10]{Dirichlet}.
Consequently these products tend to zero.
Proposition~\ref{diag:arithselection}
changes only finitely many degrees, which proves the assertion.
The zero Fourier component of vorticity is stationary, and the
negative blocks are obtained by conjugation.
\end{proof}

\section{The variational problem and the Hamiltonian index}\label{sec:variational}

We first prove stability at and beyond the two endpoints in
Theorem~\ref{thm:threshold}. For this purpose we count the
nonpositive energy directions associated with real eigenvalues.
To prove instability between the endpoints, we shall also need
bounds on the contributions from the lower eigenvalue curves and
from the edge of the velocity range.

\subsection{Orientation and the exterior eigenvalue curves}
For $\beta\ge0$ set $\sigma=1$, and for $\beta<0$ set $\sigma=-1$.
Write
\[
 t=k_n(y+d),\qquad V=\sigma\sin t,\qquad b=|\beta|/\kappa,
 \qquad D_A=-\partial_t^2+A
\]
on $(0,n\pi)$ with Dirichlet boundary conditions. Here $t$ is a
spatial coordinate. For negative $\beta$ we conjugate the mode
and set $c=-\overline{c_{\rm ph}}$. Otherwise we set $c=c_{\rm ph}$.
Let $f$ denote the resulting stream function in the $t$ coordinate.
This change of variables preserves the growth rate and gives
\begin{equation}\label{orient}
 (V-c)D_A f=(V+b)f,\qquad
 T_b z=cz,\quad z=D_A f,\qquad
 T_b=(V+b)H_A-bI,\quad H_A=I-D_A^{-1}.
\end{equation}
The identity $H_AT_b=T_b^*H_A$ makes the operator symmetric with
respect to the energy form $[z,w]=\ip{H_Az}{w}$, which is linear
in its first argument. The eigenvalues $1-(A+j^2/n^2)^{-1}$ of $H_A$
give $n^-(H_A)=N$. Here $n^-$ denotes the maximal dimension of a
subspace on which the quadratic form is strictly negative. This
formula for $n^-(H_A)$ also explains why a single half-period,
$n=1$, is inactive for every $\alpha>0$.

Since $T_b$ is a compact perturbation of multiplication by $V$,
its nonreal spectrum consists of isolated eigenvalues of finite
algebraic multiplicity. Indeed, off $[-1,1]$ the resolvent equation
reduces to the identity plus an analytic family of compact operators,
and the sum is invertible for sufficiently large speeds. The nonreal
eigenvalues occur in conjugate pairs because the coefficients are real.

If $N=0$, an eigenvector with nonreal eigenvalue would have zero
energy and hence would belong to $\ker H_A$, where $T_b=-bI$.
This proves stability in the inactive case. For $b\ge1$ and
nonreal $c$, taking imaginary parts in the stream equation gives
\[
  (\operatorname{Im}c)\int\frac{V+b}{|V-c|^2}|f|^2\,\dd t=0 ,
\]
which is impossible for a nonzero mode.

Henceforth assume $0<A<1-n^{-2}$. Set $q=\sqrt{1-A}$,
$N=\lceil nq\rceil-1$ and $G=D_A-I$. For $s>1$ write
\begin{equation}\label{pencil}
 W=s+V,\qquad Q_{s,b}=G+\frac{s-b}{W}
       =D_A-\frac{V+b}{W}.
\end{equation}
The Dirichlet eigenvalues $\lambda_j(s,b)$ of this operator are
simple and indexed in increasing order.
For $s>1$, the domain of $Q_{s,b}$ is fixed and its potential depends
analytically on $(s,b)$. Hence each $\lambda_j$ is real analytic
\cite[Chapter~VII]{Kato}. An exterior neutral mode
at $c=-s$ occurs precisely when one of these eigenvalues vanishes.
The next proposition identifies the corresponding label in the
weighted problem and characterizes the threshold even when the
infimum is approached only at the singular endpoint.

\begin{proposition}\label{prop:var}
For each $1\le j\le N$ there is a unique real analytic curve
$b_j(s)=b_{j,\sigma}(s;A)$ with $\lambda_j(s,b_j(s))=0$. It satisfies
\[
 \frac{As}{1-n^{-2}}\le b_j(s)<s,\qquad
 \kappa b_j(s)=\mu_j(s;\sigma U).
\]
The curves are strictly ordered in $j$. For $0\le b<1$ there is no
contact with $j>N$. Define the oriented threshold and the lowest
value of the terminal level by
\[
 B_{n,\sigma}(A)=\inf_{s>1}b_N(s),\qquad
 m_\sigma(b)=\inf_{s>1}\lambda_N(s,b).
\]
Then $0<B_{n,\sigma}(A)<1$ and, for $0\le b\le1$,
\begin{equation}\label{signm}
 \operatorname{sgn}m_\sigma(b)
     =\operatorname{sgn}(B_{n,\sigma}(A)-b).
\end{equation}
\end{proposition}
\begin{proof}
The substitution $f=Ww$ and $V''=-V$ give
\begin{equation}\label{ground}
 Q_{s,b}[Ww]=\int W^2(|w'|^2+A|w|^2)\,\dd t
                 -b\int W|w|^2\,\dd t .
\end{equation}
In particular $Q_{s,0}\ge A I$, whereas $Q_{s,s}=G$.
The levels decrease strictly in $b$, with
$-\lambda_{j,b}\ge1/(s+1)$. This proves existence, uniqueness and
ordering, and excludes $j>N$ for $b<1$. Simplicity gives analyticity.
The congruence \eqref{ground} preserves the zeros of the stream
function, hence the Sturm label. Scaling back to $y$ gives the
weighted eigenvalue formula. The identity
$Q_{s,b}=(1-b/s)Q_{s,0}+(b/s)G$ gives
\[
 Q_{s,b}\ge \big[A-(1-n^{-2})b/s\big]I\qquad(0\le b\le s),
\]
which yields the lower bound on $b_j$.
At $b=1$, the potential $(s-1)/W$ is bounded by one and tends
to zero almost everywhere as $s\downarrow1$. Convergence of the
form is uniform on the unit sphere of the negative spectral subspace
of $G$, which is finite dimensional. Thus $b_N(s)<1$ near one.

Write $B=B_{n,\sigma}(A)$. If $b<B$, then
\begin{equation}\label{gapN}
 \lambda_N(s,b)\ge\frac{b_N(s)-b}{s+1}\ge\frac{B-b}{s+1}.
\end{equation}
This is uniformly positive for bounded $s$, and the limit at infinity
is $A+N^2/n^2>0$. If $b>B$, take $s$ with $b_N(s)<b$.
Then $m_\sigma(b)\le\lambda_N(s,b)<0$.

At equality a uniform upper bound on $|\lambda_{N,b}|$ near $s=1$
is unavailable from the pointwise potential estimate. Instead choose $\widehat b_i=b_N(s_i)\to B$ with $\widehat b_i<1$.
On the span of the first $N$ eigenfunctions of $Q_{s_i,\widehat b_i}$,
\[
 (s_i-\widehat b_i)\int\frac{|f|^2}{s_i+V}\,\dd t
        \le -G[f]\le(q^2-n^{-2})\|f\|^2 .
\]
By min--max, $0\le m_\sigma(B)\le
(q^2-n^{-2})(\widehat b_i-B)/(1-\widehat b_i)\to0$.

\end{proof}

\paragraph{Modified Rayleigh formulation.}
For a real speed with $|c|>1$, let $\rho_j(c,\beta)$ denote the
Dirichlet eigenvalues, in \emph{decreasing} order, of
\[
 \mathcal R_\alpha(c,\beta)
   =\partial_y^2-\alpha^2-\frac{\beta+\kappa c}{c-U}.
\]
The operator $-\mathcal R_\alpha-\kappa I$ is the stream operator
obtained by dividing \eqref{physical} by $U-c$. Rescaling yields
$\rho_j(-\sigma s,\sigma\kappa b)=-\kappa(1+\lambda_j(s,b))$.
Consequently, for each sign,
\[
 \sup_{s>1}\rho_N(-\sigma s,\sigma\kappa b)
  \ \begin{cases}
     <-\kappa & (0\le b<B_{n,\sigma}),\\
     =-\kappa & (b=B_{n,\sigma}),\\
     >-\kappa & (B_{n,\sigma}<b\le1).
  \end{cases}
\]
This characterizes both thresholds even when the supremum is
not attained. The reflection $t\mapsto n\pi-t$ interchanges the
two orientations for even $n$, so in this case the thresholds
have equal magnitude.

\subsection{Real eigenvalues in the velocity range}\label{sec:reals}
We now identify the real eigenvalues that can contribute to the
index for \eqref{orient}. The argument applies to the full block
and, for odd $n$, to each reflection sector. Throughout the rest
of this section assume $0\le b<1$. The root space at speed $c$
is $\bigcup_{r\ge1}\ker(T_b-cI)^r$. After removing the energy
kernel, we define the contribution of a real speed as the maximal
dimension of a subspace of its root space on which $[z,z]\le0$.
The weak inequality includes zero-energy modes at a singular edge.

At $c=-b$ the equation reduces to $Gf=0$ almost everywhere. The
vorticity eigenspace is therefore $\ker H_A$. At resonance it is
spanned by $f_j(t)=\sin(jt/n)$ with $j=nq<n$. If $(T_b+bI)z=f_j$,
then $H_Az=f_j/(V+b)$. The denominator has at least $n-1$ simple
interior zeros, whereas $f_j$ has only $j-1<n-1$. Thus the quotient
cannot lie in $L^2$, and no Jordan chain extends the kernel.

Suppose now that some other real $c>-1$ is an eigenvalue. At
each interior point where $V=c$, equation \eqref{orient} gives
$f/(V-c)\in L^2$ locally because $c+b\ne0$. In particular, $f$
vanishes there. On each component of $\{V<c\}$ the function $h=c-V$
is positive and
\[
 \left(D_A-\frac{V+b}{V-c}\right)h=Ah+b .
\]
The ground-state identity bounds the stream form below by $A$
on this component. Indeed, on a compactly supported function $u$
the form equals $\int h^2|(u/h)'|^2+\int(A+b/h)|u|^2$. Hardy's
inequality extends the bound to $H^1_0$ since the poles have order
at most two. The restriction of $f$ belongs to this space and
satisfies the weak equation, so it vanishes on the component.

This proves the assertion for $c\ge1$. For $-1<c<1$, the set
$\{V<c\}$ is nonempty and every interior crossing is simple.
At each crossing, $f=f'=0$ by $H^2$ regularity. On the other side
we choose a local coordinate with the crossing at $x=0$. Then
$|f''|\le C|f|/x$. Integrating twice gives
$\sup_{0<y<x}|f(y)|/y\le Cx\sup_{0<y<x}|f(y)|/y$.
On a sufficiently short interval the supremum must vanish.
The zero solution thus extends across each crossing.
Only $c=-1$ and $c=-s<-1$ remain to be considered.

\subsection{Counting the nonpositive directions}\label{sec:index}
Let $N_{\rm grow}$ be the sum of the algebraic multiplicities of
the eigenvalues $c$ of $T_b$ with $\operatorname{Im}c>0$.
For real $c\le-1$, let $k(c)$ denote the contribution defined in
Section~\ref{sec:reals}. Thus, after factoring out $\ker H_A$, $k(c)$
is the maximal dimension of a subspace $E$ of the root space at $c$
such that $[z,z]\le0$ for every $z\in E$. We set
\[
 K_{\rm ext}=\sum_{c<-1} k(c),\qquad K_{\rm edge}=k(-1).
\]
The sum runs over the distinct real eigenvalues $c<-1$ of $T_b$,
with no additional factor of algebraic multiplicity.
If $-1$ is not an eigenvalue, then $k(-1)=0$.

\begin{proposition}\label{prop:index}
For $0\le b<1$ the full block satisfies
\begin{equation}\label{app:index}
 N_{\rm grow}+K_{\rm ext}+K_{\rm edge}=N .
\end{equation}
On any of the reflection sectors above the same formula holds
with its own counts and negative index. In particular at $b=0$
one has $N_{\rm grow}=N$.
\end{proposition}
\begin{proof}
Let $\mathcal N=\ker H_A$ and identify the quotient by $\mathcal N$
with $X=\mathcal N^\perp$ in the Hilbert inner product. Relative to
$\mathcal N\oplus X$ we have
\[
 T_b=\begin{pmatrix}-bI&B_0\\0&S\end{pmatrix},\qquad
 B_0=P_{\mathcal N}T_b|_X,\qquad S=P_XT_b|_X .
\]
The induced operator $S$ is bounded and selfadjoint for the
nondegenerate energy on $X$. If $(S+bI)x=0$, then $(T_b+bI)x$
lies in $\mathcal N$. The preceding exclusion of a Jordan chain
forces this image to vanish, hence $x\in X\cap\mathcal N=\{0\}$.
For $c\ne-b$ and $x\in\ker((S-cI)^k)$, the unique lift in
$\ker((T_b-cI)^k)$ is
\[
 x-(-b-c)^{-k}P_{\mathcal N}(T_b-cI)^k x .
\]
Indeed, $(T_b-cI)^k x\in\mathcal N$ and $(T_b-cI)^k$ acts there
as $(-b-c)^k I$. Thus the quotient preserves the energy and the
algebraic multiplicities of isolated eigenvalues away from $-b$.

The norm from $|H_A|$ on this complement is equivalent to the original
norm, since $H_A$ is the identity plus a compact operator. Decompose
the resulting Hilbert space as $X_-\oplus X_+$ with
$[z,z]=-\|z_-\|^2+\|z_+\|^2$, $\dim X_-=d_0<\infty$. We first
construct an invariant nonpositive subspace of dimension $d_0$.
For $R>\|S\|$ the Cayley transform
$U_R=(S-iRI)(S+iRI)^{-1}$ preserves the form and is invertible.
It takes the graph of a contraction $K:X_-\to X_+$ to the graph
of the contraction
\[
 \Phi(K)=(U_{+-}+U_{++}K)(U_{--}+U_{-+}K)^{-1},
\]
where the entries are the blocks of $U_R$. The denominator is
injective, hence invertible, because a nonpositive vector with zero
negative component is zero. The map is continuous for weak convergence
of the finitely many columns of $K$, since the denominator then
converges in matrix norm.

Let $P_m$ be finite-rank orthogonal projections increasing strongly
to $I$ on $X_+$. On the contraction ball into $P_mX_+$, Brouwer's
theorem gives $K_m=P_m\Phi(K_m)$. A weakly convergent subsequence of
columns gives a contraction $K$ with $K=\Phi(K)$, since $P_m$ tends
strongly to $I$ and the columns of $\Phi(K_m)$ are bounded.
The graph is $U_R$-invariant and finite dimensional. On it $I-U_R$
is invertible, so the inverse Cayley formula gives $S$-invariance.

Root spaces are form-orthogonal unless their speeds are conjugate.
This follows by moving powers of $S-cI$ to the second argument.
For a nonreal conjugate pair, the two Riesz subspaces are individually
neutral and pair nondegenerately. Indeed the form adjoint of the
Riesz projection at $c$ is the projection at $\bar c$, by the
resolvent identity for the adjoint. Their joint inertia is $(m,m)$
when the multiplicity at $c$ is $m$. Decompose the restriction of
$S$ to the invariant graph into its finite-dimensional root spaces.
Its part in each nonreal pair has dimension at most $m$, and its
part at each real speed is bounded by the nonpositive count there.
This gives $d_0\le N_{\rm grow}+K_{\rm ext}+K_{\rm edge}$.
Conversely, sum any finite collection of upper half-plane root
spaces and nonpositive subspaces at distinct real speeds. The sum is
direct and nonpositive, so projection onto $X_-$ is injective.
This proves the reverse inequality even if infinitely many real
speeds are present. The argument applies unchanged after restriction
to a reflection sector. At $b=0$ exterior modes are excluded by
\eqref{ground}, and at $c=-1$ the same bound $A$ follows by applying
the ground-state identity to $1+V$ on each component of $\{V>-1\}$,
as above.
\end{proof}

\subsection{The contribution of an exterior contact}\label{sec:contact}
A \emph{contact of label $j$ at height $b$} is a solution of
$b_j(s)=b$ with $s>1$. The next lemma gives the index contribution
of a contact of arbitrary order. It allows us to prove stability at
the threshold without any assumption on the shape of $b_N$.

\begin{lemma}\label{lem:contact}
At a zero $s_0>1$ of a level at fixed $b$, write
$\lambda_j(s,b)=d_\ell(s-s_0)^\ell+O((s-s_0)^{\ell+1})$ with
$d_\ell\ne0$. Its algebraic multiplicity as a speed is $\ell$ and
its real contribution is
\begin{equation}\label{app:order}
 \left\lfloor\ell/2\right\rfloor+
     \mathbf1_{\{\ell\ {\rm odd},\ d_\ell>0\}} .
\end{equation}
\end{lemma}
\begin{proof}
The order is finite by analyticity and the positive limit at infinity.
Choose a real analytic eigenfunction $f(s)$ in the fixed graph domain
of $D_A$, and put $z(s)=D_A f(s)=\sum_{i\ge0}z_i(s-s_0)^i$.
The exact identity
\[
 (T_b+sI)z(s)=\lambda_j(s,b)(s+V)f(s)
\]
gives, with $L=T_b+s_0 I$, the equations $Lz_0=0$,
$Lz_i=-z_{i-1}$ for $1\le i<\ell$, and
$Lz_\ell+z_{\ell-1}=d_\ell(s_0+V)f(s_0)$.
Since $H_A z_0=(b-s_0)f(s_0)/(s_0+V)$, pairing the last equation
with $z_0$ in the energy form gives
\[
 [z_{\ell-1},z_0]=(b-s_0)d_\ell\|f(s_0)\|^2=:a\ne0 .
\]
Moving $L$ between arguments shows that $[z_i,z_k]=0$ for
$i+k<\ell-1$ and $[z_i,z_k]=a$ for $i+k=\ell-1$. These $\ell$
vectors form a nondegenerate chain. Its form-orthogonal complement
is invariant and contains no further eigenvector at this speed by
Sturm simplicity. Thus the chain is the entire root space.
Continuously setting the entries beyond its antidiagonal to zero
leaves the determinant unchanged. The resulting matrix is $a$ times
the reversing permutation matrix, which gives \eqref{app:order}.
\end{proof}

\paragraph{Crossing directions and stability.}
Since $\lambda_{j,b}<0$, the sign of $\lambda_j(s,b)$ agrees with
that of $b_j(s)-b$. At a simple contact the preceding calculation gives
\[
 [z_0,z_0]=(b-s_0)\big(-\lambda_{j,b}\big)
                   b_j'(s_0)\|f(s_0)\|^2 .
\]
Thus a simple crossing contributes one if $b_j'(s_0)>0$ and zero
if $b_j'(s_0)<0$. A quadratic contact contributes one, and
\eqref{app:order} gives the contribution at higher orders.
Wherever $b_j(s)\ge1$, the partial derivative
$\partial_s Q_{s,b}=(V+b)/(s+V)^2$ evaluated at $b=b_j(s)$ is
positive almost everywhere, so $b_j'(s)>0$. By
Proposition~\ref{prop:var}, every curve eventually enters this range.

For $B_{n,\sigma}(A)<b<1$, choose $s_0>1$ such that $b_N(s_0)<b$.
The first $N$ levels are negative there and have positive limits
at infinity. Each must therefore cross zero from below at least once.
By Lemma~\ref{lem:contact}, each such crossing contributes at least
one. Simplicity ensures that the corresponding speeds are distinct.
Equation~\eqref{app:index} then rules out growth.

If a nonreal speed existed at $b=B_{n,\sigma}(A)$, the Riesz
projection associated with a small contour around it would remain
nonzero for nearby larger $b$ by norm continuity of $T_b$. This
contradicts the stability just proved. Hence stability holds at
equality whether or not the infimum is attained.

\begin{lemma}[One contribution per curve]\label{lem:one}
If every stationary point of $b_j$ below one is a nondegenerate
minimum, all exterior contacts on that label at any fixed $0\le b<1$
contribute at most one in total.
\end{lemma}
\begin{proof}
Two strict minima would force a stationary maximum in between.
Since $b_j'>0$ on the tail, the curve is strictly increasing or
decreases to one minimum and then increases. The crossing directions
above give the assertion, including the minimum itself.
\end{proof}

\section{Neutral modes at the velocity edge and exterior contacts}\label{sec:edge}

For the retrograde Bickley jet, Maslowe~\cite{Maslowe} showed that
singular neutral modes with a critical point at the jet center form part
of the stability boundary. In \eqref{profile}, the velocity can attain
the same edge value at several jet centers.

Fix $0\le b<1$ and $0<q<1$. At the velocity edge $c=-1$ we
first determine the variational limits of the ordered exterior
levels. We then ask which zeros of the limiting problem give
vorticity eigenvectors. This requires the corresponding stream
functions to belong to $H^2$. Finally, we compare the edge modes
with the exterior curves to ensure that each nonpositive direction
is counted only once.

\subsection{The singular limit and the cell spectra}
Write $J=(0,n\pi)$, $h=1+V$, $Z=\{t\in J:h(t)=0\}$ and
\[
 \nu=\frac{1+\sqrt{9-8b}}{2},\qquad
 \nu(\nu-1)=2(1-b).
\]
At each $z\in Z$ one has $h(z+y)=y^2/2+O(y^4)$. By continuity and
the one-dimensional Hardy inequality~\cite{HLP},
\begin{gather*}
 W_Z=\{f\in H^1_0(J):f|_Z=0\}
     =\{f\in H^1_0(J):\textstyle\int_J |f|^2/h<\infty\},\\
 \int_J |f|^2/h\le C_n\|f\|_{H^1}^2\quad(f\in W_Z).
\end{gather*}
Thus the form of $Q_e=-\partial_t^2-q^2+(1-b)/h$ on $W_Z$ is the
direct sum of the Friedrichs forms on the cells obtained by cutting
the interval at $Z$. The same inequality gives the density of smooth,
compactly supported functions in the form norm on each cell.

\begin{lemma}[Exterior limit]\label{edge:convergence}
As $s\downarrow1$ at fixed $b<1$, the ordered eigenvalues of $Q_{s,b}$
converge with multiplicities to those of $Q_e$. This also holds
separately in each reflection sector for odd $n$.
\end{lemma}
\begin{proof}
For $\varepsilon=s-1>0$ we have
\[
 0\le \frac{\varepsilon+1-b}{\varepsilon+h}\le 1+\frac{1-b}{h}.
\]
Dominated convergence and polarization give convergence of the forms
uniformly on the unit sphere of every finite-dimensional subspace of
$W_Z$, proving the upper bound by min--max. Along a sequence realizing
the lower limit of the $j$th level, the first $j$ orthonormal
eigenfunctions are bounded in $H^1_0$ by that upper bound. Pass to a
subsequence converging weakly there and uniformly on $\overline J$.
The limits remain orthonormal. For each fixed linear combination,
Fatou's lemma and weak lower semicontinuity put the limit in $W_Z$
and bound its form by the lower limit of the corresponding forms.
Min--max on the limiting span gives the reverse inequality.
Reflection preserves $W_Z$ for odd $n$, and both arguments apply
within each parity.
\end{proof}

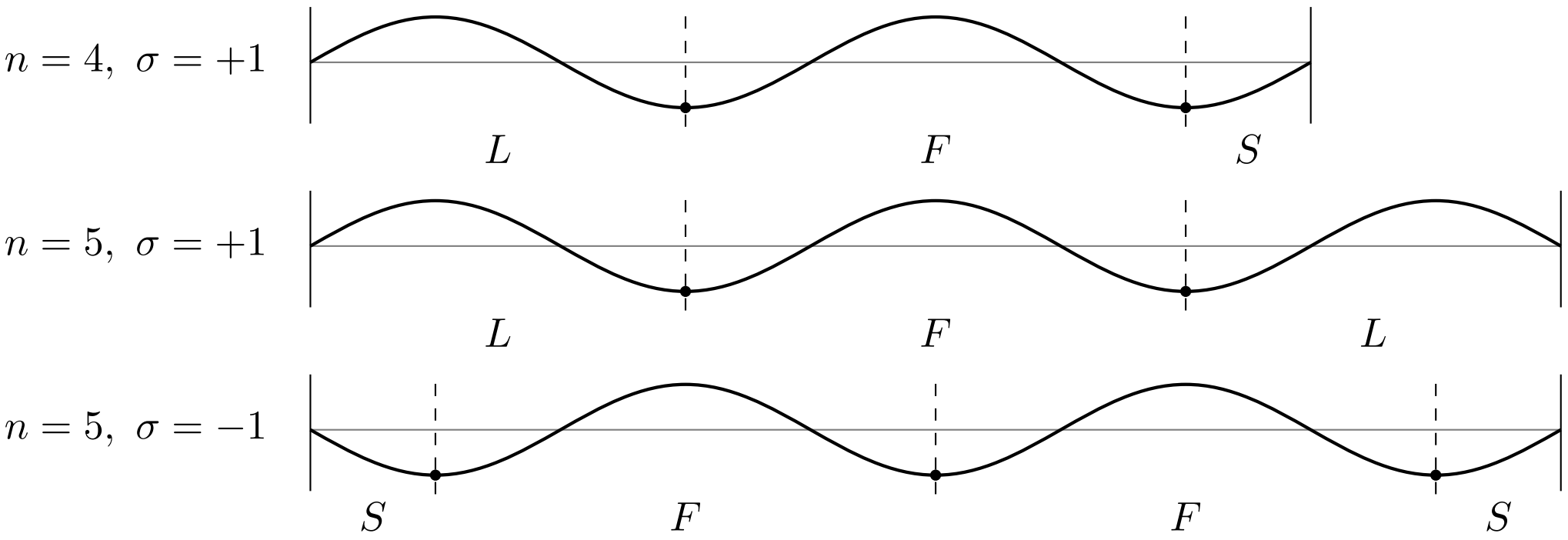
\begin{figure}[tbp]
\centering
\begin{tikzpicture}[x=2.15cm,y=.39cm,font=\small]
\begin{scope}[shift={(0,8.1)}]
\node[anchor=east] at (-.11,0) {$n=4,\ \sigma=+1$};
\draw[thin,black!50] (0,0)--(4,0);
\draw (0,-1.35)--(0,1.22) (4,-1.35)--(4,1.22);
\draw[line width=.8pt] (0,0) sin (0.5,1) cos (1,0) sin (1.5,-1) cos (2,0) sin (2.5,1) cos (3,0) sin (3.5,-1) cos (4,0);
\draw[thin,dashed] (1.5,-1.42)--(1.5,1.04);
\fill (1.5,-1) circle (1.35pt);
\node at (0.75,-1.91) {$L$};
\draw[thin,dashed] (3.5,-1.42)--(3.5,1.04);
\fill (3.5,-1) circle (1.35pt);
\node at (2.5,-1.91) {$F$};
\node at (3.75,-1.91) {$S$};
\end{scope}
\begin{scope}[shift={(0,4.05)}]
\node[anchor=east] at (-.11,0) {$n=5,\ \sigma=+1$};
\draw[thin,black!50] (0,0)--(5,0);
\draw (0,-1.35)--(0,1.22) (5,-1.35)--(5,1.22);
\draw[line width=.8pt] (0,0) sin (0.5,1) cos (1,0) sin (1.5,-1) cos (2,0) sin (2.5,1) cos (3,0) sin (3.5,-1) cos (4,0) sin (4.5,1) cos (5,0);
\draw[thin,dashed] (1.5,-1.42)--(1.5,1.04);
\fill (1.5,-1) circle (1.35pt);
\node at (0.75,-1.91) {$L$};
\draw[thin,dashed] (3.5,-1.42)--(3.5,1.04);
\fill (3.5,-1) circle (1.35pt);
\node at (2.5,-1.91) {$F$};
\node at (4.25,-1.91) {$L$};
\end{scope}
\begin{scope}[shift={(0,0)}]
\node[anchor=east] at (-.11,0) {$n=5,\ \sigma=-1$};
\draw[thin,black!50] (0,0)--(5,0);
\draw (0,-1.35)--(0,1.22) (5,-1.35)--(5,1.22);
\draw[line width=.8pt] (0,0) sin (0.5,-1) cos (1,0) sin (1.5,1) cos (2,0) sin (2.5,-1) cos (3,0) sin (3.5,1) cos (4,0) sin (4.5,-1) cos (5,0);
\draw[thin,dashed] (0.5,-1.42)--(0.5,1.04);
\fill (0.5,-1) circle (1.35pt);
\node at (0.25,-1.91) {$S$};
\draw[thin,dashed] (2.5,-1.42)--(2.5,1.04);
\fill (2.5,-1) circle (1.35pt);
\node at (1.5,-1.91) {$F$};
\draw[thin,dashed] (4.5,-1.42)--(4.5,1.04);
\fill (4.5,-1) circle (1.35pt);
\node at (3.5,-1.91) {$F$};
\node at (4.75,-1.91) {$S$};
\end{scope}
\end{tikzpicture}
\caption{The oriented velocity $V=\sigma\sin t$ plotted against
$t/\pi$. The solid vertical lines mark the channel walls. The dashed
lines through the minima separate the full cells ($F$) from one
another and from the long and short boundary cells ($L,S$).
For even $n$, reflection gives the opposite orientation. For odd
$n$, reversing the orientation changes the lengths of both boundary
cells.}
\label{fig:cells}
\end{figure}

A full cell extends from one velocity minimum to the next. The
two boundary cells meet the channel walls. Their lengths depend
on the signs of the first and last half-periods, as illustrated in
Figure~\ref{fig:cells}. The numbers of cells of each type are
\[
\begin{array}{c|ccc}
 &m_F\ \text{full }(2\pi)&m_L\ \text{long wall }(3\pi/2)
                         &m_S\ \text{short wall }(\pi/2)\\ \hline
 n=2p                  &p-1&1&1\\
 n=2p+1,\ \sigma=+1   &p-1&2&0\\
 n=2p+1,\ \sigma=-1   &p&0&2
\end{array}
\]

Let $x$ denote half the distance from a chosen singular endpoint.
Then $h=2\sin^2 x$ and
\[
 4(Q_e+q^2)=-\partial_x^2+\nu(\nu-1)\csc^2x=:L_\nu.
\]
On the full interval $(0,\pi)$ the eigenvalues of $L_\nu$ are
$(\nu+k)^2$, $k=0,1,\ldots$. Indeed, conjugation by $\sin^\nu x$
followed by the substitution $y=\cos x$ gives the polynomial operator
\[
 -(1-y^2)\partial_y^2+(2\nu+1)y\partial_y+\nu^2 .
\]
Its matrix in the monomial basis is triangular with the indicated
distinct diagonal entries. Hence there is a unique monic
eigenpolynomial of each degree. The corresponding eigenfunctions
satisfy the Friedrichs condition and are complete by the density of
polynomials in $L^2((-1,1),(1-y^2)^{\nu-1/2}\,\dd y)$.

Let $\rho_\nu^2$ denote the lowest eigenvalue of $L_\nu$ on
$(0,3\pi/4)$ with Dirichlet data at the wall. Comparison with
$(0,\pi)$ and $(0,\pi/2)$ gives $\nu<\rho_\nu<\nu+1$.
The ground states on the two comparison intervals are
$\sin^\nu x$ and $\sin^\nu x\cos x$, respectively. Both inequalities
are strict because a ground state extended by zero vanishes on
an open set and hence cannot be a ground state on the larger
interval. On a short cell the lowest Dirichlet eigenvalue of the
kinetic operator is $4$ in the variable $t$. The first groups of
limiting eigenvalues are therefore
\begin{equation}\label{edge:locations}
 \lambda_j(1+,b)=
 \begin{cases}
  \nu^2/4-q^2,& 1\le j\le m_F,\\
  \rho_\nu^2/4-q^2,&m_F<j\le m_F+m_L .
 \end{cases}
\end{equation}
All remaining levels are positive by comparison with the second
eigenvalue on a full cell and the lower bound for a short cell.

\paragraph{Limits of the neutral heights.}
The min--max principle shows that $\nu\mapsto\rho_\nu$ is strictly
increasing. The Hardy bound on the fixed cell domain gives continuity
down to $\rho_1=4/3$. Set $e_q=1+q-2q^2$. For $q>2/3$, let $b_w$
be the unique height in $(0,1)$ such that $\rho_{\nu(b_w)}=2q$.
Since $\rho_\nu>\nu$, we have $b_w>e_q$. For every active $j$,
\begin{equation}\label{edge:heights}
 b_j(1+)=
 \begin{cases}
 e_q,&j\le m_F,\quad q>1/2,\\
 b_w,&m_F<j\le m_F+m_L,\quad q>2/3,\\
 1,&\text{otherwise}.
 \end{cases}
\end{equation}
In the first two cases, fix values of $b$ on either side of the
limiting zero. They bracket $b_j(s)$ near the edge by
Lemma~\ref{edge:convergence} and the strict decrease of
$\lambda_j(s,b)$ in $b$. In all other cases the limit is positive
for each fixed $b<1$, while $b_j(s)<s$ gives the upper bound.

The order of the limits matters. Letting $b\uparrow1$ in the edge
form gives the free form on $W_Z$ by Hardy's inequality. Setting
$b=1$ first gives the free limit on all of $H^1_0(J)$, since
$\varepsilon/(\varepsilon+h)$ is bounded and tends to zero almost
everywhere.

\subsection{Edge eigenvectors and the sign of the energy}
The stream function of an edge eigenvector satisfies
$(1-b)f/h=f''+q^2f\in L^2$ and hence belongs to the Friedrichs
kernel. To decide which elements of this kernel yield eigenvectors,
consider the indicial equation $r(r-1)=2(1-b)$ at a singular
endpoint. The power series at zero gives the regular solution
$x^\nu(1+O(x^2))$. Reduction of order gives a second solution
with leading power $x^{1-\nu}$, which excludes it from $H^1$.

On each cell where the solution is nonzero, its second derivative
therefore has a nonzero leading term of order $x^{\nu-2}$. It
belongs to $L^2$ exactly when $\nu>3/2$, or equivalently $b<5/8$.
At equality the squared norm diverges logarithmically. For $b<5/8$,
both $f$ and $f'$ vanish at the cuts, so each cell solution in the
kernel extends independently by zero to an $H^2$ solution. At $b=0$
all limiting levels are positive.

No nonzero edge eigenvector $z_0=D_A f_0$ admits a Jordan
extension. On a cell where the mode is nonzero, $3/2<\nu<2$ and
$z_0=(V+b)f_0/h\sim Cx^{\nu-2}$ with $C\ne0$ near the cut.
If $(T_b+I)z=z_0$ in $L^2$, then $hz=z_0+(V+b)D_A^{-1}z$.
The last term is bounded, so the squared modulus of the putative
solution has a nonintegrable singularity of order $x^{2\nu-8}$.
This excludes such a $z$.

For an edge eigenvector $z=D_A f$ the relations
$z=(V+b)f/(1+V)$ and $H_A z=z-f$ give
\begin{equation}\label{edge:energy}
 \ip{H_A z}{z}=(b-1)\mathcal D[f],\qquad
 \mathcal D[f]=\int_J\frac{V+b}{(1+V)^2}|f|^2\,\dd t .
\end{equation}
Distinct cell modes have disjoint supports up to sets of measure zero, so
the energy is diagonal in the cell basis. Each cell mode that gives a
vorticity eigenvector and satisfies $\mathcal D[f]\ge0$ contributes one
nonpositive direction, including the case of equality. For a long wall
mode at $b_w$, write $\mathcal D_L=\mathcal D[f_L]$, where $f_L$ is
normalized to equal one at the junction of the positive lobe and the
negative half-lobe. We shall distinguish between $\mathcal D_L<0$ and
$\mathcal D_L\ge0$.

On a full cell at $b=e_q$ take $f=\sin^\nu x$ and set
$J_a=\int_0^\pi\sin^a x\,\dd x$. For $\nu>3/2$, integration by parts
gives $J_{a+2}/J_a=(a+1)/(a+2)$ at $a=2\nu-4$. Thus
\[
 \mathcal D[f]=J_{2\nu-2}-\tfrac14\nu(\nu-1)J_{2\nu-4}
     =\frac{(2-\nu)(\nu^2-3)}{4(\nu-1)}J_{2\nu-4}.
\]
Since $\nu=2q$ on this curve, whenever the mode exists its energy
is negative for $A<1/4$, zero for $A=1/4$ and positive for $A>1/4$.

\begin{lemma}[Ground state on a long boundary cell]\label{edge:long}
One has $\rho_\nu>\sqrt3$ for $\nu\ge3/2$. Consequently for
$A\ge1/4$ there is no actual long wall mode. For $A>1/4$ the entire
edge index vanishes.
\end{lemma}
\begin{proof}
It suffices to show that the regular solution of $L_{3/2}F=3F$
stays positive through $3\pi/4$. Write $F=\sin^{3/2}x\,U(z)$,
$z=(1-\cos x)/2$. The polynomial operator above gives
\begin{gather*}
 z(1-z)U''+(2-4z)U'+\tfrac34U=0,\qquad
 U=\sum_{m\ge0}a_m z^m,\\
 a_0=1,\qquad
 a_{m+1}=\left(1-\frac{11}{4(m+1)(m+2)}\right)a_m .
\end{gather*}
All coefficients after the constant are negative. On our interval
$0\le z\le(2+\sqrt2)/4<.854$. Successive multiplication using $.854$
and rounding up gives the following upper bounds for
$4000|a_m|z^m$ for $m=1,\ldots,7$,
\[
 1281,\quad593,\quad391,\quad289,\quad225,\quad180,\quad147 .
\]
The remaining sum in the same units is less than $6\cdot147$ since
$.854<6/7$. The total is at most $3988<4000$. Hence $F$ is positive
up to and including the wall. The ground-state identity gives
$L_{3/2}\ge3$ there, first on compactly supported tests and then by
density. Equality as an eigenvalue would require the regular solution
to vanish at the wall. This proves the bound, and the assertions
follow from \eqref{edge:locations} and \eqref{edge:energy}.
\end{proof}

\begin{table}[htbp]
\centering
\caption{Ground levels at the velocity edge for $0\le b<1$.
At each limiting zero, the last two columns specify when the
stream function has the required regularity and when the cell
contributes one direction to $K_{\rm edge}$. The entry for a long
cell uses the energy sign computed in
Section~\ref{sec:transition}.}\label{tab:edge}
\medskip
\small
\renewcommand{\arraystretch}{1.24}
\begin{tabular}{@{}llll@{}}
\hline
Cell & Limiting zero & $H^2$ stream function & One index direction\\
\hline
Full & $b=e_q,\ q>1/2$ & $q>3/4$ & $A\le1/4$\\
Long wall & $b=b_w,\ q>2/3$ & $b_w<5/8$ & $A\le A_*$\\
Short wall & None & None & Never\\
\hline
\end{tabular}
\end{table}

Table~\ref{tab:edge} separates the existence of a limiting zero
from its contribution to the index. A limiting zero need not
yield square-integrable vorticity. For example, $\rho_1=4/3$ implies
$b_w\uparrow1$ as $q\downarrow2/3$, whereas a long-cell mode
requires $b_w<5/8$. A mode of positive energy contributes
nothing to the index. At equality in the last column, the energy
vanishes and the mode contributes one direction. For long cells
the count below uses only the condition $\mathcal D_L\ge0$ for an
actual mode. We can therefore postpone its characterization in
terms of $A_*$ until the count is complete.

\subsection{The curvature criterion and the reduction to interfaces}\label{sec:loss}
For fixed $0<b<1$, we call a point at which
$\lambda_j(s,b)=\lambda_{j,s}(s,b)=0$ with $s>1$ a
\emph{stationary neutral}. Since $\lambda_{j,b}<0$, the equivalent
conditions on the curve are $b_j(s)=b$ and $b_j'(s)=0$.
Differentiating $\lambda_j(s,b_j(s))=0$ twice at such a point gives
\begin{equation}\label{shape}
 b_j''(s)=-\frac{\lambda_{j,ss}(s,b)}{\lambda_{j,b}(s,b)},\qquad
 \lambda_{j,b}=-\frac{\int |f|^2/(s+V)}{\int |f|^2}<0 .
\end{equation}
Here $f$ is the corresponding real Dirichlet eigenfunction. Thus the
sign of the second derivative of the level with respect to speed
determines the sign of the curvature of the neutral curve.

\begin{proposition}[Shape of the active curves]\label{prop:curvature}
Assume $0<A<1-n^{-2}$. At every stationary neutral,
$\lambda_{j,ss}>0$ and hence $b_j''>0$ for the following labels.
\begin{itemize}
\item For even $n$, take every $1\le j\le N$.
\item For odd $n=2p+1$, $p\ge2$, take
$1\le j\le N-2$ with $j\equiv N\pmod2$.
\end{itemize}
In either orientation, for every $n\ge2$ and $q\ge\sqrt3/2$,
there are no stationary neutrals on the labels $1\le j\le m_F$,
where $m_F$ is the number of full cells in Section~\ref{sec:edge}.
\end{proposition}

The first two assertions allow us to apply Lemma~\ref{lem:one}
to the indicated labels. The last ensures that the full-cell modes
at the edge replace missing exterior contributions. We prove the
proposition in Sections~\ref{sec:construction}--\ref{ord}.
Here we derive the interface description used both in that proof
and in the analysis of the boundary cells. The derivation is
independent of the index formula.

\paragraph{The Dirichlet-to-Neumann matrix.}
We call the interval between consecutive zeros of $\sin t$ a
\emph{lobe}. In what follows we write
\[
 W=s+V,\qquad\delta=s-b,\qquad P=\frac{\delta}{W},\qquad
 G=-\partial_t^2-q^2,\qquad Q=Q_{s,b}=G+P .
\]
Each lobe has length $\pi$, so the lowest Dirichlet eigenvalue
of the kinetic operator is one. Hence both $G$ and $Q$ are strictly
positive on functions that vanish at every junction. For prescribed
values at the $n-1$ interior junctions, the quadratic form of $Q$
therefore has a unique minimizer. We call it the \emph{lift} of
the junction values. It satisfies $Qf=0$ on each open lobe.
The minimum is a quadratic form in the junction values, represented
by a real symmetric matrix $\mathsf H$.

By integration by parts, $\mathsf H$ maps the junction values to
the sums of the outward derivatives of the lifts on the two adjacent
lobes. Its kernel thus corresponds exactly to modes whose derivatives
match across all junctions. More generally, the lift is orthogonal
in the quadratic form to every function with zero junction values.
Since the form is positive on the latter subspace, $\mathsf H$ and
$Q$ have the same negative index and nullity. Letting
$F_1<\cdots<F_{n-1}$ denote the ordered eigenvalues of $\mathsf H$,
we obtain
\begin{equation}\label{interface:sign}
 \sgn\lambda_j(s,b)=\sgn F_j(s,b)\qquad(1\le j\le n-1).
\end{equation}
The eigenvalues are simple because in junction order the matrix
is tridiagonal with nonzero off-diagonal entries, as we show next.

In the interface formulas, $h$ denotes the common diagonal entry
of $\mathsf H$. Measure distance $x\in[0,\ell]$, $\ell=\pi/2$,
from the extremum of a lobe toward its endpoint. For each potential
$M_\pm=\delta/(s\pm\cos x)$, let $e_\pm,o_\pm$ solve
$-z''+(M_\pm-q^2)z=0$ with $e_\pm'(0)=o_\pm(0)=0$ and
$e_\pm(\ell)=o_\pm(\ell)=1$. Set
\[
 E_i=e_i'(\ell),\ O_i=o_i'(\ell),\quad
 u=(O_+-E_+)/2,\quad v=(O_--E_-)/2,\quad
 h=O_++O_--u-v,\quad r=v/u .
\]
On a full lobe the matrix mapping endpoint values to outward
derivatives has diagonal entries $(O_i+E_i)/2$ and off-diagonal
entries $-u$ or $-v$. To compute the transmission coefficients
$u,v$, take the reciprocals of the values at $\pi$ of the respective
solutions with initial data $(0,1)$ at the left endpoint. Here the
coordinate measures distance from that endpoint.

Comparison gives $0<v<u$ and hence $0<r<1$. Indeed, each solution
is positive on $(0,\pi]$ by comparison with $\sin(qt)/q$. Increasing
the potential from $M_+$ to $M_-$ strictly increases the value at the
right endpoint, as follows by differentiating the Wronskian of the
two solutions.

\paragraph{Ordering the eigenvalues.}
For $n=2p+1$, order the odd junctions before the even ones.
Each junction lies between two lobes of opposite signs. Thus
$\mathsf H$ and the matrix $D$ coupling odd and even junctions
take the form
\[
 \mathsf H=\begin{pmatrix} h I&-D\\-D^T&h I\end{pmatrix},\qquad
 D=\begin{cases}vI+uS&(\sigma=+1),\\ uI+vS&(\sigma=-1),\end{cases}
 \qquad S e_i=e_{i+1}\ (i<p),\quad S e_p=0 ,
\]
where $S$ is the $p$ by $p$ lower shift. Let
$\phi_1(r)>\cdots>\phi_p(r)>0$ denote the singular values of $D/u$.
They are positive because the matrix is invertible, and simple
because its Gram matrix is irreducible and tridiagonal. The
interface eigenvalues in increasing order are
$h-u\phi_1,\ldots,h-u\phi_p,h+u\phi_p,\ldots,h+u\phi_1$.
Consequently,
\begin{equation}\label{F:odd}
 F_j=\begin{cases}
 h-u\phi_j(r),&1\le j\le p,\\
 h+u\phi_{2p+1-j}(r),&p+1\le j\le 2p .
 \end{cases}
\end{equation}
In particular, the smallest singular value enters the levels with
labels $p$ and $p+1$ with opposite signs. In the positive orientation
this pair of levels accounts for the two long boundary cells.

For $n=2p$, reflection allows us to take $V=\sin t$.
The coupling matrix $D$ now has $p$ rows and $p-1$ columns, with
$De_i=v e_i+u e_{i+1}$. The tridiagonal matrix $D^TD$ has diagonal
entries $u^2+v^2$ and adjacent off-diagonal entries $uv$. Its sine
eigenvectors give
\begin{equation}\label{F:even}
 F_j=\begin{cases}
 h-u\phi_j(r),&j<p,\\
 h,&j=p,\\
 h+u\phi_{2p-j}(r),&p<j\le2p-1 ,
 \end{cases}
 \quad \phi_k(r)=\sqrt{1+r^2+2r\cos(k\pi/p)},\quad 1\le k<p .
\end{equation}
For $p=1$ the only eigenvalue is $F_1=h$. The unpaired eigenvalue
$h$ corresponds to the single long boundary cell when the number of jets is even.

\paragraph{Comparison of the two orientations for odd $n$.}
\phantomsection\label{sec:odd-order-proof}
To prove \eqref{cmp:order}, fix $n=2p+1$, an active value of $A$,
$s>1$ and $0<b<1$. Superscripts $+$ and $-$ distinguish the two
matrices and their ordered eigenvalues. Both orientations have
the same coefficients $h,u,v$. Since $S^TS=I-e_pe_p^T$, the two
coupling matrices satisfy
\[
 (D^-)^TD^--(D^+)^TD^+
   =(u^2-v^2)(I-S^TS)=(u^2-v^2)e_pe_p^T .
\]
Every singular value of $D^-$ strictly exceeds the corresponding
singular value of $D^+$ in this ordering. To prove strictness,
interpolate between the Gram matrices by adding $\tau e_pe_p^T$
to $(D^+)^TD^+$ for $0\le\tau\le u^2-v^2$. The tridiagonal matrix
has off-diagonal entries $uv>0$. Each eigenvalue is simple, and
the recurrence starting at the last row shows that every normalized
eigenvector $x$ satisfies $x_p\ne0$. Simplicity and nonvanishing
also hold for $p=1$. The derivative of each eigenvalue with respect
to $\tau$ is therefore $|x_p|^2>0$. Taking square roots and using
\eqref{F:odd} gives
\[
 F_j^-(s,b)<F_j^+(s,b)\quad(1\le j\le p),\qquad
 F_j^-(s,b)>F_j^+(s,b)\quad(p<j\le 2p).
\]

Set $B_\pm=|\beta_{\rm cr}^\pm|/\kappa$. To obtain a strict
inequality between the infima, we compare the two levels at a
minimizer for the appropriate orientation.

If $N\le p$, the positive threshold is attained at some $s_+>1$
by Theorem~\ref{thm:onset}. Indeed, the only possible exception
for odd $n$ would require $n=3$ and $A\le A_*$, in which case
$N=2>p$. At $(s_+,B_+)$ we have $F_N^+=0$ and $F_N^-<0$.
By \eqref{interface:sign}, the corresponding level $\lambda_N^-$
for the negative orientation is strictly negative. Since it decreases
strictly in $b$ and vanishes at $b_{N,-}(s_+;A)$,
\[
 B_-\le b_{N,-}(s_+;A)<B_+ .
\]
If $N>p$, we use the negative threshold, which is always attained
for odd $n$. At its minimizer $(s_-,B_-)$ we have $F_N^-=0$ and
$F_N^+<0$, so the same argument gives $B_+\le b_{N,+}(s_-;A)<B_-$.
This comparison also covers the case in which the positive
infimum is approached only as $s\downarrow1$. Finally, $N>p$
holds precisely when $A+(p+1)^2/n^2<1$, which determines the
direction of the inequality at the jump.

\subsection{Convexity at fixed boundary values}
The speed variable
\[
 \eta=-1/\delta,\qquad P^{-1}=1-\eta(b+V),\qquad
 \frac{\dd s}{\dd\eta}=\delta^2
\]
makes the reciprocal potential affine. A dot denotes differentiation
with respect to $\eta$ at fixed $b,q$. The scalar estimate below
will control $h$ at the edge. We shall use the matrix estimate later
to control both transmission coefficients.

\begin{lemma}[Response at fixed boundary values]\label{lem:gram}
For any of the four responses $D_*=E_i,O_i$, let $D_*^0$ be the
free response obtained by setting the potential $M_i$ equal to zero.
Then
\begin{equation}\label{gram}
 \dot D_*^2\le(D_*-D_*^0)\ddot D_*/2,\qquad \ddot D_*>0 .
\end{equation}
More generally, let $\mathsf M$ map the two endpoint values of a
half-lobe to the outward derivatives, with free counterpart
$\mathsf M_0$. Then $\Delta=\mathsf M-\mathsf M_0\succ0$ and
$\ddot{\mathsf M}/2\succeq\dot{\mathsf M}\Delta^{-1}\dot{\mathsf M}$.
\end{lemma}
\begin{proof}
We treat the scalar and matrix problems together.
We may prescribe both endpoint
values, or prescribe just the interface value with the homogeneous
even or odd condition at the center. Write $J$ for the free lift of
these data and $G_D$ for the free operator with the corresponding
homogeneous conditions. Its lowest kinetic eigenvalue is $4$ for
two Dirichlet ends and $1$ for the mixed problem, so $G_D>0$.
Let $f_x$ be the physical lift with boundary data $x$. Its difference
from $Jx$ has homogeneous data, so
$f_x=Jx-G_D^{-1}P f_x$. Thus $P f_x=L^{-1}Jx$ with
$L=G_D^{-1}+P^{-1}$. Pairing $f_x$ with the free lift in the form
of $Q$ gives, with $k=b+V$ on this piece,
\[
 L=G_D^{-1}+I-\eta k,\qquad
 \Delta=\mathsf M-\mathsf M_0=J^*L^{-1}J .
\]
Put $U=L^{-1/2}J$ and $Z=L^{-1/2}kL^{-1}J$. Since the lift is
injective and $L>0$, $\Delta=U^*U>0$. The free data are independent
of $\eta$. Differentiating $L^{-1}$ twice gives
\[
 \dot{\mathsf M}=U^*Z=Z^*U,\qquad
 \ddot{\mathsf M}/2=Z^*Z .
\]
The operator $U(U^*U)^{-1}U^*$ is the orthogonal projection onto
$\operatorname{ran}U$. Consequently
\begin{equation}
 \boxed{\quad
 \frac{\ddot{\mathsf M}}2-\dot{\mathsf M}\Delta^{-1}\dot{\mathsf M}
 =Z^*\big[I-U(U^*U)^{-1}U^*\big]Z\succeq0 .
 \quad}\label{matrixgram}
\end{equation}
For a single trace this gives \eqref{gram}, with strict positivity of
$\ddot D_*$ because multiplication by $k$ is injective on $L^2$
and the unit lift is nonzero. For two traces \eqref{matrixgram}
controls both components of the differentiated response, even when
the trace being tested is fixed.
\end{proof}
In particular, $h=(E_++O_++E_-+O_-)/2$ is strictly convex in
$\eta$. So is any linear combination of the four responses with
fixed nonnegative coefficients, at least one of them positive.
For an individual eigenvalue $F_j$, however, the coefficients can
vary with $\eta$. Establishing its curvature therefore requires a
further argument.

\subsection{Exclusion of exterior contacts by the boundary modes}\label{sec:boundary}
Only the ground states on long boundary cells still have an
undetermined energy sign. We can count these states before computing
that sign by showing that a nonpositive edge energy excludes the
corresponding exterior contact.

The transmission calculation in Lemma~\ref{bd:flat} is local and
applies at every actual long-cell resonance. We first apply it to
the two long cells for an odd number of jets and later to the single
long cell for an even number of jets.

Let $n=2p+1$ with $p\ge2$, $\sigma=+1$ and $0<A\le1/4$.
Then $N\ge p+2$ because $(2p+1)\sqrt3/2>p+2$.
At an actual long-cell resonance $b=b_w$, the two boundary ground
states occupy the limiting labels $p,p+1$ by Section~\ref{sec:edge}.
When normalized to equal one at the lobe junction, they have the same
energy $(b_w-1)\mathcal D_L$. To count these modes when
$\mathcal D_L\ge0$, we must exclude exterior contacts on the
corresponding labels used in the index count. The case $\mathcal D_L=0$ requires an
estimate beyond first order.

\paragraph{Transmission through a minimum.}
Fix an actual long-cell resonance $b=b_w$, so the vorticity is
square integrable and $0<b_w<5/8$.
On a negative lobe parametrized by $(0,\pi)$, set
$g=1-\sin t$, $\mu=1-b$ and
$R_\varepsilon=(\mu+\varepsilon)/(g+\varepsilon)$ for $s=1+\varepsilon$.
Let $M_\varepsilon$ be the matrix representing the minimum energy of
$-\partial_t^2-q^2+R_\varepsilon$ as a quadratic form in the prescribed
endpoint values. At $\varepsilon=0$, use the two Friedrichs problems
obtained by cutting the lobe at $\pi/2$.

\begin{lemma}\label{bd:flat}
The right derivative at zero of $M_\varepsilon$ is a scalar matrix.
For a real endpoint vector $z\in\R^2$ and its minimizing lift $f_z$ at zero,
\[
 z^T M'_{0+}z=\int_0^\pi \frac{g-\mu}{g^2}|f_z|^2\,\dd t .
\]
In particular the transmission $v$ defined in Section~\ref{sec:loss} is
$o(\varepsilon)$.
\end{lemma}

\begin{proof}
The zero-data form is coercive by $q<1$. The two unit lifts at
$\varepsilon=0$ are reflections with disjoint interiors of support.
Their exponent $\nu>3/2$ at the cut gives $f_z/g\in L^2$ and
$f_z\in H^2(0,\pi)$, since the values and first derivatives vanish
at the cut. Hence the residual of $f_z$ in the regular equation is
\[
 r_\varepsilon=(R_\varepsilon-R_0)f_z
   =\frac{\varepsilon(g-\mu)}{g(g+\varepsilon)}f_z
\]
without a point mass. For the regular operator $Q_{\varepsilon,D}$
with zero endpoint data the new minimizer is
$f_z-Q_{\varepsilon,D}^{-1}r_\varepsilon$. Completing the square gives
\[
 z^T(M_\varepsilon-M_0)z
 =\int_0^\pi(R_\varepsilon-R_0)|f_z|^2\,\dd t
 -\ip{r_\varepsilon}{Q_{\varepsilon,D}^{-1}r_\varepsilon}.
\]
Since $Q_{\varepsilon,D}\ge R_\varepsilon>0$ in form order,
\[
 0\le \frac{\ip{r_\varepsilon}{Q_{\varepsilon,D}^{-1}r_\varepsilon}}
                   {\varepsilon}
 \le \int_0^\pi
 \frac{\varepsilon}{(\mu+\varepsilon)(g+\varepsilon)}
          \frac{(g-\mu)^2|f_z|^2}{g^2}\,\dd t\longrightarrow0 .
\]
The first factor is bounded by $1/\mu$ and tends to zero almost
everywhere. The first integral in the preceding identity, divided by
$\varepsilon$, also converges by domination by a constant times
$|f_z/g|^2$. This proves the formula. Disjoint support and reflection
make both $M_0$ and $M'_{0+}$ scalar matrices. Their off-diagonal
entries vanish, while that of $M_\varepsilon$ is $-v$.
\end{proof}

\begin{proposition}\label{bd:replacement}
If $\mathcal D_L\ge0$, then $b_{p+1}(s)>b_w$ for every $s>1$.
The same holds for $b_p$ if every stationary point of this curve
below height one is a strict minimum. This condition holds whenever
$p\equiv N\pmod 2$.
\end{proposition}

\begin{proof}
The interface diagonal $h$ at the first junction is the sum of the
incident diagonal responses. At $s=1$ the two lifts at unit junction
value form the boundary ground state, since its restrictions solve
the two uniquely solvable fixed-data problems. Matching derivatives
gives $h(1+,b_w)=0$. On the positive lobe the coefficients are
regular up to $s=1$, and differentiation of the minimum integrates
$\partial_s P=(V+b)/(s+V)^2$ against the squared lift.
Adding Lemma~\ref{bd:flat} gives $h_s(1+,b_w)=\mathcal D_L$.

In $\eta=-1/(s-b)$ the right derivative at $\eta_1=-1/\mu$ is
therefore $\mu^2\mathcal D_L\ge0$. By \eqref{gram},
$h=(E_++O_++E_-+O_-)/2$ is strictly convex in $\eta$.
The positive-lobe terms have strictly positive second derivatives
even at $\eta_1$, since the proof of \eqref{gram} there uses
bounded positive $P,P^{-1}$ and $b+V>0$. Thus $h>0$ for all $s>1$
and $h(1+\varepsilon,b_w)\ge c\varepsilon^2$ for some $c>0$
and small $\varepsilon>0$. Indeed one may subtract a small positive
multiple of $(\eta-\eta_1)^2$ near the endpoint and still have
convexity, and $\eta-\eta_1=\varepsilon/(\mu(\mu+\varepsilon))$.

The singular value separating the two labels is the smallest one
of $D=vI+uS$. Applying $D$ to the vector with entries
$(-v/u)^{p-i}$, $1\le i\le p$, leaves only its first component
nonzero. The vector has norm at least one, so
\[
  0<u\phi_p(r)\le v^p/u^{p-1}=o(\varepsilon^2),
\]
by Lemma~\ref{bd:flat}, $p\ge2$ and the positive limit of the regular
transmission $u$. Thus $h+u\phi_p$ is positive everywhere and
$h-u\phi_p$ is positive near the edge. By \eqref{F:odd} and the inertia identity \eqref{interface:sign}, the corresponding full levels $\lambda_{p+1}(s,b_w)$
and $\lambda_p(s,b_w)$ are positive on the same respective ranges.

Strict decrease in $b$ gives the stated upper-label inequality and
$b_p(s)>b_w$ near one. Moreover, for $i=p,p+1$,
\[
 |b_i(s)-b_w|\le(s+1)|\lambda_i(s,b_w)|\longrightarrow0
 \quad(s\downarrow1)
\]
by $-\partial_b Q_{s,b}\ge (s+1)^{-1}I$, min--max and cut-cell
convergence. A return of $b_p$ to $b_w$ would now force an interior
local maximum. Where $b_p\ge1$, the partial derivative
$\partial_s P=(V+b_p)/(s+V)^2$ is positive almost everywhere,
so implicit differentiation gives $b_p'>0$. Below one the hypothesis
excludes a maximum. Finally, when $p\equiv N\pmod2$ the inequality
$p\le N-2$ lets us apply Proposition~\ref{prop:curvature} at every such stationary
point.
\end{proof}

\section{The stability boundary and the onset of instability}\label{sec:odd}

Assuming Proposition~\ref{prop:curvature}, we now prove the main
results of the introduction. For even $n$ we count all growing
modes with algebraic multiplicity, including at coincident thresholds.
For odd $n$ it suffices to find one growing mode in the reflection
sector containing the last active label $N$.

For odd jets this choice of sector reduces the number of curves
for which we need a curvature estimate. Below the terminal infimum,
$b_N$ has no contact. We need only bound the contributions of the
remaining labels $N-2,N-4,\ldots$ in the same sector. If the terminal
infimum is attained, the lower labels together account for
$N-1$ directions in the full index. As we show in
Section~\ref{sec:onset}, the single remaining direction forces a
quadratic contact. Thus no a priori curvature estimate for $b_N$
is needed in the odd case.

\subsection{Odd jets and the symmetry of the last active label}
Let $n=2p+1$ with $p\ge1$ and write $B=B_{n,\sigma}(A)$.
Reflection about $n\pi/2$ commutes with the operators in
\eqref{orient} and \eqref{pencil}. Simplicity and the nodal count
imply that the $j$th eigenfunction has parity $(-1)^{j+1}$.
For the reflection sector containing label $N$, set
\[
 \mathcal J_*=\{1\le j\le N:j\equiv N\pmod2\},\qquad
 d_*=\#\mathcal J_*=\lceil N/2\rceil .
\]
By Proposition~\ref{prop:index} the counts in this sector satisfy
\begin{equation}\label{app:sector}
 N_{\rm grow,*}+K_{\rm ext,*}+K_{\rm edge,*}=d_* .
\end{equation}

\begin{proposition}\label{odd:count}
For $0\le b<B$ there is a growing mode in this sector.
If $p\ge2$ the terminal infimum is attained at an exterior speed.
\end{proposition}
\begin{proof}
At $b=0$ the algebraic growing count in each sector equals its own
negative index by Proposition~\ref{prop:index}. In the selected sector
this is $d_*\ge1$.
For $0<b<B$ the terminal curve is absent. If $d_*=1$, its level
is the lowest in the sector. By \eqref{gapN} the level stays
uniformly positive near $s=1$. Lemma~\ref{edge:convergence} thus
excludes an edge mode in that sector, and \eqref{app:sector}
gives growth. This includes all active 3-jets.

For $p\ge2$ we prove the following stronger implication at every
$0<b<1$. If the terminal label has no exterior contact at height
$b$, then $N_{\rm grow,*}\ge1$. Every other label in $\mathcal J_*$
has positive curvature at stationary contacts by Proposition~\ref{prop:curvature},
and contributes at most one by Lemma~\ref{lem:one}. Thus
$K_{\rm ext,*}\le d_*-1$. If $A>1/4$, the edge index vanishes
by Lemma~\ref{edge:long}. Assume $0<A\le1/4$. Then
$(2p+1)q\ge(2p+1)\sqrt3/2>p+2$, so $N\ge p+2$.
Every possible nonpositive edge direction lies below label $N$.

\emph{Full cells.} At $b=e_q$ the $m_F$ full-cell grounds have nonpositive energy,
including equality at $A=1/4$, and the ground levels on the boundary cells are strictly positive.
Reflection reverses the order of the full cells. Their positive
ground states can be chosen in reflected pairs, with a central
ground even if present. Thus the even and odd dimensions are
$\lceil m_F/2\rceil$ and $\lfloor m_F/2\rfloor$. In particular
\[
 K_{\rm edge,*}=|\mathcal J_*\cap\{1,\ldots,m_F\}|.
\]
For these labels Proposition~\ref{prop:curvature} excludes stationary
contacts below one, since $q\ge\sqrt3/2$. Their
curves are strictly increasing by the tail sign, and start at $e_q$
by \eqref{edge:heights}. None has an exterior contact at $e_q$.
This assigns each edge direction to a different absent label.

\emph{Long boundary cells.} Only the positive orientation can have a
pair of long boundary cells.
At $b=b_w$ the limiting zeros occupy labels $p,p+1$. If actual
modes exist and $\mathcal D_L\ge0$, the symmetric and antisymmetric
combinations contribute one in each parity. Exactly one of $p,p+1$
belongs to $\mathcal J_*$. Proposition~\ref{bd:replacement} excludes
the exterior contact on that label. If the selected label is $p$,
the required strict minimum property holds since $p\le N-2$.

By the cell classification in Section~\ref{sec:edge}, in all remaining
cases the edge adds no index.
We have proved
\[
 K_{\rm ext,*}+K_{\rm edge,*}\le d_*-1
\]
whenever the terminal contact is absent. This proves growth below
$B$. At $B$ the block is stable by Section~\ref{sec:contact}, so the
same implication forces an exterior contact there.
\end{proof}

\subsection{Even jets and the full algebraic count}\label{sec:even}
For $n=2p$, reflection $t\mapsto n\pi-t$ interchanges the two
orientations. We use $V=\sin t$. In the active range set
$B_j=\inf_{s>1}b_j(s)$ for $1\le j\le N$. Ordering at fixed $s$
gives $0<B_1\le\cdots\le B_N=B_{n,+}(A)=:B<1$.

\begin{proposition}\label{ev:count}
For even $n$ and all $b\ge0$ in the active range,
\[
 N_{\rm grow}(b)=\#\{1\le j\le N:b<B_j\}.
\]
In particular the signed thresholds have equal magnitude and there
is growth for every $0\le b<B$.
\end{proposition}

\begin{proof}
\emph{Exterior contributions.}
For even $n$, Proposition~\ref{prop:curvature} covers all active
labels. In particular every stationary point below one is a
nondegenerate minimum of $b_j$, and $b_j'>0$ at heights at least
one by the derivative argument in Section~\ref{sec:contact}.
Since $b_j(s)\to\infty$, each curve is increasing or decreases
to one minimum and then increases. By \eqref{app:order} each label
supplies at most one exterior index at each height, and supplies
one whenever $B_j<b<1$. It also supplies one at an attained
minimum $B_j$.

\emph{Edge contributions.}
By Section~\ref{sec:edge} there is no edge index for $A>1/4$.
For $0<A\le1/4$ we have $N\ge p$, and $N\ge p+1$ if $p\ge2$.
The channel has $p-1$ full cells, one long and one short boundary
cell. For any limiting zero on an active label $j$ at $b_0<1$,
min--max gives
\[
 |b_j(s)-b_0|\le(s+1)|\lambda_j(s,b_0)|\longrightarrow0
 \qquad(s\downarrow1).
\]
For $p\ge2$ at $b_0=e_q=1+q-2q^2$ the full grounds occupy labels
$1,\ldots,p-1$, with nonpositive energy including $A=1/4$.
Since $q\ge\sqrt3/2$, Proposition~\ref{prop:curvature} excludes
stationary points on these labels. Hence the
curves are strictly increasing from $e_q$. Each full cell therefore
replaces a missing exterior contribution at its own threshold.

At an actual long-cell resonance $b_w$ all full ground levels, if present, lie strictly
below zero, the long ground occupies label $p$, and the short
ground is positive. A nonpositive contribution requires
$\mathcal D_L\ge0$. The unit lifts on the first positive lobe and
the adjacent negative half-lobe then give
$h(1+,b_w)=0$ and $h_s(1+,b_w)=\mathcal D_L$ by
Lemma~\ref{bd:flat} and differentiation on the regular lobe.
These local identities are independent of the number of cells.
The right derivative in $\eta$ is $(1-b_w)^2\mathcal D_L\ge0$.
Strict convexity of $h$ therefore gives $F_p=h>0$ for $s>1$.
Thus $b_p(s)>b_w$ and $B_p=b_w$ by the limiting bound.
This assigns the single edge index to label $p$ with no exterior
contribution. The argument includes $p=1$, when there are no
full cells or paired levels.

\emph{Equality, including coincident thresholds.}
For $0\le b<1$, each real contribution has now been assigned to a
distinct label with $B_j\le b$. By \eqref{app:index},
$N_{\rm grow}(b)\ge\#\{j:B_j>b\}$. Conversely, at every
$b<b'<1$ each label with $B_j\le b$ supplies an exterior
contribution at $b'$. Hence $N_{\rm grow}(b')\le\#\{j:B_j>b\}$.
Choose disjoint contours around the growing eigenvalues at $b$, all
in the open upper half-plane. Their total algebraic multiplicity is
finite by \eqref{app:index}. For $b'$ sufficiently close to $b$,
norm continuity preserves the ranks of the corresponding Riesz
projections. Consequently
\[
 N_{\rm grow}(b)\le N_{\rm grow}(b')\le\#\{j:B_j>b\}.
\]
Together with the lower bound and stability for $b\ge1$ this proves
the formula.
\end{proof}

\paragraph{Attainment and ordering.}
At $b=B_j$, the counting formula requires each label with $B_i\le b$
to contribute one direction to the index. If the infimum $B_j$ is
unattained, label $j$ must contribute through an edge mode. The edge
index vanishes for $A>1/4$, so all infima in this range are attained.
For $0<A\le1/4$ and $p\ge2$,
\[
 B_1=\cdots=B_{p-1}=e_q<B_p<\cdots<B_N .
\]
Indeed, either $B_p$ is attained or it corresponds to a long-cell
resonance strictly above $e_q$. All higher infima are attained.
Each attained minimum $B_j$ with $j>1$ strictly exceeds
$B_{j-1}$ by pointwise ordering at the minimizing speed.
In particular, for every even $n\ge4$ the terminal minimum is
attained, unique and nondegenerate.

\subsection{The two formulations of the stability boundary}\label{sec:finish}
\begin{proof}[Proof of Theorem~\ref{thm:threshold}]
The inactive range and the region $|\beta|\ge\kappa$ were settled
in Section~\ref{sec:variational}. For an active block,
Proposition~\ref{prop:var} identifies the two physical endpoints as
$-\kappa B_{n,-}(A)$ and $\kappa B_{n,+}(A)$, both strictly inside
the range $(-\kappa,\kappa)$. Section~\ref{sec:contact} proves the stable
side including equality. Propositions~\ref{odd:count} and~\ref{ev:count}
give growth for $0\le b<B_{n,\sigma}(A)$ with either orientation.
Returning to the physical sign gives exactly the interval in the theorem.
\end{proof}

\begin{proof}[Proof of Theorem~\ref{cor:bands}]
For $\alpha^2<R_1$ let $N=\#\{j:\alpha^2<R_j\}$.
Since $L_j$ is nonincreasing in $j$, membership in the union is
equivalent to $\alpha^2>L_N(\beta)$. For $\alpha^2\ge R_1$ there
is no active label. In the oriented problem the upper exterior
half-line has nonnegative stream form even at $A=0$ by the
ground-state identity of Section~\ref{sec:reals}. On the lower side
the scaled $j$th level is $\lambda_j(s,b)-A$. Thus
$L_N(\beta)=\kappa[A-m_\sigma(b)]_+$ for $0\le b\le1$.
The equivalence follows from \eqref{signm}. For $b\ge1$ the
potential in \eqref{pencil} decreases with $b$. At $b=1$ the levels
tend to the free levels as $s\downarrow1$, by the bounded-potential
argument of Proposition~\ref{prop:var} on each finite free span and
the reverse form inequality. Hence $L_j(\beta)\ge R_j$ for $b\ge1$.
This proves the assertion also when $\alpha^2$ coincides with a free
level or two bands overlap.

The extended-real convention is necessary. For $b>1$ take
$s=1+\varepsilon$ and a smooth compactly supported test function
nonzero at an interior minimum of $V$. Since $1+V$ vanishes
quadratically there, $\int |f|^2/(s+V)$ grows at least as fast as
a positive multiple of $\varepsilon^{-1/2}$. The coefficient $s-b$
in \eqref{pencil} tends to $1-b<0$, so the first level tends to
$-\infty$. In particular $L_1(\beta)=+\infty$ for $|\beta|>\kappa$.

For even $n$ and each $j$ with $\alpha^2<R_j$, repeat the proof of
\eqref{signm} with $j$ in place of $N$, including the estimate on
the span of the first $j$ levels at a minimizing sequence. It gives
$\alpha^2>L_j(\beta)$ exactly for $b<B_j$. Now use
Proposition~\ref{ev:count}, with the empty union for $b\ge1$.
Thus a common endpoint of two open bands is counted only if another
band contains it. At $\beta=0$ the ground-state identity with $A=0$
gives $L_j(0)=0$ for every $j$, recovering $N_{\rm grow}=N_\alpha$
directly. For odd jets this last equality at zero still follows
from Proposition~\ref{prop:index}.
\end{proof}

\begin{proof}[Proof of Corollary~\ref{cor:jumps}]
For $0\le b<1$ and $s>1$,
\[
             \frac{s-b}{s+V}\ge\frac{s-b}{s+1}
                                 \ge\frac{1-b}{2}.
\]
By min--max the $j$th level of $Q_{s,b}-A$ is at least
$-R_j/\kappa+(1-b)/2$. The opposite exterior half-line contributes
zero to \eqref{bandends}. This proves the upper bound in
\eqref{width}. For the reverse limit keep $s>1$ fixed. Continuity
in $b$ yields
\[
 \liminf_{b\uparrow1}L_j(\sigma\kappa b)
        \ge \kappa[A-\lambda_j(s,1)]_+ .
\]
Letting $s\downarrow1$ gives $R_j$ by the free limit at $b=1$.
Consequently $L_j>R_{j+1}$ simultaneously for $j<n-1$ near either
Rayleigh--Kuo bound. The strict upper bound $L_j<R_j$ ensures
that every interval is nonempty. At $b=0$ all left endpoints are
zero, as proved above.

For the dependence on $A=X^2=\alpha^2/\kappa$, put $A_j=R_j/\kappa$ and write
$\B_{j,\sigma}(A)=\inf_{s>1}b_j(s;A)$, $0<A<A_j$.
With $n$ fixed we thus have $B_{n,\sigma}(A)=\B_{N,\sigma}(A)$
when $N$ is the last active label. The simple eigenvalue and its
zero curve depend analytically on $A$ for $s>1$. Differentiating
$\lambda_j(s,b_j(s;A);A)=0$ in $A$, using $\partial_A Q_{s,b}=I$,
gives
\begin{equation}\label{label:slope}
 \partial_A b_j(s;A)=
 \frac{\|f\|^2}{\displaystyle\int |f|^2/(s+V)}
 \le s+1 .
\end{equation}
On compact subintervals of $(0,A_j)$ the infimum may be restricted
to a bounded range of $s$, since $\B_{j,\sigma}<1$ and
$b_j(s;A)\ge As/(1-n^{-2})$. This proves local Lipschitz
continuity. For strict increase, the neutral equation gives
\[
 (s-b_j)\int\frac{|f|^2}{s+V}
       =q^2\|f\|^2-\|f'\|^2\le \|f\|^2.
\]
Take $0<A'<A''<A_j$ and a minimizing sequence $s_i$ at $A''$.
For $A'\le A\le A''$, \eqref{label:slope} now gives
$\partial_A b_j(s_i;A)\ge s_i-b_j(s_i;A)\ge 1-b_j(s_i;A'')$,
where the second inequality uses monotonicity at fixed $s_i$.
Integration and
passage to the limit yield
\[
 \B_{j,\sigma}(A'')-\B_{j,\sigma}(A')
 \ge (A''-A')\big(1-\B_{j,\sigma}(A'')\big)>0 .
\]

For $R_{j+1}<\alpha^2<R_j$ we have $N=j$. At the stable threshold
$\beta=\beta_{\rm cr}^\sigma$, Theorem~\ref{cor:bands} implies
$0<\alpha^2\le L_j(\beta)$. Applying \eqref{width} proves \eqref{jumpleft}.
At $\alpha^2=R_j$ with $j\ge2$ the last active label becomes $j-1$.
Its infimum is strictly below one and continuous there by the
preceding argument. This proves the asserted jumps.
\end{proof}

\subsection{Collision of exterior modes and the edge alternative}\label{sec:onset}

To prove Theorem~\ref{thm:onset}, we first show that every attained
terminal infimum gives rise to a quadratic collision. The index
argument also covers terminal labels to which
Proposition~\ref{prop:curvature} does not apply. We then characterize
the cases in which the infimum is approached only at the edge.

Write $B=B_{n,\sigma}(A)$. If $b_N(s_0)=B$ for some $s_0>1$, then
$b_i(s_0)<B$ for every $i<N$. Each lower curve therefore crosses
the threshold from below at a larger speed parameter, contributing
at least one direction to the index. Since
$\lambda_{N,b}<0$, the implicit function theorem identifies the
contact order with the order of vanishing of $b_N(s)-B$.
A minimum of order $2m$ contributes $m$ by \eqref{app:order}.
At most one direction remains in \eqref{app:index}, so the minimizing
speed is unique and the minimum is quadratic. In particular,
$b_N''(s_0)>0$. The analytic change of variable
\[
 u=(s-s_0)\sqrt{(b_N(s)-B)/(s-s_0)^2}
\]
is locally invertible over the complex numbers. In this coordinate
the eigenvalue equation becomes $u^2=b-B$ since $\lambda_{N,b}\ne0$.
Indeed, for complex $s$ near $s_0>1$, $s+V$ stays uniformly away
from zero. The Dirichlet determinant in \eqref{diag:determinant} is
therefore holomorphic in $(s,b)$ near $(s_0,B)$. Since
$\mathcal D_b\ne0$ there, its local zero set is precisely the
holomorphic continuation of the graph $b=b_N(s)$.
For $b>B$ close to $B$, the two simple real modes have opposite
energy signs by the Jordan chain calculation in Lemma~\ref{lem:contact}.
Just below the threshold, $b<B$, the speeds form a nonreal conjugate
pair. For $b$ sufficiently close to $B$ on this side, each lower
curve still has an upward crossing.
The index identity therefore leaves exactly one growing mode,
counted with multiplicity.

\paragraph{When can attainment fail?}
Proposition~\ref{odd:count} and Section~\ref{sec:even} give attainment
for $n\ge4$. For $n=2,3$ the terminal sector has index one.
For $n=2$ this sector is the whole channel. If the infimum is unattained,
this sector has no exterior contact at $B$. Stability then forces
an edge direction of nonpositive energy. By Section~\ref{sec:edge},
this requires $A\le1/4$, so $N=1$ for $n=2$ and $N=2$ for $n=3$.
For the negative 3-jet, the ground state on the sole full cell
is even, whereas the terminal sector is odd. The short boundary
cells cannot contribute. In the remaining cases, only long boundary
cells can supply the required direction. Nonattainment therefore
requires $b_w<5/8$ and $\mathcal D_L\ge0$.

Conversely suppose these long-cell conditions hold in either exceptional
profile. Then $A<1/4$ by Lemma~\ref{edge:long}. At $b=b_w$,
$h(1+)=0$ and $h_s(1+)=\mathcal D_L$ by the local calculation in
Section~\ref{sec:boundary}. Strict convexity in $\eta$ gives $h>0$
for $s>1$. The terminal interface eigenvalue is $h$ for the 2-jet
and $h+v$ for the positive 3-jet (the two junctions are linked by
the negative lobe). Thus $\lambda_N(s,b_w)>0$ for all $s>1$ and
$b_N(1+)=b_w$ by \eqref{edge:heights}. The infimum is unattained.

For the positive 3-jet, the other interface eigenvalue is
$h-v=(E_++O_+)/2+E_-$. It too is strictly convex in $\eta$ and
has the same right derivative at the edge because $v=o(s-1)$.
Thus both eigenvalues are positive at $b_w$ for every $s>1$.
By monotonicity, neither exceptional profile has an exterior
contact for $0\le b\le b_w$. For $b<b_w$, \eqref{edge:locations}
also excludes an actual edge mode. Counting algebraic multiplicities,
we therefore obtain one growing speed for the 2-jet and one in
each reflection sector for the positive 3-jet.

All these growing speeds tend to $-1$ as $b\uparrow B$.
To see this, take any sequence of such modes. By boundedness,
we may pass to a subsequence on which the unit vorticities $z_i$
converge weakly to $z$ and the speeds converge to $c_0$.
Since $[z_i,z_i]=0$, compactness gives $\ip{D_A^{-1}z}{z}=1$.
Thus $z\ne0$, and norm continuity gives $T_B z=c_0z$. Stability
implies that $c_0$ is real. Since $nq$ is not an integer here,
the classification of real eigenvectors leaves $-1$ as the only
real eigenvalue of $T_B$. This proves the asserted limit.

\subsection{The common transition for the two exceptional profiles}\label{sec:transition}
The two exceptional profiles have the same long-cell problem.
To determine when its edge mode contributes to the index, put
$L=3\pi/4$, $g=\nu(\nu-1)$, $V_0(x)=\csc^2 x$ and $E(g)=\rho_\nu^2$.
Let $F$ be the positive ground state of $-\partial_x^2+gV_0$ on
the long cell with Dirichlet data at $L$. Set
\[
 I_2=\int_0^L V_0 F^2,\quad I_4=\int_0^L V_0^2 F^2,\quad
 H=\frac{F'(L)^2}{I_2},\quad J=H+18-2E-2g-\frac{12}{g}.
\]
For $\nu>3/2$, the edge energy test $\mathcal D_L$ has the sign of
$I_2-gI_4/4$, as follows by setting $t=2x$ with the origin at the
velocity minimum. Multiplying the equation by
$\cot x\,F'-\tfrac12 V_0 F$ and integrating by parts gives
\[
 (4g-3)I_4+2(1-E-g)I_2=-F'(L)^2,\qquad
 I_2-\frac g4 I_4=\frac{g I_2}{4(4g-3)}\,J .
\]
Here the boundary term at zero is $O(x^{2\nu-3})$ and $\cot L=-1$.
With the normalization $F\sim x^\nu$ at zero, $I_2$ stays bounded
while $I_4\to\infty$ as $\nu\downarrow3/2$, by the uniform expansion
$F=x^\nu(1+O(x^2))$. Thus $J<0$ near $g=3/4$. We next establish
the opposite sign at the upper endpoint and then prove that every
intervening zero is an upward crossing.

\begin{lemma}\label{on:witness}
The value $g_*$ with $E(g_*)=4$ satisfies
$1.4141<g_*<1.44$ and $J(g_*)>0$.
\end{lemma}
\begin{proof}
At energy four use the regular solution
$F=\sin^\nu x\,Y(z)$, $z=(1-\cos x)/2$, $z_L=(2+\sqrt2)/4$.
For $1.79\le\nu\le1.8$, substitution as in Lemma~\ref{edge:long}
gives $Y(z)=1-\sum_{k\ge1}a_k z^k$. With $t_k=a_k z_L^k$,
\begin{equation}\label{on:series}
 t_1=z_L\frac{4-\nu^2}{\nu+1/2},\qquad
 R_k=\frac{t_{k+1}}{t_k}
 =z_L\frac{(k+\nu)^2-4}{(k+\nu+1/2)(k+1)} .
\end{equation}
The coefficients are positive and $R_k$ increases with $\nu$.
For $k\ge8$ one has $.846<R_k<.86$. To check this use
$.85355<z_L<.85356$ and the endpoints of the $\nu$ interval.
After clearing denominators the lower comparison is a quadratic
positive and increasing from $8$, and the upper one has negative
discriminant. The first seven multiplications in \eqref{on:series}
give
\[
 \begin{array}{c|cc}
 \nu &\sum_{k=1}^7t_k&t_8\\ \hline
 1.79&>.7724&>.03532\\
 1.80&<.743&<.03451
 \end{array}
\]
Hence the total exceeds $.7724+.03532/.154>1$ at the left and is
below $.743+.03451/.14<1$ at the right. At an intermediate value
$\nu_*$ the sum is one. The solution is positive before the wall
since $Y$ is decreasing, so $E(g_*)=4$ with $g_*=\nu_*(\nu_*-1)$.
Uniqueness follows from strict increase of $E$.

At this root the $t_k$ are probability weights. Their initial sums
are bounded above by those at $1.79$. Indeed after normalizing
both sequences to have sum one, the ratio of the sequence at the
root to the one at $1.79$ increases with $k$ by \eqref{on:series}.
The differences therefore change sign at most once, from negative
to positive. Undoing normalization at $1.79$ increases the upper
bound. At $1.79$ the first seven terms are bounded above respectively by
\[
 (u_1,\ldots,u_7)=(.297,.146,.101,.077,.062,.051,.042).
\]
Conditioned on $k\ge8$ the mean is at least $8+.846/.154>13.49$,
since each successive tail sum is at least $.846$ times its predecessor.
By summation by parts,
\[
 M_1=\sum k t_k\ \ge\
 13.49-\sum_{k=1}^7(13.49-k)u_k>5.13 .
\]
At fixed energy four put $\ell_k=-\partial_\nu\log t_k$. Then
\[
 \ell_1=\frac{2\nu}{4-\nu^2}+\frac1{\nu+1/2},\qquad
 \ell_k-\ell_{k+1}=
 \frac{2(k+\nu)}{(k+\nu)^2-4}-\frac1{k+\nu+1/2}>0 .
\]
Upper bounds for the first five are $5.18,4.03,3.54,3.23,3$.
For instance start at $3.6/.76+1/2.29$ and in the difference use
$1.8$ in the first term and $1.79$ in the second to bound it below.
Since $\ell_k\le3$ for $k\ge5$, summation by parts with the
decreasing excess bounds $2.18,1.03,.54,.23$ and the preceding
bounds on the initial sums gives
$P_1=\sum t_k\ell_k\le3+2.18u_1+1.03u_2+.54u_3+.23u_4<3.88$.
Termwise differentiation is justified by the geometric tail and
$\ell_k=O(1+\log k)$ uniformly on the stated interval.

Finally, differentiating the regular equation at fixed energy four
and taking the Wronskian with $F$ at the root gives
$F'(L)\partial_\nu F(L)=-(2\nu-1)I_2$. Here
$\partial_\nu F(L)=\sin^\nu L\,P_1$ and
$F'(L)=-\sin^\nu L\,M_1/(2\sqrt2 z_L)$. In particular $P_1>0$ and
\[
 H=\frac{(2\nu-1)M_1}{2\sqrt2 z_L P_1}>1.40
   >1.315>2g_*+12/g_*-10 .
\]
This is exactly the required sign at $E=4$.
\end{proof}

\paragraph{Every zero of $J$ is an upward crossing.}
For $3/4<g<g_*$ normalize the ground state by $F'(L)=-1$.
The form domain is fixed by Hardy's inequality and the eigenvalue
is simple. Differentiation is justified by analytic perturbation of
the form, or by the regular solution and its simple Dirichlet zero.
Put
\[
 M=E'(g)=\frac{I_2}{\int F^2},\qquad
 1\le M\le\frac{4-16/9}{g}=\frac{20}{9g},\qquad
 p(x)=\partial_g\log F(x).
\]
The upper bound follows from the Dirichlet kinetic lower bound.
At $L$ the normalization gives $p(L)=0$ by continuity. Near zero
the regular expansion gives $p=O(1+|\log x|)$ and $F^2p'\to0$.
Differentiating the equation yields
\begin{equation}\label{on:wronskian}
 F(x)^2 p'(x)=\int_0^x(V_0-M)F^2
             =-\int_x^L(V_0-M)F^2 .
\end{equation}

On $(0,\pi/2)$ we have $p'\ge0$. To see this, reflect the right
part of the ground state by setting $R(x)=F(\pi-x)$ on
$[\pi/4,\pi/2]$ and extending it by zero to the left. On the common
interval the Wronskian $R'F-RF'$ is constant and equals
$F(\pi/4)>0$. Thus $R/F$ is nondecreasing on the left interval.
By the integral rearrangement inequality, weighting $F^2\,\dd x$
there by $(R/F)^2$ lowers the mean of the decreasing function $V_0$.
By reflection, the resulting mean equals the mean on the right.
Hence the mean on the left is at least $M$, and the mean on each
initial subinterval is at least as large. The first expression in
\eqref{on:wronskian} proves the assertion.

On $[\pi/2,L]$, $F$ is decreasing. Indeed $Y(t)=F(L-t)$ satisfies
\[
 Y'(t)=\cos(2t)+\int_0^t\cos(2(t-y))
          (4-E+gV_0(L-y))Y(y)\,\dd y>0,\qquad 0\le t\le\pi/4 .
\]
On this interval $V_0-M\le\cot^2 x$ since $M\ge1$. The second
expression in \eqref{on:wronskian} and the decrease of $F$ give
\[
 p'(x)\ge-\int_x^L\cot^2y\,\dd y\ge-(1-\pi/4).
\]
Integrating back from $L$ and using the left-hand monotonicity gives
\[
 p(x)\le\frac\pi4(1-\pi/4)\le\frac14,\qquad
 H'(g)=-2H\frac{\int V_0 F^2p}{I_2}
       \ge-H/2 .
\]
At a zero of $J$ one has $H=2E+2g+12/g-18\le2g+12/g-10$.
Using $M\le20/(9g)$ we obtain
\[
 g^2J'(g)\ge 12-\frac{94}{9}g+3g^2-g^3>0 .
\]
The cubic is decreasing since its derivative is $-67/9-3(g-1)^2$.
Its value is $.194816$ at $36/25$, and Lemma~\ref{on:witness}
gives $g_*<36/25$.

\begin{proof}[Conclusion of Theorem~\ref{thm:onset}]
The endpoint signs and strict upward crossing at every zero imply
existence and uniqueness of the number $g_c$ in
\begin{equation}\label{on:critical}
 \boxed{\qquad J(g_c)=0,\qquad 3/4<g_c<g_*,
                    \qquad A_*=1-E(g_c)/4 .\qquad}
\end{equation}
By Lemma~\ref{edge:long}, $0<A_*<1/4$. On the actual long-cell
resonance $E(g)=4(1-A)$, so $J(g)\ge0$ exactly when $0<A\le A_*$.
Conversely each such $A$ determines an admissible $g\in[g_c,g_*)$
and hence $b_w=1-g/2$. The preceding edge criterion and the isolated
contact argument give the classification. There is one long cell
for the 2-jet and there are two for the positive 3-jet.
Each supplies a simple ground state. By \eqref{edge:energy} the
energy on each is a positive multiple of $(b_w-1)J(g)$, and
the cross term vanishes by disjoint support. This gives the
dimension and the energy sign at the transition as well.
\end{proof}

\paragraph{Numerical value of the transition.}
The defining equations yield $A_*\simeq0.0600594821$.
To compute this value, use \eqref{on:series} with $4$ replaced by $E$
and solve $\sum t_k=1$ for the ground level at each $\nu$. Make
the same substitution in $\ell_k$ and the Wronskian formula for
$H$, then solve $J=0$ for $\nu$. Truncating the series at 256
and 512 terms gives the same displayed digits. The classification
uses only the exact characterization \eqref{on:critical}.

\subsection{Matching the edge and collision arcs}\label{sec:join}

\begin{proof}[Proof of Proposition~\ref{diag:regularity}]
Corollary~\ref{cor:jumps} gives strict increase and continuity on
each open interval of fixed index. Theorem~\ref{thm:onset} and
Section~\ref{diag:analytic} give analyticity away from the exceptional
joins. It remains to match the derivatives and to determine whether
analyticity persists at a join.

Take $n=2$ in either orientation or $n=3$ with $\sigma=+1$.
Write $B(A)=T_n^\sigma(\sqrt A)$ and $b_*=B(A_*)$.
The terminal label is constant near $A_*$, equal to one for two
jets and two for three jets. Since $E'(g_c)>0$, the equations
\[
 E(g(A))=4(1-A),\qquad b_w(A)=1-g(A)/2
\]
define an analytic long-cell height on both sides of $A_*$.
By Theorem~\ref{thm:onset}, $B=b_w$ on the left, including $A_*$,
so the left derivative in $A$ is $2/E'(g_c)$.

\emph{The limiting slope from the collision side.}
Let $A_i\downarrow A_*$ with $A_i>A_*$. Denote the corresponding
minimizing parameters by $s_i>1$ and put $b_i=B(A_i)$.
Then $b_i\to b_*<1$, and Proposition~\ref{prop:var} bounds $s_i$
uniformly since $A_*>0$. A subsequential limit greater than one
would give an attained minimum at $A_*$ by continuity of the
terminal curve there. Thus $s_i\to1$.

Let $f_i$ be a real $L^2$-normalized neutral stream function.
Set $W_i=s_i+V$, $\delta_i=s_i-b_i$ and $I_i=\int |f_i|^2/W_i$.
Stationarity gives
\[
 0=\int\frac{V+b_i}{W_i^2}|f_i|^2
   =I_i-\delta_i\|f_i/W_i\|_2^2 .
\]
Since $I_i\le\|f_i/W_i\|_2$, we obtain
$\|f_i/W_i\|_2\le1/\delta_i$, where $\delta_i\to1-b_*>0$.
The equation
\[
 f_i''=\delta_i f_i/W_i-(1-A_i)f_i
\]
therefore gives a uniform $H^2$ bound. After passage to a subsequence,
$f_i$ converges weakly in $H^2$ and strongly in $L^2$ to a unit
function $f_*$. The weak $L^2$ limit of $f_i/W_i$ equals
$f_* /(1+V)$, as is seen by testing away from the finitely many
velocity minima. Passing to the limit in the equation gives an
actual edge mode. Weak and strong convergence together imply
\begin{equation}\label{join:limit}
 I_i\longrightarrow \int\frac{|f_*|^2}{1+V}
                  =\frac12 E'(g_c).
\end{equation}
For the last equality, on a long cell use $t$ measured from its
minimum and put $t=2x$. Then $1+V=2\sin^2 x$, and the eigenvalue
variation formula gives the indicated weighted mass for a unit
ground state. For three jets the two ground states are
reflections of one another. They have the same weighted mass
and their product vanishes almost everywhere. The limit is consequently
independent of the chosen unit edge mode, so \eqref{join:limit}
holds along the full sequence.

On the collision arc the derivative of the minimizing speed drops
out by stationarity. Hence \eqref{label:slope} yields
\[
 B'(A_i)=I_i^{-1}\longrightarrow 2/E'(g_c)=b_w'(A_*).
\]
Continuity of $B$ and the mean value theorem give the same
right derivative at $A_*$. This proves $C^1$ regularity, and
$A=X^2$ gives \eqref{diag:common-slope}.

\emph{Failure of real analyticity.}
For $A>A_*$ sufficiently close to the join,
$3/4<g(A)<g_c$. Thus the long-cell ground at $b=b_w(A)$
still gives an actual edge mode, but $J(g(A))<0$ and hence
$\mathcal D_L<0$. By Lemma~\ref{bd:flat} and the regular
positive-lobe calculation in Section~\ref{sec:boundary},
\[
 h(1+\varepsilon,b_w(A))=\varepsilon\mathcal D_L+o(\varepsilon),
 \qquad v(1+\varepsilon,b_w(A))=o(\varepsilon).
\]
At fixed such $A$, the terminal interface eigenvalue, $h$ for
two jets and $h+v$ for three jets, is negative for small
$\varepsilon>0$. By \eqref{interface:sign} and strict decrease
of $\lambda_N$ in $b$,
\[
 B(A)\le b_N(1+\varepsilon;A)<b_w(A).
\]
Real analyticity at $A_*$ would force agreement with the analytic
function $b_w$ on both sides of $A_*$, since the two functions
agree on an open interval to the left. This contradiction proves
the last assertion, also in $X$ since $X_*>0$.
\end{proof}

\section{Curvature of exterior eigenvalue curves}\label{sec:construction}

We now prove Proposition~\ref{prop:curvature}. Throughout the
curvature argument, fix $s>1$, $0<b<1$ and $0<q<1$ such that
$\lambda_j(s,b)=\lambda_{j,s}(s,b)=0$. We work with real functions
and retain the notation of Section~\ref{sec:loss}. In particular,
$f$ is the physical mode, $\phi$ is a singular value of $D/u$,
and a dot denotes $\partial_\eta$ at fixed $b,q$.

\begin{figure}[tbp]
\centering
\begin{tikzpicture}[x=1cm,y=1cm,
  every node/.style={font=\small,align=flush center},
  box/.style={draw=link!72,rounded corners=2pt,inner sep=4pt,
              text width=4.35cm,minimum height=1.18cm},
  flow/.style={->,>=stealth,draw=link!85,line width=.55pt}]
\node[box,text width=10.8cm,fill=link!6] (start) at (0,0)
  {Stationary neutral on a required label\\
   A fixed unit trace gives $\Bres>0$. It remains to prove $\zeta<1$.};
\node[box] (up) at (-5.15,-1.95) {Upper and unpaired\\$h+u\phi$ or $h$};
\node[box] (wall) at (0,-1.95) {Exceptional lower\\odd $n$, $\sigma=+1$, $j=p$};
\node[box] (ordinary) at (5.15,-1.95) {Ordinary lower\\all other $h-u\phi$};
\node[box,minimum height=2.02cm] (cu) at (-5.15,-4.12)
  {Convexity of the\\singular values\\[2pt]
   $\zeta\le0$\\[2pt]Sections~\ref{sec:phase} and~\ref{sec:close}};
\node[box,minimum height=2.02cm] (cw) at (0,-4.12)
  {Transmission bounds\\or Fourier tests for\\$n=5,7,9$\\[2pt]
   Section~\ref{wallall}};
\node[box,minimum height=2.02cm] (co) at (5.15,-4.12)
  {Full-cell exclusion,\\variance, projection\\or center response\\[2pt]
   Sections~\ref{cell:high} and~\ref{ord}};
\node[box,text width=10.8cm,fill=link!6] (endc) at (0,-6.45)
  {Every stationary contact under consideration is a strict minimum.\\
   Each such label contributes at most one exterior index direction.};
\draw[flow] (start.south) -- (wall.north);
\draw[flow] (start.south) -- (0,-.96) -| (up.north);
\draw[flow] (start.south) -- (0,-.96) -| (ordinary.north);
\draw[flow] (up) -- (cu);
\draw[flow] (wall) -- (cw);
\draw[flow] (ordinary) -- (co);
\draw[flow] (cw.south) -- (endc.north);
\draw[flow] (cu.south) -- (-5.15,-5.52) -| (endc.north);
\draw[flow] (co.south) -- (5.15,-5.52) -| (endc.north);
\end{tikzpicture}
\caption{The curvature argument for the labels needed in the index
count (Proposition~\ref{prop:curvature}). For odd jets the full-cell
exclusion holds in both reflection sectors.}\label{fig:curvature}
\end{figure}
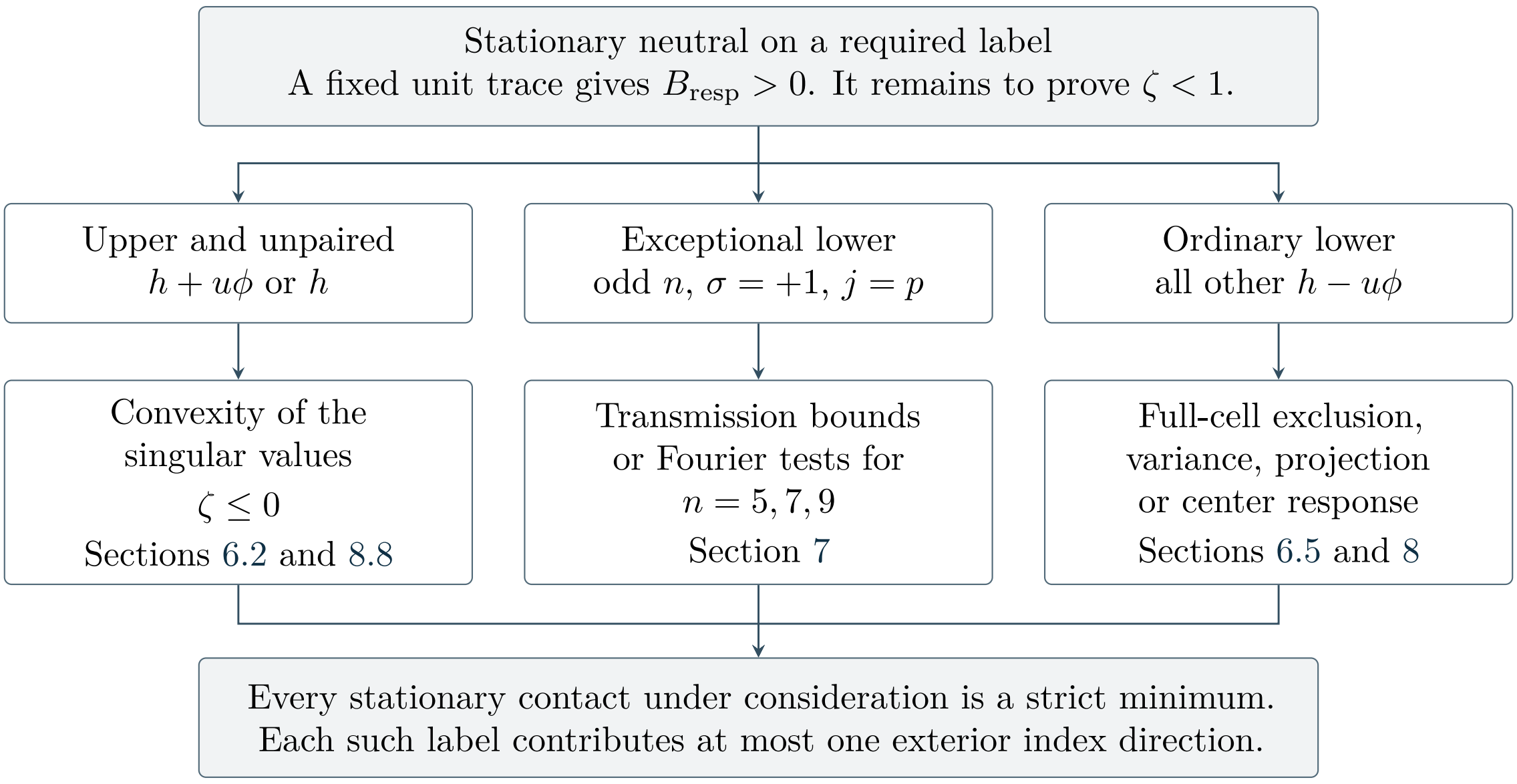

For fixed nonzero junction data, varying the potential contributes
a positive term to the second derivative of the interface eigenvalue. Variation
of the junction values contributes a term of either sign. We isolate
their ratio and use stationarity to constrain it.
Table~\ref{tab:notation} summarizes the notation.
Figure~\ref{fig:curvature} shows how the argument depends on the
branch of the interface spectrum. By Lemma~\ref{lem:one}, the sign
of the curvature at stationary contacts controls the number of
real contributions at a fixed height.

\begin{table}[htbp]
\centering
\caption{Notation for the curvature argument. Speed derivatives
are taken at fixed $b,q$.}\label{tab:notation}
\medskip
\small
\renewcommand{\arraystretch}{1.18}
\begin{tabular}{@{}p{.30\linewidth}p{.64\linewidth}@{}}
\hline
Symbol & Meaning\\
\hline
$q=\sqrt{1-A}$, $N$ & Free frequency and number of strictly negative free levels\\
$W=s+V$, $\delta=s-b$ & Shifted velocity and positive speed difference\\
$P=\delta/W$, $G$, $Q$ & Potential, free operator $-\partial_t^2-q^2$ and physical operator $G+P$\\
$E_\pm,O_\pm$ & Even and odd responses on the positive and negative lobes\\
$u,v$, $r=v/u$ & Transmissions through the two lobes and their ratio\\
$h,F_j$ & Common diagonal and ordered eigenvalues of the interface matrix $\mathsf H$\\
$\phi(r)$, $\kap=\phi''(r)$ & Singular value of $D/u$ and its second derivative in $r$\\
$\eta=-1/\delta$, $\dot F=\partial_\eta F$ & Speed variable and differentiation with respect to $\eta$\\
$\Bres$ & Half the second $\eta$-derivative at fixed junction values\\
$\zeta$ & Signed fraction of curvature lost as the junction values vary\\
\hline
\end{tabular}
\end{table}

\subsection{Branch classification and the curvature identity}\label{sec:dimension}

For odd $n=2p+1$ the curvature estimate is needed only for
\begin{equation}\label{selected}
 p\ge2,\qquad 1\le j\le N-2,\qquad j\equiv N\pmod 2 .
\end{equation}
We prove the full-cell exclusion in Proposition~\ref{prop:curvature}
for every full-cell label, regardless of parity. For even $n=2p$
we need the curvature estimate for every active label. In
\eqref{F:odd} and \eqref{F:even}, we call the levels $h-u\phi$
the lower branches and the levels $h+u\phi$ the upper branches.
The middle level $h$ for even jets is unpaired.

The only exceptional lower branch has $j=p$ for odd $n$ and
$\sigma=+1$. We call it the \emph{positive wall branch}. As we
show below, its singular value is bounded above by $r^p$, whereas
the remaining lower branches, which we call \emph{ordinary}, satisfy
$1-r<\phi<1+r$. A wall branch refers to a label of
the interface matrix. A boundary cell is a spatial interval in the
singular problem of Section~\ref{sec:edge}.

\paragraph{Differentiation at a contact.}
At a neutral contact, choose a unit vector $x$ in the kernel of
$\mathsf H$ and denote its lift by $f_x$. To introduce an independent
spectral parameter $\lambda$, replace the physical operator by
$Q-\lambda$ in each lobe minimization. The problems with zero trace
remain coercive for $\lambda$ near zero. Write $F(\eta,\lambda)$ for
the corresponding simple interface eigenvalue, so that
$F(\eta,0)=F_j$ near the contact.

Differentiating the minimum at fixed trace gives
$F_\lambda=-\|f_x\|^2$ at the contact. Indeed, the derivative of
the lift has zero trace, so its pairing with the minimizing lift
vanishes in the form. The trace derivative drops out by the matrix
eigenvalue equation and the unit normalization.
The matched mode satisfies $F(\eta,\lambda_j(\eta))=0$. At a stationary
contact, the first derivative gives $\dot F=0$ and the second gives
\[
 \ddot F=\|f_x\|^2\lambda_{j,\eta\eta}
        =\delta^4\|f_x\|^2\lambda_{j,ss},
\]
where the dots on $F$ denote partial derivatives at $\lambda=0$.
Only the physical lifts occur, so this calculation also applies
when the free channel operator has a kernel.

For a paired branch, primes on $\phi$ denote differentiation in
$r=v/u$. Introduce
\[
 \gamma=\phi',\qquad \alpha_0=\phi-r\gamma,\qquad
 \kap=\phi'',\qquad
 w_+=\tfrac12(1+\alpha_0),\quad w_-=\tfrac12(1+\gamma).
\]
The first two quantities are the partial derivatives of
$u\phi(v/u)$ with respect to $v$ and $u$, respectively. The operator
norms of the two coefficient matrices in $D$ bound both derivatives
in absolute value by one. On a lower branch, differentiation gives
\begin{align}
 2\Bres&=\sum_{i=\pm}\{w_i\ddot E_i+(1-w_i)\ddot O_i\},
 & \zeta&=\frac{\kap(\dot v-r\dot u)^2}{2u\Bres}.\label{loss}
\end{align}
On an upper branch use $1-w_i$ in place of $w_i$ in $\Bres$
and reverse the sign of $\zeta$. For the unpaired level put
$2\Bres=\ddot h$ and $\zeta=0$. The quantity $\Bres$ is positive
by Lemma~\ref{lem:gram} in all three cases. We have proved
\begin{equation}\label{curv:id}
 \boxed{\quad
 \delta^4\|f_x\|^2\lambda_{j,ss}=\ddot F=2\Bres(1-\zeta).\quad}
\end{equation}
Indeed, the second derivative of $u\phi(v/u)$ is
$\alpha_0\ddot u+\gamma\ddot v+\kap(\dot v-r\dot u)^2/u$.
The terms linear in the second derivatives of the matrix entries
sum to $2\Bres=x^T\ddot{\mathsf H}x$. The remaining term describes
the variation of the eigenvector. Thus the desired curvature is
positive precisely when $\zeta<1$. A pointwise estimate suffices
here. Appendix~\ref{app:uniform} gives a uniform version for odd jets.

\paragraph{The stationary relation.}
On a lower branch, $\dot F=0$ means
\begin{equation}\label{stat:raw}
 (1+\alpha_0)\dot u+(1+\gamma)\dot v=\dot O_++\dot O_- .
\end{equation}
The last identity relates the two derivatives in the numerator of
$\zeta$. We shall use it directly when $q$ is close to one, and
as an orthogonality constraint when $q\le1/2$.

\subsection{Convexity of the singular values}\label{sec:phase}
Consider odd $n=2p+1$ with $p\ge2$. We show that every singular
value of $I+rS$ is strictly convex for $r>0$. Let $P_*=U_{p-1}$
and $Q_*=U_p$, where the $U_i$ are the Chebyshev polynomials of
the second kind. Expanding the Gram determinant at $1+r^2+2rz$
gives $Q_*(z)+rP_*(z)=0$. The corresponding singular value is
$1/|P_*(z)|$ by the identity $Q_*^2+P_*^2-2zQ_*P_*=1$.
Set $\mathcal D_0=Q_*'P_*-Q_*P_*'$, with primes denoting
differentiation in $z$. The two polynomials have no common zero.
Differentiating $r=-Q_*/P_*$ and then the singular value gives
\[
 \frac{\dd r}{\dd z}=-\frac{\mathcal D_0}{P_*^2},\qquad
 \frac{\dd\phi}{\dd r}=\frac{\sgn(P_*)P_*'}{\mathcal D_0},\qquad
 \frac{\dd^2\phi}{\dd r^2}=
 \frac{|P_*|^3(Q_*''P_*'-Q_*'P_*'')}{(Q_*'P_*-Q_*P_*')^3}>0.
\]
The Christoffel--Darboux identity for $U_p,U_{p-1}$, whose
leading coefficients are positive, gives positivity of the
denominator. For the numerator, apply the same identity to
$U_p',U_{p-1}'$, using the Gegenbauer representation
$U_k'=2C_{k-1}^{(2)}$. Their orthogonality also follows by
integration by parts with weight $(1-z^2)^{3/2}$. Both Wronskian
signs hold for all real $z$. Since $(r\phi(1/r))''=r^{-3}\phi''(1/r)$,
strict convexity follows for $rI+S$ as well. The sign convention
after \eqref{loss} now gives $\zeta\le0$ on every upper branch,
which proves the desired curvature by \eqref{curv:id}.

\subsection{A determinant bound for the transmission derivatives}\label{sectdet}

The combination $\dot v-r\dot u$ measures the variation of the
transmission ratio $r$. We first estimate the two derivatives
separately. In the intermediate range for ordinary branches, we
sharpen the estimate by retaining the value at the center of the
negative lobe.

Put $L=\pi/2$. For odd $n$ with $p\ge2$, both slopes
$\alpha_0,\gamma$ are strictly less than one in absolute value.
Equality for the identity matrix would give a common eigenvector
of $S,S^T$. Equality for the shift matrix would force the shifted
right singular vector to agree with the left singular vector up to
sign. The singular vector equation would then give a nonzero
eigenvalue of the shift. For the paired levels of even jets, the
same strict bounds follow from \eqref{F:even} since $0<k\pi/p<\pi$.

\begin{lemma}\label{detlem}
Write $g_0=q/\sin(\pi q)$ and $W_0=g_0/u$.
At a stationary neutral on a lower branch with $p\ge2$,
\begin{equation}\label{det}
 \boxed{\qquad
 \zeta\le\frac{\kap}{2}
 \left(\frac{W_0-r}{1+\gamma}+\frac{r^2(W_0-1)}{1+\alpha_0}\right).
 \qquad}
\end{equation}
\end{lemma}
\begin{proof}
Consider one lobe, with transmission $g$, potential $M$, and even and
odd lifts $e,o$. Let $G_{q,D}=-\partial_t^2-q^2$ with zero data on the
full lobe of length $\pi$. Put
\[
 K=\sqrt M G_{q,D}^{-1}\sqrt M,\qquad
 \tau=\operatorname{Tr}[K(I+K)^{-1}],\qquad
 \lambda_1=\|K\|.
\]
The operator is positive trace class by the sine expansion. Let
$\mathcal K$ denote the physical Green kernel. Then
\[
 g_0/g=\det(I+K),\qquad
 \tau=\int_{\rm full}M\mathcal K(t,t)\,\dd t,\qquad
 \mathcal K(x,x)=\frac{e(x)^2-o(x)^2}{4g}.
\]
Indeed, varying the potential by $V_1$, variation of the solution
with initial data $(0,1)$ gives $\partial\log g=-\int_{\rm full}
\mathcal K(t,t)V_1(t)\,\dd t$. This follows by pairing the differentiated
equation with the right fundamental solution of data $(0,-1)$.
To integrate along the path $aM$, $0\le a\le1$, use
\[
 \sqrt M(G_{q,D}+aM)^{-1}\sqrt M=K(I+aK)^{-1}.
\]
Its trace is the integral of the diagonal of its continuous positive
kernel. Hence the derivative of the negative log transmission is
$\sum_i\lambda_i/(1+a\lambda_i)$, where $\lambda_i$ are the
eigenvalues of $K$. Integrating gives the determinant formula, and
setting $a=1$ gives the trace formula. The diagonal formula follows
by using the two endpoint lifts $(e\pm o)/2$ and their Wronskian.
The coordinate $x$ is measured from the midpoint on either half.
These lifts are nonnegative by positivity of the zero-data problem,
and $o\ge0$ on the chosen half. In particular $0\le o\le e$.

For the even response, differentiating its fixed-data minimum twice gives
\[
 \ddot E/2=\ip{z}{(I+K_E)^{-1}z}\ge
 \frac1{1+\lambda_1}\int_0^L\frac{\dot M^2}{M}e^2\,\dd x,\qquad
 z=\dot M e/\sqrt M .
\]
Here $K_E$ is the even restriction of $K$, identified with the
half-lobe operator by unitary reflection. The lift derivative solves
the homogeneous boundary problem with source $-\dot M e$ and
$\ddot M/2=\dot M^2/M$. Substitution gives the displayed resolvent
formula. Integrating the Green diagonal over the two halves gives
$\int_0^L M(e^2-o^2)\,\dd x=2g\tau$. Thus Cauchy--Schwarz yields
\[
 4\dot g^2=\left(\int_0^L\dot M(e^2-o^2)\,\dd x\right)^2
 \le 2g\tau(1+\lambda_1)\ddot E/2 .
\]
Finally $(1+\lambda_1)\tau\le\lambda_1+(1+\lambda_1)
\sum_{i\ge2}\lambda_i\le g_0/g-1$. We have proved
\begin{equation}\label{single}
              \dot g^2\le \frac{g_0-g}{2}\frac{\ddot E}{2}.
\end{equation}
Apply \eqref{single} to $u,v$ in \eqref{loss} and use
Cauchy--Schwarz with the two even weights. The nonnegativity
$\kap=\phi''\ge0$ follows for odd jets from
Section~\ref{sec:phase}, and for even jets by direct differentiation
of \eqref{F:even}. This proves \eqref{det}.
\end{proof}

\subsection{Moment identities and comparison of the two lobes}\label{sec:wall}
The following moment identities and the bound obtained by
completing the square hold for both even and odd $n$. On the full
interval write the neutral mode as $Ww$, normalize it by
$\int w^2=1$ and set $D_w=w'^2+Aw^2$. Stationarity and the
neutral equation give
\[
 \int Vw^2=-b,\qquad -(W^2w')'+AW^2w=bWw,\qquad
 \int W^2D_w=b\delta,\qquad \int WD_w=b/2 .
\]
Indeed $\lambda_{j,s}=0$ says $\int (V+b)f^2/W^2=0$.
For the last two equalities test by $w,w/W$ and use
$2\int V'ww'=\int Vw^2=-b$. Thus
\begin{equation}\label{mom}
 b^2-\frac{b(s-1)}2=\int (1-V^2)D_w+(s-1)\int (1-V)D_w .
\end{equation}
Cauchy--Schwarz gives lower bounds of $b^2/4$ and $b^2/[4(1-b)]$
for the first and second integrals, respectively, since
$(V')^2=1-V^2$. In the second estimate the other factor is
$\int (1+V)w^2=1-b$. The omitted term with coefficient $A$
is strictly positive. Consequently
\[
 s-1<\frac{3b(1-b)}{2-b}\le9-6\sqrt2<.52,\qquad b>sA .
\]
For the last inequality, note that at $b=sA$ the form corresponds to
$A(-\partial_t^2)+q^2(-\partial_t^2-V/W)$. It is
strictly positive since $(-\partial_t^2-V/W)W=0$ with $W>0$.
The form decreases in $b$ and vanishes on the neutral mode.

In particular, $s-1<3\delta/4$ and $M_+<q^2$. Comparing the
transmission on the positive lobe with that of the kinetic operator
at zero potential gives $u\ge1/\pi$.

\paragraph{Separation of the transmissions.}
Set $a=\sqrt{s^2-1}$ and $d_r=(1-r)/r$. We claim
\begin{equation}\label{trans}
 d_r\ge\frac{\pi^2\delta}{2a(s+a)} .
\end{equation}
With $0<t<\pi$ measured from one endpoint, let $Y_\pm$ solve the
equations with initial data $(0,1)$ and potentials
$\delta/(s\pm\sin t)-q^2$. Since there is no conjugate point, both
solutions are positive and comparison gives $Y_-\ge Y_+$. Denote
the Dirichlet Green kernel on the positive lobe by $K_+$. Variation
of constants and reflection give
\[
 d_r=\int_0^\pi
 \frac{Y_+(\pi-t)Y_-(t)}{Y_+(\pi)}
 \frac{2\delta\sin t}{s^2-\sin^2 t}\,\dd t
 \ge\int_0^\pi K_+(t,t)\frac{2\delta\sin t}{s^2-\sin^2t}\,\dd t .
\]
The resolvent identity and $M_+<q^2$ give
$K_+(t,t)\ge t(\pi-t)/\pi\ge(\pi/4)\sin t$.
For the second inequality apply the chord bound to $\sin z$ on
$[0,\pi/4]$ with $z=|t-\pi/2|/2$. Now
$\int_0^\pi\sin^2t/(s^2-\sin^2t)\,\dd t=\pi/[a(s+a)]$, proving
\eqref{trans}.

For later comparisons, let $K_\xi$ denote the Dirichlet Green kernel of
$-\partial_t^2-\xi$ on $(0,\pi)$ for $\xi<1$. A positive value denotes the
\emph{squared} frequency. In particular, $K_{1/4}(t,t)=\sin t$ and the
free kernel at frequency $q$ is $K_{q^2}$. For coercive forms
$A_1\ge cA_2$ on the same form domain, with a positive comparison
constant, the diagonal values of the Green kernels satisfy
$A_1^{-1}(t,t)\le c^{-1}A_2^{-1}(t,t)$. Indeed, each diagonal value is the
supremum of $|z(t)|^2/A_i[z]$ over nonzero test functions $z$. We can
therefore refine \eqref{trans} as follows.
\begin{equation}\label{transplus}
 \frac{1-r}r\ge\frac{2\pi c\delta}{a(s+a)},\qquad a=\sqrt{s^2-1},
 \quad\text{whenever } K_+(t,t)\ge c\sin t .
\end{equation}

\paragraph{A refinement by completing the square.}
Set $a_0=q(1-q)$, $K_0=3/4+a_0$ and $\eps=s-1$. We refine
\eqref{mom} by completing the square. Expansion and integration by
parts give
\[
 \int(1-V^2)D_w
 =a_0+(q-1/2)^2 b^2+
 \int [V'w'+((q-1/2)b+(q-1)V)w]^2 .
\]
Also $\int(1-V)D_w\ge A(1+b)+b^2/[4(1-b)]$, by Cauchy--Schwarz.
Thus
\begin{equation}\label{moment:square}
 0<\eps D\le K_0 b^2-a_0,\qquad
 D=b/2+A(1+b)+b^2/[4(1-b)] .
\end{equation}
This bound will restrict the possible speeds in both ordinary ranges.

\subsection{Exclusion of stationary contacts on full cells}\label{cell:high}
We prove the last assertion of Proposition~\ref{prop:curvature}
before treating the lower branches separately. The same argument
gives a bound for the intermediate range of $q$.

Take any $j\le m_F$ and any $n\ge2$, including $n=3$. For odd $n$ there
are $p-1$ full cells in the positive orientation and $p$ in the
negative orientation. For even $n$ there are $p-1$. Thus every
ordinary label satisfies $j\le m_F$. If a Dirichlet trial function
on one full cell had negative energy, its translates to $j$
distinct full cells would span a negative subspace of dimension
greater than the index $j-1$.

We first derive a consequence valid for all $1/2<q<1$. Put
\[
 a=q(1-q),\quad K_0=3/4+a,\quad e=1+q-2q^2,\quad
 C=1-\frac{2q^2(2q-1)}{4q-1},\quad \eps=s-1.
\]
On a full cell put $h_0=1+V$ and use $\psi=h_0^q$.
This trial belongs to $H^1_0$ since $h_0$ vanishes quadratically
at each endpoint. Direct differentiation gives
$(-\partial_t^2-q^2+(1-e)/h_0)\psi=0$. Thus
\[
 b\le s-(1-e)\frac{\int h_0^{2q-1}}{\int h_0^{2q}/(h_0+\eps)}
 < e+C\eps .
\]
For the strict step apply Jensen's inequality to the strictly
concave function $x/(x+\eps)$ with weight $h_0^{2q-1}$.
The weighted mean of $h_0$ is
$\int h_0^{2q}/\int h_0^{2q-1}=(4q-1)/(2q)$ by integration by parts.

Now assume $q\ge\sqrt3/2$. Write
$D=b/2+(1-q^2)(1+b)+b^2/[4(1-b)]$.
By \eqref{moment:square}, $0<\eps D\le K_0 b^2-a$. Moreover
\begin{align*}
 a-K_0 e^2&=\tfrac14(1-q)(4q^2-3)[4q^2(1-q)+3q+1]\ge0,\\
 CK_0&\le(9+7\sqrt3)/44<1/2 ,
\end{align*}
since $C$ and $K_0$ are positive and decreasing on this range.
Thus $b>e$ even at $q=\sqrt3/2$. Also $A=1-q^2\ge e/2$ gives
$D>(b+e)/2>CK_0(b+e)$. Hence
$C\eps\le CK_0(b-e)(b+e)/D<b-e$, contradicting the trial bound.

\paragraph{Checking the scalar bounds.}
All finite decimals in the estimates below represent exact rational
numbers. The polynomial comparisons can therefore be checked using
integer arithmetic. After any stated change of variable, clear the
positive denominators and multiply the polynomials in ascending powers.
For Bernstein comparisons, apply \eqref{ber} after rescaling the
interval to $[0,1]$. For a rounded minimum, first take the minimum
of the exact coefficients and then round down. This procedure
also reproduces the endpoint tests in Section~\ref{mid}.
For the transcendental bounds, the inequalities
$3.14159265358979<\pi<3.14159265358980$ follow from the identity
$\pi=16\arctan(1/5)-4\arctan(1/239)$ and the alternating series estimate.
Use the addition formulas to reduce the arguments of sine and cosine
to $[0,\pi/2]$ and that of arctangent to $|x|\le1/2$. For logarithms,
scale by powers of two to reach $1\le v\le2$ and use
$\log v=2\sum_{k\ge0}z^{2k+1}/(2k+1)$, $z=(v-1)/(v+1)$,
with a geometric tail bound. The same argument applies to the
exponential series once the ratios of successive terms have a
common upper bound less than one.

\section{The exceptional branch for odd jets}\label{wallall}

We consider the positive wall branch, for which $n=2p+1$,
$\sigma=+1$ and $j=p$, subject to \eqref{selected}. Both boundary
cells are long. Our aim is to prove $\zeta<1$ for the lower member
of the pair $h\pm u\phi_p$. The estimates for ordinary branches in
Section~\ref{ord} require $\phi>1-r$, whereas $\phi_p$ can fall
below $1-r$. When $p$ is large and $r$ stays away from one, we
use the smallness of this singular value to bound its second
derivative. When $r$ is close to one, we estimate the difference
between the free and physical transmissions. For the remaining
low degrees, stationarity gives an orthogonality condition that
we impose directly on the span of two or three Fourier modes.

\subsection{The smallest singular value and the division into cases}\label{sec:exception}
Here $\phi=\sigma_{\min}(rI+S)$. We invert the bidiagonal matrix
and remove the alternating signs by diagonal conjugation to obtain
\begin{equation}\label{chi}
 \phi=\frac{r^p}{\chi},\qquad
 \chi=\left\|\sum_{i=0}^{p-1}r^{p-1-i}S^i\right\|,\qquad
 \chi\ge \max\left(1,\frac{1-r^{p-1}}{1-r^2}\right).
\end{equation}
For the second lower bound, consider the bottom left $a$ by $a$
submatrix with $a=\lfloor p/2\rfloor$. It has rank one and norm
$\sum_{i=0}^{a-1}r^{2i}$. Maximizing the associated bilinear form
over pairs of nonnegative unit vectors shows that $\chi$ is
increasing and convex and that $0\le r\chi'\le(p-1)\chi$. Hence
\[
 0<\gamma,\qquad -\gamma\le\alpha_0\le0,\qquad
 0\le\kap\le p(p-1)r^{p-2}/\chi .
\]
Indeed, $\alpha_0\le0$ follows from convexity and $\phi(0)=0$.
For the last upper bound, put $a_1=r\chi'/\chi$ and differentiate
twice. The coefficient of $r^{p-2}/\chi$ is
$p(p-1)-2a_1(p-a_1)-r^2\chi''/\chi$. In particular
\[
 \phi\le r^p,\qquad \gamma\le p r^{p-1},\qquad
 \alpha_0\ge-(p-1)r^p .
\]

\paragraph{One-period trials.}
Since $\lambda_p=0$, every Dirichlet trial function on $(0,2\pi)$
has nonnegative energy. Otherwise, $p$ disjoint translates would
contradict the negative index $p-1$. Writing $a=\sqrt{s^2-1}$ and
testing first with $\psi=\sin(t/2)$ and then with $W\psi$, we obtain,
respectively,
\begin{equation}\label{period}
 q^2\le\tfrac14+\delta/a,\qquad
 b\le(\tfrac14+A)(s^2+\tfrac12)/s .
\end{equation}
For the first trial, $\int_0^{2\pi}\psi^2/W=\pi/a$ by periodicity
and the identity $\int_0^{2\pi}\cos t/W=0$. For the second, we use
$Q[W\psi]=\int W^2(\psi'^2+A\psi^2)-b\int W\psi^2$.
The $V$ moments of $\psi^2,\psi'^2$ vanish, and their moments
against $V^2$ equal half the corresponding masses.

\paragraph{The parameter ranges.}
Condition \eqref{selected} forces
$N\in\{p+2,p+4,\ldots\}$ with $N\le2p$, hence $q>1/2$.
In particular, $q>10/11$ is impossible for $p=5$, since $N=10$
would have the wrong parity. The table lists all contacts allowed by
\eqref{selected}. Write $k=q^2-\delta/s$. When the last column lists
Fourier modes, we apply a constrained test on their span.
\begin{center}
\small\renewcommand{\arraystretch}{1.15}
\begin{tabular}{@{}llll@{}}
\hline
$p$ & $q$ & Further condition & Estimate\\ \hline
$\ge5$ & $(1/2,10/11]$ & $r\le1/2$ & Section~\ref{wall:poly}\\
$\ge5$ & $(1/2,10/11]$ & $r\ge1/2$ & Section~\ref{larger}\\
$\ge6$ & $(10/11,1)$ & & Section~\ref{high}\\
$4$ & $(2/3,7/9]$ & $k\ge.41$ & Section~\ref{wall:poly}\\ \hline
$2$ & $(4/5,1)$ & & $e_2,e_4$\\
$3$ & $(5/7,6/7]$ & & $e_3,e_5$\\
$4$ & $(2/3,7/9]$ & $k\le.41$ & $e_4,e_6$\\
$4$ & $(8/9,1)$ & & $e_4,e_6,e_8$\\ \hline
\end{tabular}
\end{center}
The first four cases rely on the smallness of the singular value
or its derivatives. In the last four, the physical mode determines
a line or a plane in the indicated span. At $r=1/2$ and $k=.41$,
either of the corresponding estimates applies.

By \eqref{det}, we need to control $\kap=\phi''(r)$ and the ratio
$W_0=g_0/u$ of the free transmission to the physical transmission.
For fixed $p\ge3$, \eqref{chi} and the derivative bound above give
$\kap=O(r^{p-2})$ as $r\downarrow0$. For $p\ge5$ and $q\le10/11$,
we show that $W_0-1=O((1-r)^2)$ as $r\uparrow1$.
For $p\ge6$ and $q>10/11$, we estimate the derivatives in \eqref{loss}
directly, since $g_0$ diverges as $q\uparrow1$.

\subsection[The basic transmission bound]{The transmission bound for $1/2<q\le10/11$}
Assume $1/2<q\le10/11$. Until we turn to $r\ge1/2$, write
\[
 t=\delta/s,\; k=q^2-t>0,\; \tau=q^2-1/4,\;
 y=\sqrt{(s-1)/(s+1)},\; z=(1-y)/(1+y),\; d=1/r-1,
\]
\[
 H(k)=\sqrt{k}\cot(\pi\sqrt{k}/2),\quad
 g(k)=\sqrt{k}\csc(\pi\sqrt{k}),\quad \ell=\pi/2.
\]
Here $t$ is a scalar parameter and $k>0$ follows from $b>sA$.
The free transmission $g_0=g(q^2)$ increases with $q$. To bound it
in terms of $r$ in Section~\ref{wall:poly}, we will prove
\begin{equation}\label{wnew:gain}
 d\ge (9/2)\tau .
\end{equation}

We estimate the two terms in $\tau=t+(k-1/4)$ separately. The
difference between the lobe potentials controls $t$. When $k>1/4$,
we also use the neutral identity $O_++O_-=(1+r+\phi)u$ to control
the excess $k-1/4$.

\paragraph{Bounds from stationarity.}
With $\epsilon=s-1$ and $a=q(1-q)$, the square estimate in
Section~\ref{sec:wall} gives
\[
 \epsilon\bigg(\frac b2+(1-q^2)(1+b)+\frac{b^2}{4(1-b)}\bigg)
 \le (3/4+a)b^2-a .
\]
We claim that $\epsilon<.315$ and hence $y<.37$. If $\epsilon\ge.315$,
replacing $\epsilon$ by $.315$ and $q$ by $10/11$ can only decrease
the difference between the left and right sides. Multiplication by
$1-b$ then gives a cubic that is positive on $[0,1]$. To verify
positivity, split the interval into $[0,.73]$ and $[.73,1]$ and
substitute $b=(l+hX)/(1+X)$ on each subinterval $[l,h]$. After
multiplication by $(1+X)^3$, every coefficient exceeds $.001$.
We also use $\delta>4(s-1)/3$ to obtain
\begin{equation}\label{wnew:t}
 t\ge\frac{8y^2}{3(1+y^2)} .
\end{equation}

\paragraph{The sum of the odd responses.}
Measure $x$ from the center of a lobe. The two half-lobe potentials are
$-k\mp t\cos x/(s\pm\cos x)$. In terms of the mean
$Z=(o_++o_-)/2$ and the half-difference $Y=(o_+-o_-)/2$, the
average of the two odd energies is
\[
 \int_0^\ell \left[Z'^2-kZ^2+Y'^2-q^2Y^2+
          \frac{t s^2}{s^2-\cos^2 x}(Y-Z\cos x/s)^2\right]\,dx.
\]
Since $Y$ vanishes at both endpoints, its kinetic energy dominates
$q^2\int Y^2$. The minimum of the $Z$ term subject to $Z(0)=0$
and $Z(\ell)=1$ is $H(k)$. For the upper bound, take $Y=0$ and
$Z=\sin(\sqrt{k}x)/\sin(\sqrt{k}\ell)
\le\sin x$ as a trial pair. The identity
$\int_0^\ell \cos^2 x\,\sin^2 x/(s^2-\cos^2 x)\,dx=\pi z^2/4$
then gives
\begin{equation}\label{wnew:odd}
 2H(k)\le O_++O_-=(1+r+\phi)u\le 2H(k)+\tfrac{\pi}2t z^2.
\end{equation}

\paragraph{The ratio of the transmissions.}
Now measure $x$ from an endpoint of a full lobe. We need a lower
bound on $u/v$, so we estimate $u$ and $1/v$ from below.
For $\lambda<1$ let $K_\lambda$ be the Dirichlet Green kernel of
$-\partial_x^2-\lambda$ on $(0,\pi)$ and set
\[
 B_\pm=\int_0^\pi K_k(x,x)\frac{\sin x}{s\pm\sin x}\,dx .
\]
To estimate $u$, vary the potential linearly from $-k$ to
$-k-t\sin x/(s+\sin x)$. By the variation formula in the proof
of Lemma~\ref{detlem}, the derivative of the logarithm of the
transmission with respect to the coefficient of $-\sin x/(s+\sin x)$
is the integral of $\sin x/(s+\sin x)$ against the diagonal of the
corresponding Green kernel. Resolvent comparison bounds this diagonal
from below by $K_k(x,x)$. Integration gives
\[
                  u\ge g(k)\exp(tB_+).
\]

For the negative lobe put $S(x)=\sin(\sqrt{k}x)/\sqrt{k}$,
$U(x)=\sin x/(s-\sin x)$ and
\[
 B_1=\int_0^\ell \frac{S(\ell-x)S(x)}{S(\ell)}U(x)\,dx,\qquad
 B_2=\int_0^\ell \frac{S'(\ell-x)S(x)}{S'(\ell)}U(x)\,dx .
\]
Let $Y$ solve the initial-value problem for the potential $-k+tU$
with data $(0,1)$. Reflection gives $1/v=2Y(\ell)Y'(\ell)$.
In the Volterra equation
$Y(x)=S(x)+t\int_0^x S(x-\xi)U(\xi)Y(\xi)\,\dd\xi$,
the kernel is nonnegative up to $\ell$, as is its derivative with
respect to $x$. Using $Y\ge S$ in both integrals gives
\[
 \frac1v\ge\frac1{g(k)}(1+t B_1)(1+t B_2),\qquad
 B_1+B_2=B_-,\qquad B_2\ge B_1 .
\]
The identity for the sum follows from the sine addition formula and
reflection. To prove $B_2\ge B_1$, compare the integrands using
$\cot(\sqrt{k}(\ell-x))\ge\cot(\sqrt{k}\ell)$. The diagonal of the
Green kernel on the half-interval is bounded below by
$x(\ell-x)/\ell\ge(\pi/8)\sin(2x)$. Consequently
\[
 B_1\ge \frac{\pi}4\int_0^1\frac{v^2}{s-v}\,dv
 =\frac{\pi}4\left(s^2\log\frac{s}{s-1}-s-\frac12\right)>\frac12 ,
\]
using $s<1.315$.

\paragraph{Controlling the contribution of $t$.}
Suppose first $k\ge1/4$ and put $x=k-1/4$. The first sine mode
in $K_k-K_{1/4}$ gives the diagonal bound
\[
 K_k(\xi,\xi)\ge\sin\xi+
 \frac{2x}{\pi(1-k)(3/4)}\sin^2\xi.
\]
In particular
\begin{equation}\label{wnew:Bplus}
 B_+\ge\frac{\pi/2+8x/[3\pi(1-k)(3/4)]}{s+1}>\frac23 .
\end{equation}
Writing $B_0=\pi(1+y^2)z/y>4.4$ and $T=B_++B_-$, we also get
\[
 T\ge B_0(1+.95 x).
\]
Here the leading term is the integral of $2s\sin^2\xi/(s^2-\sin^2\xi)$.
The mean of $\sin\xi$ with respect to this weight is at least
$\int_0^\pi\sin^3\xi\,d\xi/\int_0^\pi\sin^2\xi\,d\xi=8/(3\pi)$,
since the additional factor in the weight increases with $\sin\xi$.
Combining the two transmission bounds gives
\[
 1+d\ge e^{tB_+}(1+tB_1)(1+tB_2)\ge 1+tT(1+.95t).
\]
Indeed the coefficient of $t^2$ in the product is
$B_+(T-B_+/2)+B_1(T-B_+-B_1)$. For fixed $T$ it decreases
when we first lower $B_1$ to $1/2$ and then lower $B_+$ to $2/3$,
since $B_2\ge B_1\ge1/2$. Its lower bound is
$7T/6-29/36>.95T$ for $T>4.4$. Since $x+t=\tau$, we obtain
\begin{equation}\label{wnew:d}
 d\ge t B_0(1+.95\tau),\qquad
 d\ge\tfrac83\pi y z(1+2.2y^2)\ge5y.
\end{equation}
For the second estimate, use $d\ge t B_0(1+.95t)$ and \eqref{wnew:t}.
Indeed, $(8/3)\cdot.95/(1+y^2)>2.2$ and $z(1+2.2y^2)$ decreases
on $[0,.37]$.

\paragraph{The case $k<1/4$.}
In this case $t>\tau$. At fixed $s,q$, reducing $t$ to $\tau$
decreases $u/v$ and sets $k=1/4$. To prove monotonicity, write
$X_\pm=G_{q,D}^{-1/2}M_\pm G_{q,D}^{-1/2}$ on a full lobe,
where $G_{q,D}=-\partial_x^2-q^2$ has Dirichlet boundary conditions
and $M_\pm=st/(s\pm\sin x)$. The logarithmic derivative of the
transmission ratio satisfies
\[
 t\,\partial_t\log(u/v)=
 \operatorname{Tr}\big[(I+X_+)^{-1}-(I+X_-)^{-1}\big]\ge0
\]
because $X_+\preceq X_-$. Each inverse differs from the identity
by a trace-class operator. At $t=\tau$, the first bound in
\eqref{wnew:d} uses only the kernel estimates and $s<1.315$.
It therefore holds even if the auxiliary point fails to satisfy
the stationarity or neutrality condition. Thus
$d\ge\tau B_0(1+.95\tau)$. If $B_0\ge4.5$, this proves
\eqref{wnew:gain}. Otherwise $y>.36$ and the original $t$ satisfies
$.30<t<q^2$ by \eqref{wnew:t} and $k>0$. Hence $\tau>.05$,
and $B_0(1+.95\tau)>4.4(1+.95\cdot.05)>4.5$.

\paragraph{Controlling the excess $k-1/4$.}
Return to $k\ge1/4$ and put $x=k-1/4$. To relate $x$ to $r$,
we now compare both sides of the neutral identity at the same
reference parameter $1/4$. Set $c=\cos\xi$ and
$E=2\int_0^\ell c^2/(s+c)\,\dd\xi$. Use the common odd trial
$\sqrt2\sin(\xi/2)$, whose square is $1-c$.
Comparison with the free kinetic parameter $1/4$ gives
\[
 2u\ge \exp(2x+tE),\qquad
 O_++O_-\le 1-(\pi-2)x+ 2t\int_0^\ell
             \frac{c^2(1-c)}{s^2-c^2}\,d\xi
 \le 1-(\pi-2)x+\frac{tE}{5s-4}.
\]
For the first bound, use the diagonal $\sin\xi$ of the Green kernel
on the full lobe and integrate the logarithmic derivative of the
transmission. The last bound follows from Jensen's inequality for
the decreasing concave function $(1-c)/(s-c)$ with weight
$c^2/(s+c)$. By the monotone likelihood ratio property, the weighted
mean of $c$ is at least its value at $s=1$, namely
$(3\pi/2-4)/(4-\pi)>.8$.

On the positive wall branch, $O_++O_-\ge(1+r)u$. Applying $1+w\le e^w$ gives
\[
 \pi x+tE\,\frac{10y^2}{1+9y^2}
 \le \log\frac{2}{1+r}\le \frac d{2+1.4d}.
\]
For the upper bound, differentiate
$w/(1+.4w)-\log(1+w)$ on $0\le w\le1$, check the endpoints
and take $w=d/(2+d)$.
Suppose that $d<(9/2)\tau$. Then $1+.95\tau\ge 1+y$ since $d\ge5y$.
Using $E\ge\pi/[2(s+1)]>2/3$ in the preceding display gives an
upper bound for $\pi x/d$. For the remaining term, we use
$t/d\le 1/[B_0(1+y)]$ from \eqref{wnew:d}. Adding the bounds gives
\[
 \frac{\tau}{d}\le\frac1\pi
 \left[\frac1{2+7y}+
 \frac{y(1-.9y^2)}{(1-y)(1+y^2)}\right]
 \le\frac1\pi\left[\frac1{2+7y}+1.25y\right]<\frac29 .
\]
Indeed, $20/[3\pi(1+9y^2)]>.9$ and the cubic
$1.25(1-y)(1+y^2)-1+.9y^2$ is decreasing and positive at $.37$.
For the last inequality, convexity reduces the check to the
endpoints $0,.37$. This contradiction proves \eqref{wnew:gain}.

\subsection[Small transmission ratios]{Small transmission ratios and the lower nine-jet interval}\label{wall:poly}
We first apply the preceding bound to $p=4$ and then treat
$p\ge5$. For the remaining low degrees, we use the constrained
curvature test developed in Section~\ref{small}.

\paragraph{Nine jets with $2/3<q\le7/9$ and $k\ge.41$.}
Suppose $p=4$, $2/3<q\le7/9$ and $k\ge.41$. The lower bound
on $k$ allows a direct estimate of both $r$ and $W_0$. Indeed
$t=q^2-k<.195$ and $s\le(1-.75t)^{-1}<1.172$. By
\eqref{wnew:Bplus}, $B_+>.86$. Divide \eqref{wnew:odd} by
$u\ge g(k)e^{.86t}$ and use $2H(k)/g(k)=2(1+\cos(\pi\sqrt{k}))$
and $z^2\le1$. This yields
\[
 r\le(1.147+2.223t)e^{-.86t}-1<.34,\qquad
 W_0=\frac{g(q^2)}{u}\le\frac{g((7/9)^2)}{g(.41)}<1.72 .
\]
The first upper bound increases up to $.195$. The bottom left
two-by-two submatrix in the definition of $\chi$ gives the lower
bound $1+r^2$. Hence $\kap\le12r^2/(1+r^2)<1.244$,
$\gamma>0$ and $\alpha_0\ge-3r^4>-.041$.
Substitution in \eqref{det} yields
\[
 \zeta\le \frac{\kap}2
 \left(\frac{W_0-r}{1+\gamma}+\frac{r^2(W_0-1)}{1+\alpha_0}\right)
 \le\frac{6r^2(1.72-r+.76r^2)}{1+r^2}<.913 .
\]
Differentiation shows that the last rational function increases on
$[0,.34]$. The Fourier test in Section~\ref{low:nine} covers the
remaining range $k\le.41$.

\paragraph{Degrees $p\ge5$ with $r\le1/2$ and $q\le10/11$.}
The factor $r^{p-2}$ improves the bound on $\kap$ as $r$ decreases,
but \eqref{wnew:gain} then allows a larger free transmission.
We retain the dependence on $r$ in both estimates to bound their
product over a single interval.

\paragraph{A bound on $\kap$ uniform in $p$.}
We claim that
\begin{equation}\label{wnew:kappa}
 \kap\le\frac{20r^3(1-.45r^2)}{1+r^2}.
\end{equation}
For $p\ge6$, use $p(p-1)r^{p-5}\le15$ and $\chi\ge1+r^2$.
For $p=5$, write $a=r\chi'/\chi$. We first prove $a\ge r^2$.
Reversing the rows of the matrix defining $\chi$ gives a symmetric
matrix with entries $r^{i+j}$ for $i+j<p$ and zero otherwise,
where the indices start at zero. Let $x$ be its positive unit
Perron vector. Differentiation gives $a=2\sum_i i x_i^2$.
The eigenvector equations imply
$x_1=r(1-r^{2p-2}/\chi^2)x_0$, whence
\[
 a\ge 2(1-x_0^2)\ge
 \frac{2r^2(1-r^{2p-2})^2}{1+r^2(1-r^{2p-2})^2}\ge r^2 .
\]
Since $a\le p-1$, we obtain $2a(p-a)\ge 2r^2(p-r^2)$.
Differentiating $\phi=r^p/\chi$ twice and using $\chi''\ge0$
now gives \eqref{wnew:kappa}.

\paragraph{Bounding the reciprocal transmission.}
The positive-lobe comparison and \eqref{wnew:odd} give
$u\ge\max\{g(k),2H(k)/(1+r+\phi)\}$.
As functions of the kinetic parameter, the first term increases
and the second decreases. They coincide at $k=(\theta/\pi)^2$,
where $\cos\theta=(r+\phi-1)/2$. Since $\phi\le r^5\le r/16$,
we set $b_0=1-17r/16$ and obtain
\[
 \frac1u\le\frac{\pi\sin\theta}{\theta}
 \le\frac{1-b_0^2/8}{1/2+7 b_0/44}\le 4/3+3r/4 .
\]
For the middle inequality use $\theta\ge\pi/2+b_0/2$ and
$\sin\theta\le\sqrt{1-b_0^2/4}$. The last is a quadratic inequality
on $[0,1/2]$.

\paragraph{Reduction to one variable.}
Since $\gamma>0$ and $\alpha_0\ge-(p-1)r^p\ge-1/8$,
\eqref{det} and \eqref{wnew:kappa} give
\begin{equation}\label{wnew:last}
 \zeta\le\frac{10r^3(1-.45r^2)}{1+r^2}
     \left[W_0-r+\tfrac87 r^2(W_0-1)\right],
 \qquad W_0=g(q^2)/u\ge1.
\end{equation}
This upper bound increases with both $r$ and $W_0$ on the stated
range. Indeed, logarithmic differentiation shows that even
$r^3(1-.45r^2)(1-r)/(1+r^2)$ is increasing.
Solving \eqref{wnew:gain} for $q^2$ gives
$q^2\le (r+8)/(36r)$. This bound coincides with the independent
upper bound $100/121$ at $r=968/3479$. Thus, setting
\[
 R=\max\{r,968/3479\},\qquad X_0=\frac{R+8}{36R},
\]
we have $q^2\le X_0\in[17/36,100/121]$. We may now replace $r$ by
$R$ in \eqref{wnew:last} and bound $g(q^2)$ by $g(X_0)$.
Evaluating the Fourier cosine series of $\cos(\sqrt{x}\xi)$ on
$[0,\pi]$ at $\xi=0$ gives the following bound on the indicated range
\[
 \pi g(x)=1+2x\sum_{j\ge1}\frac{(-1)^{j-1}}{j^2-x}
 \le \frac{1+x}{1-x}-.33x .
\]
Indeed, keep the first three terms and use
$10/[(4-x)(9-x)]>.33$.
Combining this estimate with the bound on $1/u$ gives
$W_0\le X/(RY)$, where
\[
 X=(4/3+3R/4)\,[36R(37R+8)-.33(R+8)(35R-8)],\quad
 Y=3.14\cdot36(35R-8).
\]
Clearing positive denominators, we see that the resulting upper
bound in \eqref{wnew:last} is strictly less than one if and only if
\[
 Q(R):=(1+R^2)Y-10R^2(1-.45R^2)\left[
 (1+8R^2/7)X-(R^2+8R^3/7)Y\right]>0 .
\]
To verify positivity on the slightly larger interval $[.278,.5]$,
set $R=(.278+.5Z)/(1+Z)$ for $Z\ge0$. In order of increasing
powers of $Z$, the coefficients of $(1+Z)^9 Q((.278+.5Z)/(1+Z))$
exceed the respective entries of
\[
 (2,452,3179,9732,16687,17418,11267,4386,934,83).
\]
These bounds follow by expanding the displayed factors. The
positive leading coefficient also gives positivity at $R=.5$.
Since the denominators remain positive on the closed interval,
the upper bound stays uniformly below one.

\subsection[Large transmission ratios]{The range $r\ge1/2$ for $p\ge5$}\label{larger}
We continue to assume $1/2<q\le10/11$, although the estimates
below require only $1/2<q<1$. For $r$ near one, the decomposition
$W_0-r=(1-r)+(W_0-1)$ in \eqref{det} leads us to bound
$(1-r)\kap$ and $(W_0-1)/(1-r)$ separately. Set
$D=(1-r)/r\le1$, $a=\sqrt{s^2-1}$ and $k=q^2-\delta/s$.

\paragraph{The quadratic bound on $W_0-1$.}
We first prove
\begin{equation}\label{Wbound}
 0\le W_0-1\le .21D^2,\qquad W_0=g_0/u .
\end{equation}
The logarithmic derivative of the transmission gives a bound on
$\log W_0$ in terms of $\delta/(1-q^2)$. To control $\delta$ and
$q^2$, we apply \eqref{transplus} three times. A lower bound
$c\sin x$ on the diagonal of the Green kernel for the positive lobe
gives $D\ge2\pi c\,\delta/[a(s+a)]$. Each new bound on $\delta$
improves the lower bound on $k$, which in turn increases the
admissible value of $c$. The successive estimates are
\[
\begin{array}{c|ccc}
 c & s< & \delta/a< & \delta<\\\hline
 \pi/4 & 1.15 & .349D & .20D^2\\
 .882 & 1.09 & .275D & .12D^2\\
 .92 & 1.08 & .258D & .104D^2
\end{array}
\]
To verify each row, use $\delta>4(s-1)/3$ and $D\le1$.
The function $(s-1)/(a(s+a))$ has a single critical point, a
maximum. It therefore suffices to test the proposed upper bound
for $s$ and the endpoint $1.52$ to exclude the entire interval
between them. The last two columns follow from
$\delta/a\le D(s+a)/(2\pi c)$ and $a^2<3(s+1)\delta/4$.
The choice in the first row follows from $k>0$. To justify the
next two choices, first suppose that $r\le3/4$ and put
$\omega^2=q^2-\delta/(s+1)$. Comparing the two odd responses
and $u$ with their counterparts for the constant kinetic parameter
$\omega^2$ gives
\[
 2(1+\cos\pi\omega)\le (O_++O_-)/u=1+r+\phi<2,
\]
since $\phi\le r^p$. Thus $\omega^2>1/4$ and
$k=\omega^2-\delta/[s(s+1)]>1/4-\delta/2$. For $r>3/4$, we
instead use $q>1/2$ and $D<1/3$. The first row now gives $k>.15$
and the second gives $k>.19$. Whenever $k\ge1/4-\xi$, the free
Dirichlet gap at $1/4$, together with form ordering and evaluation
on the diagonal, allows us to take $c=.75/(.75+\xi)$. This
justifies the two successive improvements.

The period test \eqref{period} and the last row give
$q^2\le1/4+\delta/a<.508$. Recall that the kernel parameter is
the coefficient subtracted from $-\partial_x^2$. Comparing
the free Dirichlet forms at $q^2$ and $1/4$ gives
$K_{q^2}(x,x)\le .75\sin x/(1-q^2)$.
Adding the nonnegative potential $\delta/(s+\sin x)$ can only
decrease the diagonal. Integrating the logarithmic derivative
of the transmission yields
\[
 \log W_0\le\int_0^\pi K_{q^2}(x,x)\frac{\delta}{s+\sin x}\,\dd x
 \le\frac{.75(\pi-2)}{1-q^2}\delta<.182D^2 .
\]
Convexity of the exponential on $0\le D^2\le1$ proves \eqref{Wbound}.

\paragraph{The factor $(1-r)\kap$.}
Put $J=(1-r)\kap/2$. For $m_*=\lfloor p/2\rfloor$ the
corner bound on $\chi$ gives
\[
 J\le\frac{p(p-1)}{2m_*}r^{p-1-m_*}(1-r)<.75,
\]
where $\chi\ge\sum_{i=0}^{m_*-1}r^{2i}\ge m_*r^{m_*-1}$.
For odd $p=2m_*+1$ the maximum of this upper bound is
$(2m_*+1)m_*^{m_*}/(m_*+1)^{m_*+1}$.
It decreases for $m_*\ge2$ by $\log(1+1/m_*)>2/(2m_*+1)$.
For even $p=2m_*$ the maximum has the same expression with $m_*-1$.
If $1/2\le r\le.6$, the sharper $\chi\ge1+r^2$ gives
$J\le10r^3(1-r)/(1+r^2)<.636$, since $p(p-1)r^{p-2}$ decreases
for $p\ge5$ and the displayed bound increases with $r$ here.

\paragraph{Combining the bounds.}
By \eqref{det}, $\alpha_0=\phi-r\gamma\ge-r\gamma$
and \eqref{Wbound},
\[
 \zeta\le J\left(\frac{1+.21(1-r)/r^2}{1+\gamma}
              +\frac{.21(1-r)}{1-r\gamma}\right).
\]
The expression in parentheses is convex in $\gamma\in[0,1]$.
At $\gamma=1$ it is at most $.92$. At $\gamma=0$ it is at
most $1.525$ for $r\ge1/2$ and at most $1.32$ for $r\ge.6$.
Combining these endpoint estimates with the bounds above gives
the upper bounds for $\zeta$, namely $.636\cdot1.525=.9699$
on $[1/2,.6]$ and $.75\cdot1.32=.99$ on $[.6,1)$.

\subsection[Near the upper frequency limit]{The range $q>10/11$ for $p\ge6$}\label{high}
As $q\uparrow1$, the free transmission $g_0$ across a full lobe
diverges in \eqref{det}. On a half-lobe with both endpoint values
prescribed, the first Dirichlet eigenvalue is $4$. We can therefore
compare the response matrix on the half-lobe with its free counterpart
at $q=1$. To use this comparison in \eqref{loss}, we first prove
\begin{equation}\label{highbounds}
                     G_-<.6,\qquad r<.25 ,
\end{equation}
where $G_-=o_-'(0)$ is the transmission across a negative half-lobe.

\paragraph{Locating the comparison point.}
The transmissions decrease as $\delta$ increases at fixed $s,q$.
We show below that their ratio $r=v/u$ also decreases. We can
therefore estimate both quantities in \eqref{highbounds} at an
explicit lower bound for $\delta$. In the present range $0<A<.174$,
we claim that
\begin{equation}\label{hightrials}
 s<1.52-1.1A,\qquad
 \delta>\delta_0:=.67-1.43A+(.81-A)(s-1).
\end{equation}
For the first inequality, put $\epsilon=s-1$ and $a=q(1-q)$.
The square identity at stationarity gives
\[
 \epsilon[b/2+A(1+b)+b^2/(4(1-b))]\le(3/4+a)b^2-a .
\]
Replace $\epsilon$ by $.52-1.1A$ and subtract the right side from
the left. This difference is concave in $A$, since
$a=\sqrt{1-A}-(1-A)$ is concave. At $A=0$ it is positive by
$3b(1-b)/(2-b)<.52$. At $.174$, replace $a$ by the smaller $.082$,
multiply by $4(1-b)$ and put $z=b-.75$. The result is
\[
 .0221212+.1172416z+3.6026944z^2+3.328z^3>0
\]
by $z\ge-.75$ and the quadratic discriminant.

For the second bound take $\psi=10\sin(t/2)+\sin(2t)$.
Nonnegativity of the period trial $W\psi$ gives
\[
 0\le(29+101A)(s^2+\tfrac12)-\frac{(832+512A)s}{21\pi}
                   -b\left(101s-\frac{256}{21\pi}\right).
\]
Indeed the moments of $\psi^2$ against $1,V,V^2$ are
$101\pi,-256/21,101\pi/2$, and those of $\psi'^2$ are
$29\pi,-416/21,29\pi/2$. At $b=s-\delta_0$, the right side is
affine in $A$ and convex in $s$ with leading coefficient $9.81$.
Substituting the four vertices of $[0,.21]\times[1,1.7]$ gives
negative values in each case ($3.14159<\pi<3.14160$). Since the
expression decreases with $b$, we must have $b<s-\delta_0$.
We use the validity of the second inequality in \eqref{hightrials}
on this larger rectangle in Section~\ref{wall:three}.

\paragraph{Monotonicity at fixed $s,q$.}
For the comparison in this paragraph, vary $\delta$ at fixed $s,q$,
so $b=s-\delta$ also varies. On a full lobe put
\[
 X_\pm=G_{q,D}^{-1/2}M_\pm G_{q,D}^{-1/2},\qquad
 G_{q,D}=-\partial_x^2-q^2,\qquad M_\pm=\frac{\delta}{s\pm\sin x},
\]
with Dirichlet data for $G_{q,D}$. The derivative of the logarithm
of either transmission with respect to $\log\delta$ is
$-\operatorname{Tr}[X_\pm(I+X_\pm)^{-1}]$.
Since $X_-\succeq X_+$, inversion reverses the order and yields
$\partial_\delta\log(v/u)\le0$. The same variation formula on the
negative half-lobe gives $\partial_\delta G_-\le0$. To prove
\eqref{highbounds}, it thus suffices to work at $\delta_0$.
We bound $v(\delta_0)$ from above and $u(\delta_0)$ from below.

\paragraph{The negative lobe at $\delta_0$.}
For $c=\cos x$, $0\le x\le L=\pi/2$, we have
\[
 \frac{\delta_0}{s-c}-q^2\ge -.41+\frac{.49c}{1.33-c}.
\]
After clearing denominators, the numerator of the difference is
affine in $s$. At both $s=1$ and $s=1.52-1.1A$, it is affine
in $A$, so it suffices to consider $A=0,.174$. For $A=0$, the
numerator is concave in $c$. For $A=.174$, its derivatives in
$c$ at the two endpoints of the speed interval are
$.0581+.148c$ and $-.175206+.148c$, respectively. All eight
endpoint values of the numerator exceed $.001$.

At $\delta_0$, let $Y,C$ solve the negative half-lobe equation
with data $(0,1),(1,0)$ at the center $x=0$. One application of
Duhamel's formula with constant coefficient $-.41$ gives
\[
 Y(L)>1.675,\qquad C(L)>1.515 .
\]
Indeed, write $S(x)=\sin(\nu x)/\nu$, $U(x)=\cos(\nu x)$,
$\nu=\sqrt{.41}$. The initial terms are
$S(L)>1.319$ and $U(L)>.535$. Add, respectively,
\[
 \int_0^{1.5}
 \frac{.49(1-x^2/2+x^4/27)}{.33+x^2/2}
 (1.57-x)(1-\tfrac{.41}6(1.57-x)^2)
 \begin{cases}x(1-\tfrac{.41}6x^2),\\1-.205x^2\end{cases}
 \,\dd x .
\]
Direct integration shows that the two correction integrals exceed
$.356$ and $.98$, respectively. The integrands give lower bounds by
Taylor's inequalities for sine and cosine on $[0,\pi/2]$.
The two correction integrals are approximately $.35621642$ and
$.98063424$, in the order displayed.
To evaluate the integrals of $x^i/(.33+x^2/2)$, use the recurrence
$I_i=2(1.5)^{i-1}/(i-1)-.66I_{i-2}$ for $i\ge2$, with
$I_0=2\arctan(1.5/\sqrt{.66})/\sqrt{.66}$ and
$I_1=\log(1+2.25/.66)$. By reflection,
\[
 G_-(\delta_0)=1/Y(L)<.6,\qquad
 v(\delta_0)=1/(2Y(L)C(L))<.199 .
\]

\paragraph{The positive lobe at $\delta_0$.}
For $t=\delta_0/s$ and $k=q^2-t$, we have
$k=.19+(.14+.43A)/s>1/4$.
On the positive full lobe, we start with the constant kinetic
parameter $1/4$ and increase it by $k-1/4+t\sin x/(s+\sin x)$.
The initial Green kernel has diagonal $\sin x$. Integrating the
logarithmic derivative of the transmission and using resolvent
ordering gives
\[
 u(\delta_0)\ge \tfrac12 \exp\left(2(k-1/4)+\frac{\pi t}{2(s+1)}\right)>.8 .
\]
Indeed, with $t=q^2-k$, the exponent increases with $k$ and, for
fixed $k$, decreases with $s$. At $s=S=1.52-1.1A$, replacing
$\pi/2$ by $1.57$, subtracting $.48$ and multiplying by $S(S+1)$
gives $.120544+.06523A+.055A^2>0$.
At the stationary neutral mode, monotonicity now gives
\[
 G_-(\delta)\le G_-(\delta_0)<.6,\qquad
 r(\delta)\le r(\delta_0)=\frac{v(\delta_0)}{u(\delta_0)}
 <\frac{.199}{.8}<.25 .
\]
This proves \eqref{highbounds}. Only the comparison value
$u(\delta_0)$ has been bounded below by $.8$.

\paragraph{The two-endpoint response at the stationary neutral.}
We again differentiate with respect to $\eta$ at fixed $b,q$.
Equation~\eqref{stat:raw} expresses $\dot v-r\dot u$ in terms of
$\dot v$ and $\dot O_++\dot O_-$. The scalar inequality \eqref{gram}
controls the odd responses. To estimate $\dot v$, we retain the
center value as a second boundary datum on the negative half-lobe.
With the endpoints ordered as $(L,0)$, write the response matrix as
$D=\left(\begin{smallmatrix}a&-G\\-G&d\end{smallmatrix}\right)$,
where $G=G_-$, $O_-=a$, $E_-=a-G^2/d$, $v=G^2/(2d)$.
Let $D_{\rm free}(q)$ denote the two-endpoint free matrix and set
$M=1-G$. Increasing $q$ to $1$ decreases the free energy at fixed
data, hence also its minimum. The zero-trace kinetic gap on the
half-lobe remains positive. Since $D_{\rm free}(1)$ has zero
diagonal and off-diagonal $-1$,
\[
 0\prec D-D_{\rm free}(q)\preceq
 C_1:=D-D_{\rm free}(1)=\begin{pmatrix}a&M\\M&d\end{pmatrix}.
\]
Inversion reverses the order. Thus \eqref{matrixgram} gives
$\ddot D/2\succeq\dot D (D-D_{\rm free}(q))^{-1}\dot D
 \succeq\dot D C_1^{-1}\dot D$.
Put $X=\dot D(1,G/d)^T$, $C=X_1-MX_2/d$, $T=\dot G/d$ and
$D_0=\dot a+MT$. The center value that minimizes the energy for
$E_-$ is $G/d$. When we differentiate the minimum twice, we must
subtract $X_2^2/d$ from half the second derivative at fixed data.
Completing the square gives
\[
 \ddot E_-/2\ge X^TC_1^{-1}X-X_2^2/d=\frac{C^2}{a-M^2/d},\qquad
 \ddot O_-/2\ge \frac{D_0^2}{a-M^2/d}+dT^2 .
\]
To see the dependence on the weights explicitly, let $1/\Lambda$
be a common positive lower bound for $w_\pm,1-w_\pm$. Since
$2\dot v=(G/M)[C-D_0+(1+M)T]$, weighted Cauchy--Schwarz
and \eqref{loss} give
\[
 \frac{\dot v^2}{u\Bres}
 \le \Lambda\frac{G^2}{4uM^2}
 \left[2(a-M^2/d)+\frac{(1+M)^2}{d}\right]
 =\Lambda\left[
   \frac{G^2a}{2M^2u}
   +\frac{r(1+2M-M^2)}{2M^2}\right].
\]
Similarly \eqref{gram} and positivity of the free odd response give
\[
 \frac{(\dot O_++\dot O_-)^2}{u\Bres}
 \le \Lambda\frac{O_++O_-}{u}=\Lambda(1+r+\phi).
\]
Since $|\alpha_0|,\gamma\le p r^{p-1}\le6/4^5$, we may take
$\Lambda=2.02$. Using $a/u\le1+r+\phi<1.251$, $M>.4$ and
\eqref{highbounds}, we find that the two ratios are less than
$5.5$ and $2.54$, respectively.

\paragraph{Using stationarity.}
Set $\rho=r/(1+\alpha_0)<.252$. The identity
$(1+\alpha_0)\dot u+(1+\gamma)\dot v=\dot O_++\dot O_-$ yields
\[
 \dot v-r\dot u=(1+\rho(1+\gamma))\dot v-\rho(\dot O_++\dot O_-).
\]
Now $1+\rho(1+\gamma)<1.254$ and
$\kap\le p(p-1)r^{p-2}\le30/4^4$. Substitution into \eqref{loss}
gives the required uniform bound
\[
 \zeta\le \frac{15}{4^4}
  (1.254\sqrt{5.5}+.252\sqrt{2.54})^2<.67 .
\]

\subsection{A constrained curvature test for the remaining cases}\label{small}
For the remaining cases on the positive wall branch, we use
stationarity to impose one orthogonality condition. Strict curvature
follows if the resulting constraint preserves a specified number of
negative directions. We can test this condition on just two or three
Fourier modes. We allow the free operator to have a nontrivial kernel
so that the lemma also applies to the endpoint limits in
Appendix~\ref{app:uniform}.

For $n=2p+1$, restrict the physical mode of label $j$ to the
half-channel $I=(0,n\pi/2)$. The left endpoint carries a Dirichlet
condition. Reflection gives a Dirichlet condition at the right
endpoint for even $j$ and a Neumann condition for odd $j$.
In this subsection, we equip $G=-\partial_t^2-q^2$ and $Q=G+P$
with these boundary conditions. Let $n^-$ and $n^{\le0}$ denote
the negative and nonpositive eigenvalue counts, respectively.
Set $Z=(\ker G)^\perp$, let $\Pi$ be the orthogonal projection onto
$Z$, and write $G^\dagger$ for the inverse on $Z$ extended by zero
on $\ker G$. Set
\[
 C_Z=\Pi(P^{-1}+G^\dagger)\Pi|_Z,\qquad
 g=(b+V)Pf=\delta(I+G)f .
\]
The last equality follows from $Qf=0$.

\begin{lemma}[Constrained curvature test]\label{lem:constrained}
At a stationary neutral on this half-channel,
\begin{equation}\label{CZ:inertia}
 n^-(C_Z)=n^-(G)-n^{\le0}(Q).
\end{equation}
If $Z\cap g^\perp$ contains a subspace $E_0$ of this dimension
on which $C_Z$ is strictly negative, then $\lambda_{j,ss}>0$.
This holds also at $q=1$ provided $s>1$ and $\delta>0$.
\end{lemma}
\begin{proof}
\emph{Counting the directions.} Put
\[
 \mathcal A=P^{-1/2}G P^{-1/2},\qquad
 \mathcal D(\mathcal A)=\{v:P^{-1/2}v\in\mathcal D(G)\}.
\]
The closed form of $G$ transported by the bounded isomorphism
$P^{-1/2}$ defines this selfadjoint operator with compact resolvent.
In particular $\ker \mathcal A=P^{1/2}\ker G$, and $U=P^{-1/2}$ maps
$Z$ bijectively onto $(\ker \mathcal A)^\perp$. For $h\in Z$,
\[
 \mathcal A(P^{1/2}G^\dagger h)=Uh.
\]
Thus $P^{1/2}G^\dagger h-\mathcal A^\dagger Uh\in\ker \mathcal A$.
Pairing with $Uh$ removes this possible kernel component and gives
\[
 \ip{C_Zh}{h}=\ip{(I+\mathcal A^\dagger)Uh}{Uh}.
\]
Exactly the eigenvalues of $\mathcal A$ in $(-1,0)$ contribute to the
negative count. As $\mathcal A+I=P^{-1/2}QP^{-1/2}$, congruence of forms
yields
\[
 n^-(C_Z)=n^-(\mathcal A)-n^{\le0}(\mathcal A+I)
         =n^-(G)-n^{\le0}(Q).
\]

\emph{Testing the derivative.}
Choose a smooth local family for the simple physical eigenvalue,
set $Y=-\partial_\eta f$ and put $h=GY$. Since $P_\eta f=Pg$ and
$\lambda_{j,\eta}=0$, differentiation gives
\[
 QY=Pg,\qquad h=P(g-Y)\in Z,\qquad
 C_Zh=\Pi(g-Y)+\Pi Y=\Pi g .
\]
Here $G^\dagger GY=\Pi Y$. Differentiating the eigenvalue equation
again, pairing with $f$ and using $P_{\eta\eta}=2P_\eta^2/P$ gives
\[
 \tfrac12\lambda_{j,\eta\eta}\|f\|^2
 =\int_I P(g^2-gY)\,\dd t=\ip{g}{h}=\ip{C_Zh}{h}.
\]
Let $F_0$ be the $C_Z$-form orthogonal complement of $E_0$ in $Z$.
The Gram matrix on $E_0$ is negative definite, so $Z=E_0\oplus F_0$.
Maximality of the dimension makes the form nonnegative on $F_0$.
Now $h\in F_0$ since $C_Zh=\Pi g$. If its energy were zero,
polarization of the nonnegative form on $F_0$ would give
$\ip{C_Zh}{w}=0$ for every $w\in F_0$. The same holds on $E_0$,
forcing $C_Zh=0$. Yet $f(0)=f''(0)=0$ and $f'(0)\ne0$ by
uniqueness, so differentiating $g=\delta(1-P)f$ gives
$g''(0)=2\sigma\delta^2 f'(0)/s^2\ne0$. Every element of $\ker G$
has second derivative zero at the left endpoint.
Thus $\Pi g\ne0$ and $\lambda_{j,\eta\eta}>0$.
Since $\lambda_{j,\eta\eta}=\delta^4\lambda_{j,ss}$ at stationarity,
this proves the lemma.
\end{proof}

For the labels in \eqref{selected}, $G$ is invertible on $I$.
Indeed, a free mode in the kernel would have label $nq=N+1$,
which has the opposite parity. Thus $Z=L^2(I)$ and
\begin{equation}\label{Cfree}
 \C:=\delta C_Z=W+\delta G^{-1},\qquad
 m:=n^-(C_Z)=\lceil N/2\rceil-\lceil j/2\rceil=(N-j)/2 .
\end{equation}
The two ceiling functions count the free and physical modes,
respectively, in the chosen parity class. We now construct $E_0$
for each of the last four rows of the table in
Section~\ref{sec:exception}.

\paragraph{Fourier data.}
Consider a stationary neutral mode on the positive wall branch,
so $\sigma=+1$ and $j=p=(n-1)/2$. To apply Lemma~\ref{lem:constrained}
on the half-channel $I$, we seek a subspace of $g^\perp$ on
which $\C$ is strictly negative. We need a line when $m=1$ and
a plane when $m=2$. Only the upper nine-jet interval requires a
plane. In each case we start with $m+1$ free modes and impose
one orthogonality condition.

Write $f$ for the physical eigenfunction restricted to $I$. For
$k\equiv p\pmod 2$ set
\[
 e_k(t)=\sqrt{\frac4{n\pi}}\sin(kt/n),\qquad
 f_k=\ip{f}{e_k},\qquad d_k=A+k^2/n^2.
\]
Since $g=\delta(I+G)f$, we have $\ip{g}{e_k}=\delta d_k f_k$.
Thus, if $f_i\ne0$, the constraint in the span of $e_i,e_k$
selects the line generated by
\[
 \tau e_i-e_k,\qquad \tau=\frac{d_k f_k}{d_i f_i}.
\]
A bound on the ratio of the \emph{physical} Fourier coefficients
therefore constrains the direction of this line. The sine product formula
on $I$ and the diagonal action of $G$ give the matrix entries
\begin{equation}\label{small:entries}
 \begin{aligned}
 V_{ik}&=\ip{V e_i}{e_k}
 =\frac{2n}{\pi}\left(\frac1{n^2-(i-k)^2}-\frac1{n^2-(i+k)^2}\right),\\
 \C_{ik}&=\ip{\C e_i}{e_k}
 =V_{ik}+\mathbf 1_{i=k}\left(s-\frac{\delta}{q^2-i^2/n^2}\right).
 \end{aligned}
\end{equation}
We use $1<s<1.52$ throughout, by the moment bound following \eqref{mom}.

\paragraph{The five-jet test.}
Here $p=2$ and $4/5<q<1$. The mode $f$ is the positive Dirichlet
ground state on $(0,L)$, where $L=5\pi/2$. We prove
$0<f_4/f_2<5/4$ by comparing $f$ with its reflection to determine
the sign of the ratio and then with a sine function to bound its
magnitude.

\paragraph{The signs of the coefficients.}
Put $z=q^2-.64\in(0,.36)$. The trial $(s+\sin t)\sin(t/2)$
in \eqref{period} yields
\[
 \delta\ge (.39+z)s-(.305-.5z)/s
 \ge \tfrac12(s+1)(.085+1.5z).
\]
For the second inequality, the difference between the two sides
vanishes at $s=1$ and has positive derivative for $s\ge1$.
With $a=\sqrt{s^2-1}$, \eqref{trans} now gives
\[
 \frac{1-r}{r}\ge
 \frac{\pi^2\max\{.085,s-1\}}{2a(s+a)}>\frac12 .
\]
The middle expression decreases up to $s=1.085$. Beyond this point,
$(s-1)/(a(s+a))=y(1-y)/(1+y)$ with $y=s-a$, and its only
interior critical point is a maximum. Thus it suffices to check the
bound at $1.085$ and $1.52$. We conclude that $r<2/3$.

Normalize $f(\pi)=1$ and put $B_{\rm node}=f(2\pi)$. The interface
equations and odd reflection about $L$ give
\[
 h=vB_{\rm node},\qquad (h+u)B_{\rm node}=v,\qquad
 B_{\rm node}=\frac{r}{1+rB_{\rm node}}<\frac12.
\]
In the half-lobe coordinate from the extremum to the interface,
the Wronskian gives $2u=e_+(0)o_+'(0)$. Since $M_+<q^2$, the
positive solution $e_+$ is concave and $e_+(0)\ge1$. Therefore
\[
 f'(0)=u>B_{\rm node}\,o_+'(0)=-f'(L).
\]
Let $\widetilde f(t)=f(L-t)$. We have
\[
 (f'\widetilde f-f\widetilde f')'
   =(P(t)-P(L-t))f\widetilde f .
\]
Since $\sin(L-t)=\cos t$, the right side is positive up to $\pi/4$
and negative from $\pi/4$ to $L/2$. The Wronskian vanishes at zero.
Thus $f/\widetilde f$ initially increases and can change monotonicity
at most once. Its limit at zero exceeds one, and its value at $L/2$
is one. Hence $f>\widetilde f$ on $(0,L/2)$. Pairing $t$ with $L-t$
in the integral against $e_4$ gives $f_4>0$, while $f_2>0$ follows
from positivity.

\paragraph{An upper bound for the ratio.}
Take $\omega=5/6$. The lower bound on $\delta$ gives
\[
 q^2-P\le q^2-\delta/(s+1)\le .5975+.25z<\omega^2.
\]
Wronskian comparison at zero therefore shows that
$f(t)/\sin(\omega t)$ increases on $(0,\pi/\omega)$.
The ratio $f_4/f_2$ is the weighted average of the decreasing
function $2\cos(2t/5)$ with weight $f(t)\sin(2t/5)$.
Truncating the interval at the first positive zero of the comparison
sine increases this average. On the shorter interval, removing the
increasing factor $f(t)/\sin(\omega t)$ from the weight can only
increase the average further, leaving the weight
$\sin(\omega t)\sin(2t/5)$. Thus
\[
 0<\frac{f_4}{f_2}
 \le \frac{\int_0^{\pi/\omega}\sin(\omega t)\sin(4t/5)\,\dd t}
          {\int_0^{\pi/\omega}\sin(\omega t)\sin(2t/5)\,\dd t}
 =2\sin(\pi/50)\frac{481}{49}<\frac54 .
\]

\paragraph{Negativity on the line.}
The constrained vector is $\tau e_2-e_4$, where
\[
 \tau=\frac{1-z}{.52-z}\frac{f_4}{f_2},
 \qquad 0<\tau<T=\frac{1.25(1-z)}{.52-z}.
\]
By \eqref{small:entries} and the first lower bound on $\delta$,
\begin{align*}
 \C_{22}&=s-\frac{32}{45\pi}-\frac{\delta}{.48+z}
        <c:=\frac{.64}{.48+z}-.726,\\
 \C_{44}&=s+\frac{128}{195\pi}-\frac{\delta}{z}
        <-.29-.085/z,\qquad
 V_{24}=\frac{320}{231\pi}>.44 .
\end{align*}
For the first entry use
$(s-1)(.09-(.305-.5z)/s)\le .52(.09-.125/1.52)<.005$.
For the second use $-.39s+(.305-.5z)/s\le-.085-.5z$.
The resulting upper bound for the form is
$c\tau^2-.88\tau-.29-.085/z$. Since $c>0$, convexity reduces the
test to the endpoints $0$ and $T$. The value at zero is negative.
At $T$, we use $cT<1.5-3z$, which, after clearing denominators,
is equivalent to
\[
 .01+z(.5831-2.5275z+3z^2)>0.
\]
The quadratic in parentheses has negative discriminant.
The upper bound at $T$ is therefore less than
$(.62-3z)T-.29-.085/z$, which is negative if $z\ge .62/3$.
Otherwise, $T<3.2$ and the expression is at most
$1.694-9.6z-.085/z<0$ by the arithmetic--geometric mean inequality.
This proves strict negativity on the constrained line.

\subsection{Fourier coefficients for seven and nine jets}\label{seven:nine}
\paragraph{A trial on the boundary cells.}
We first sharpen the lower bound on $\delta$ for the seven-jet
test. At every stationary neutral mode on the positive wall branch
with $2/3<q<1$, we have
\begin{equation}\label{outerseven}
 \delta\ge [.93+1.47(s-1)](q^2-4/9).
\end{equation}
Cutting at the velocity minima gives two boundary cells of length
$L=3\pi/2$ and $p-1$ full cells of length $2\pi$. On a boundary
cell, measure $x$ from the minimum, so that $V=-\cos x$, and take
$\psi(x)=\sin(2x/3)$. Put $Y=\cos x$ and use angle brackets for
the average with weight $\psi^2$. The Rayleigh quotient of this
trial function is
\[
 4/9-q^2+(\delta/s)\mathcal I(1/s),\qquad
 \mathcal I(t)=\langle(1-tY)^{-1}\rangle .
\]
We claim that $\mathcal I(t)\le .575+.48t$ for $5/8\le t\le1$.
The integral is finite even at $t=1$ because $\psi$ vanishes
linearly at zero. By convexity, it suffices to check the two
endpoints. The product-to-sum identities give
\[
 \langle Y\rangle=-16/(7L)<-.485,\qquad
 \langle Y^2\rangle=1/2,\qquad
 \langle Y^3\rangle=\tfrac34\langle Y\rangle-4/(195L)<-.368 .
\]
At $t=5/8$ expand through $1+tY$ and use
$(1-tY)^{-1}\le(1+tY)/(1-t^2)$ in the remainder. Then
\[
 \mathcal I(t)\le1-.485t+t^2(.5-.368t)/(1-t^2)<.875 .
\]
At $t=1$ put $x=3u$, $c=\cos u$ and
$\mathcal H=\int_0^{\pi/2}(1+2\cos u)^{-1}\,\dd u$.
The identity $1-\cos(3u)=(1-c)(1+2c)^2$ gives
\[
 \mathcal I(1)=\frac4\pi\int_0^{\pi/2}
 \left(c-\frac{c}{(1+2c)^2}\right)\dd u
 =\frac4\pi\left(1-\frac{2\mathcal H-1}{3}\right)<1.055 .
\]
The second equality follows by differentiating $\sin u/(1+2\cos u)$.
For the inequality the half-angle substitution gives
\[
 \mathcal H=\frac2{\sqrt3}\operatorname{arctanh}(1/\sqrt3)
 >\frac23(1+1/9+1/45+1/189).
\]

Since $s<1.52$, the claim yields
\[
 \frac{s}{\mathcal I(1/s)}\ge
 \frac{s^2}{.575s+.48}>.93+1.47(s-1)
\]
since the quadratic obtained by clearing denominators has negative
discriminant. If \eqref{outerseven} failed, each boundary cell
would yield a trial function of negative energy. On each full cell,
take $1+V$. Its energy per unit length is at most
$1/2-3q^2/2+\delta$, since $(1+V)^2/(s+V)\le1+V$.
This upper bound would also be negative, since $.93+1.47(s-1)<1.70$
and $1.70(q^2-4/9)<3q^2/2-1/2$ for $q<1$. The resulting $p+1$
trial functions with disjoint supports and negative energy would
contradict $\lambda_p=0$.

\paragraph{From nodal values to Fourier coefficients.}
For $n=7,9$, the physical mode changes sign on $I$. To estimate its
Fourier coefficients, we separate the nodal values from the shape
of the solution on each lobe. Write $T=vI+uS$ for the interface
block and normalize $f(\pi)=1$. The vector $a$ of values at the
odd nodes satisfies $TT^Ta=h^2a$, where $h$ is the smallest
singular value of $T$. Its entries alternate in sign. Indeed,
conjugating the irreducible tridiagonal Gram matrix by alternating
signs makes the off-diagonal entries negative, so the lowest
eigenvector of the conjugated matrix has strictly positive or
strictly negative entries. Reflection determines the values at
the even nodes. Writing $B_{\rm node}=f(2\pi)$, we find that the
nodal values on the full channel are
\[
 \begin{array}{c|l}
 n& (f(0),f(\pi),\ldots,f(n\pi))\\ \hline
 7 &(0,1,B_{\rm node},-C,-C,B_{\rm node},1,0)\\
 9 &(0,1,B_{\rm node},-C,-D,D,C,-B_{\rm node},-1,0).
 \end{array}
\]
Here $B_{\rm node},C$ and, for $n=9$, $D$ are positive.
The first two matching equations give $h=vB_{\rm node}$ and
$C=r(1-B_{\rm node}^2)$. The next equations give
\begin{equation}\label{nodes}
 \begin{aligned}
 n=7:\quad &B_{\rm node}=r(1-B_{\rm node})C<r^2,\\
 n=9:\quad &B_{\rm node}=\frac{rD}{1+rC}<r^3,\qquad
             D=\frac{rC}{1+rB_{\rm node}}<r^2.
 \end{aligned}
\end{equation}

For a selected index $k<n$, let $\nu_k=k/n$, $\theta_k=\pi\nu_k$ and
\[
 c_k+\mathrm i s_k=\sum_{\ell=0}^{p-1}a_\ell
       \exp(\mathrm i(2\ell+1)\theta_k),\qquad
 z_*=\frac{u^2+v^2-h^2}{uv}=r^{-1}+C.
\]
The Gram equations take the form
$a_{\ell-1}+a_{\ell+1}=-z_*a_\ell$ for $0\le\ell<p$, with
$a_{-1}=-1/r$ and $a_p=0$. The auxiliary value on the left
accounts for the first diagonal entry being $v^2$ in place of
$u^2+v^2$. Multiply each equation by
$\exp(\mathrm i(2\ell+1)\theta_k)$ and sum. For both parities,
the last term is $a_{p-1}e^{\mathrm i n\theta_k}=-B_{\rm node}$.
Setting $L_k=z_*+2\cos(2\theta_k)$ gives
\[
 L_k(c_k+\mathrm i s_k)
    =r^{-1}e^{\mathrm i\theta_k}+e^{-\mathrm i\theta_k}-B_{\rm node}.
\]
We will check $z_*>2$ in each application. Then $L_k>0$ and
\begin{equation}\label{cs}
 s_k=\frac{(r^{-1}-1)\sin\theta_k}{L_k},\qquad
 c_k=\frac{(r^{-1}+1)(\cos\theta_k-\beta_*)}{L_k},
 \qquad \beta_*=\frac{B_{\rm node}}{r^{-1}+1}.
\end{equation}

Let $Y_\pm$ denote the solutions on the positive and negative lobes,
respectively, with the coordinate measured from a node and
$Y_\pm(0)=1$, $Y_\pm(\pi)=0$. Their derivatives at $\pi$ are
$-u,-v$, respectively. Set
\[
 U=Y_++Y_-,\qquad H=\frac{Y_+-Y_-}{U},\qquad \xi=\frac{1-r}{1+r}.
\]
The Wronskian $Y_-'Y_+-Y_-Y_+'$ increases to zero because its
derivative is $(M_--M_+)Y_-Y_+>0$ in the interior.
Thus $Y_-/Y_+$ decreases from $1$ to the limiting derivative
ratio $v/u=r$. In particular $H$ increases from zero to
$H(\pi)=\xi$, where we use the continuous extension.

For a bounded function $J$ on the lobe define
\[
 A_k=\int_0^\pi U(t)\cos(\nu_k t)\,\dd t,\qquad
 F_k(J)=s_k A_k-c_k\int_0^\pi U(t)J(t)\sin(\nu_k t)\,\dd t .
\]
Then the physical coefficients satisfy
\begin{equation}\label{fourier}
 f_k=\sqrt{\frac4{n\pi}}\,F_k(H).
\end{equation}
Indeed an odd node at $(2\ell+1)\pi$ contributes $a_\ell Y_+(t)$
to its left and $a_\ell Y_-(t)$ to its right. With
$\vartheta=(2\ell+1)\theta_k$, its contribution to the full
unnormalized sine integral is
\[
 a_\ell\int_0^\pi
 \big[Y_+(t)\sin(\vartheta-\nu_k t)+Y_-(t)\sin(\vartheta+\nu_k t)\big]\,\dd t .
\]
Summing over the odd nodes and using the sine addition formulas
gives $F_k(H)$. Since $f$ and $e_k$ have the same reflection
parity, the even nodes contribute the same amount. The half-channel
integral is half the full integral, which proves \eqref{fourier}.

\paragraph{Comparing the lobe integrals.}
To prove that each $A_k$ is positive, note that $U(t)/\sin t$
decreases by Wronskian comparison with $\sin t$ at $\pi$, since
$q^2-M_\pm<1$. This quotient and $\cos(\nu_k t)$ are both
decreasing. We therefore apply the weighted integral comparison
with weight $\sin t$ and use the identity
\[
 \int_0^\pi\sin t\cos(\nu t)\,\dd t
 =\frac{1+\cos(\pi\nu)}{1-\nu^2}>0\qquad(0<\nu<1).
\]
The notation $F_k(\xi)$ means evaluation at the constant function
$\xi$. By \eqref{cs} and the sine subtraction formula,
\begin{align*}
 F_k(\xi)&=\frac{r^{-1}-1}{L_k}(I_k+\beta_*J_k),\\
 I_k&=\int_0^\pi U(t)\sin(\nu_k(\pi-t))\,\dd t,\qquad
 J_k=\int_0^\pi U(t)\sin(\nu_k t)\,\dd t.
\end{align*}
Here $0<J_k\le I_k$. To see this, pair $t$ with $\pi-t$.
For $t<\pi/2$ we have $U(t)\ge U(\pi-t)$ by the monotonicity of
$U/\sin t$, and $\sin(\nu_k(\pi-t))\ge\sin(\nu_k t)$.
Thus both endpoint values $F_k(0)$ and $F_k(\xi)$ are positive.
Since $0\le H\le\xi$, the sign of $c_k$ gives the ordering
\[
 \begin{array}{ll}
 F_k(0)\ge F_k(H)\ge F_k(\xi)&(c_k>0),\\
 F_k(0)\le F_k(H)\le F_k(\xi)&(c_k<0).
 \end{array}
\]

For $i<k<n$, suppose that $q^2-P\le\omega^2$ throughout the
channel, where $0<\omega<1$. Wronskian comparison at zero shows
that $U(\pi-t)/\sin(\omega t)$ increases, while
$\sin(\nu_k t)/\sin(\nu_i t)$ decreases by the monotonicity of
$x\cot x$ on $(0,\pi)$. Comparing these quotients
with weight $\sin(\omega t)\sin(\nu_i t)$ and using the limit
of the sine ratio at zero gives, respectively,
\begin{equation}\label{small:compare}
 \frac{I_k}{I_i}\le\frac{K_\omega(\nu_k)}{K_\omega(\nu_i)},
 \qquad \frac{J_k}{J_i}\le\frac{k}{i},\qquad
 K_\omega(x)=\frac{\sin((\omega-x)\pi)}{2(\omega-x)}
            -\frac{\sin((\omega+x)\pi)}{2(\omega+x)}.
\end{equation}
Here $K_\omega(x)=\int_0^\pi\sin(\omega t)\sin(xt)\,\dd t$,
with the continuous value at $x=\omega$.
In particular, if $I_k/I_i<R\le k/i$, the two estimates imply
\begin{equation}\label{small:mix}
 \frac{I_k+\beta_*J_k}{I_i+\beta_*J_i}
 < R+(k/i-R)\beta_*,
\end{equation}
since $J_i\le I_i$. For each case below, we obtain the numerical
bounds on $K_\omega$ by reducing the arguments to $[0,\pi/2]$
and truncating the alternating sine series at degree eleven.
The error for each sine is at most $(\pi/2)^{13}/13!$.

\subsection{The one-dimensional tests for seven and nine jets}\label{low:nine}
\paragraph{The seven-jet case.}
For $p=3$ and $5/7<q\le6/7$, we use the modes $e_3,e_5$. We first prove
\begin{equation}\label{ratseven}
                        0<f_5/f_3<5/4 .
\end{equation}
By \eqref{outerseven}, $\delta>.06$. Repeating the endpoint
estimates in \eqref{trans} at $s=1.06,1.52$ gives $(1-r)/r>1/2$
and hence $r<2/3$. By \eqref{nodes},
\[
 z_*>r^{-1}+r-r^5>2,\qquad
 \beta_*<r^3/(1+r)<.178<\cos(3\pi/7).
\]
Thus $c_3>0>c_5$ by \eqref{cs}. Moreover, \eqref{outerseven} gives
$q^2-P\le q^2-.465(q^2-4/9)<.78^2$. Applying \eqref{small:compare}
with $\omega=.78$ yields $I_5/I_3<5/4$, since
$K_\omega(\nu_5)<1.895$ and $K_\omega(\nu_3)>1.522$.
The bounds $L_5-L_3>1$ and $L_5<r^{-1}+r<2/r$ imply
$L_3/L_5<1-r/2$. Hence \eqref{fourier} and \eqref{small:mix} give
\[
 0<\frac{f_5}{f_3}\le\frac{F_5(\xi)}{F_3(\xi)}
 =\frac{L_3}{L_5}\frac{I_5+\beta_*J_5}{I_3+\beta_*J_3}
 <(1-r/2)(5/4+5\beta_*/12)<5/4 ,
\]
proving \eqref{ratseven}.

\paragraph{Negativity on the line.}
Let $z=q^2-25/49\in(0,11/49]$ and put
\[
 a=16/49+z,\quad d=33/49-z,\quad l=5(1-z)/4,\quad
 w=q^2-4/9=z+29/441 .
\]
Our constrained vector is $\tau e_3-e_5$ with
$\tau=(1-z)f_5/(df_3)\in(0,l/d)$.
Formula \eqref{small:entries} gives
$V_{33}<-.251$, $V_{55}<.179$ and $V_{35}>.396$.
By \eqref{outerseven}, the quadratic form on this vector is
bounded above by
\[
 (s-.251-\rho w/a)\tau^2-.792\tau+s+.179-\rho w/z,
 \qquad \rho=.93+1.47(s-1).
\]
The bound is affine in $s$, so we test
$(s,\rho)=(1,.93),(1.52,1.69)$. Rounding $\rho$ down at the
second endpoint enlarges the upper bound. Both quadratics are
convex in $\tau$ and have negative constant terms by $z\le11/49$.
At $\tau=l/d$, multiplying the negative of each quadratic by
$azd^2$ gives
\[
 \mathcal P=(\rho w-(s-.251)a)l^2z+.792 ldaz+(\rho w-(s+.179)z)d^2a .
\]
The respective lower bounds are
\begin{align*}
 \mathcal P&>.009-.105z+z^2(.915-1.871z+1.023z^2)
       >.009-.105z+.54z^2>0,\\
 \mathcal P&>.0164-.256z+z^2(1.617-3.003z+1.638z^2)
       >.0164-.256z+1.02z^2>0.
\end{align*}
These estimates follow by expanding, using $0<z<.225$ and observing
that the last two quadratics have negative discriminants. Hence
the form is strictly negative on the constrained line.

\paragraph{The lower nine-jet interval.}
Let $p=j=4$, $2/3<q\le7/9$, and assume $q^2-\delta/s\le .41$.
Set $w=q^2-4/9\in(0,13/81]$, so $t=\delta/s\ge w+.034$.
We use $e_4,e_6$. As $\delta>\max\{.034,s-1\}$, the endpoint
checks in \eqref{trans} at $s=1.034,1.52$ give $(1-r)/r>.48$ and
$r<.68$. Hence \eqref{nodes} implies
\[
 z_*>r^{-1}+r-r^7>2,\qquad
 \beta_*<r^4/(1+r)<.128<\cos(4\pi/9).
\]
Thus $c_4>0>c_6$. The bound $q^2-P<.78^2$ follows directly
from $q\le7/9$. Taking $\omega=.78$ gives $K_\omega(4/9)>1.560$
and $K_\omega(6/9)<1.879$, so $I_6/I_4<5/4$.
Since $L_6-L_4>.8$ and $L_6<r^{-1}+r<2/r$, we obtain
\[
 0<\frac{f_6}{f_4}
 \le\frac{L_4}{L_6}\frac{I_6+\beta_* J_6}{I_4+\beta_* J_4}
 <(1-.4r)(5/4+\beta_*/4)<5/4
\]
by \eqref{small:mix}.

\paragraph{Negativity on the line.}
Write $a=20/81$. The constrained vector $\tau e_4-e_6$ has
$0<\tau=(1-w)f_6/((1-a-w)f_4)<1.8$.
Since $s=b/(1-t)<1/(1-t)$, the diagonal entries of the compression
satisfy
\[
 \C_{44}<\frac{a-.034}{(a+w)(.966-w)}-.266,\qquad
 \C_{66}<.162-.034/w.
\]
Indeed, the free part of $\C_{44}$ is $s(1-t/(a+w))$.
When positive, it is bounded above by
$(1-t/(a+w))/(1-t)$, which decreases with $t$. Evaluating
this decreasing function at the lower endpoint gives the positive
bound used above, which also holds when the free part is nonpositive.
We use $s>1$ to bound the negative free part of $\C_{66}$.
Formula \eqref{small:entries} gives $V_{44}<-.266$,
$V_{66}<.162$ and $V_{46}>.375$.
The resulting quadratic upper bound for
$\C_{44}\tau^2-2V_{46}\tau+\C_{66}$ is convex and negative at zero.
At $1.8$, multiplying its negative by $w(a+w)(.966-w)$ gives
\[
 (2.04984w+.034)(a+w)(.966-w)-3.24(a-.034)w
 >.0081-.177w+1.10w^2>0
\]
by expansion using $w<.161$ and the negative discriminant.
This proves strict negativity on the constrained line.

\subsection{The two-dimensional test for the upper nine-jet interval}\label{wall:three}
Here $p=4$, $8/9<q<1$ and $m=2$. We seek a plane in the span
of $e_4,e_6,e_8$. The trial estimate in \eqref{hightrials} for
$\delta_0$ required only $A\le .21$ and $s\le1.7$.
It therefore applies here and gives
\begin{equation}\label{b}
 b<.33+1.43A+(.19+A)(s-1).
\end{equation}
In particular
\begin{equation}\label{delta}
 \delta>.36+.60(s-1),\qquad q^2-P\le q^2-\frac{\delta}{2s}
 <.665-.285A<(5/6)^2 .
\end{equation}
In the transmission comparison, use $K_+(t,t)\ge t(\pi-t)/\pi$
and $s^2-\sin^2t\le s^2$. Then
\[
 1/r-1\ge8\delta/(\pi s^2)>
 \frac8\pi\frac{.60s-.24}{s^2}\ge\frac8\pi\frac{.78}{1.7^2}>\frac23 .
\]
Thus $r<.6$. By \eqref{nodes},
\[
 z_*>r^{-1}+r-r^7>2.2,\qquad
 0<\beta_*<r^4/(1+r)<.081<\cos(4\pi/9).
\]
The lower bound for $z_*$ follows by monotonicity on $(0,.6)$.
In particular \eqref{cs} gives $s_k>0$ for $k=4,6,8$ and
$c_4>0>c_6,c_8$.

\begin{lemma}\label{ratios}
With $f(\pi)=1$, one has $f_4,f_6,f_8>0$ and
\begin{equation}\label{ratio}
 1/8<f_6/f_4<4/3,\qquad 0<f_8/f_6<1 .
\end{equation}
\end{lemma}
\begin{proof}
The signs in \eqref{cs} and the bounds on $F_k(H)$ give
\[
 F_4(0)\ge F_4(H)\ge F_4(\xi)>0,\qquad
 0<F_k(0)\le F_k(H)\le F_k(\xi)\quad(k=6,8).
\]
For the lower bound, $\cos(\nu_4t)=\cos(4t/9)>0$ on $(0,\pi)$,
since $4\pi/9<\pi/2$. The ratio $\cos(\nu_6t)/\cos(\nu_4t)$
decreases there, as follows by differentiation.
Comparing with the positive weight $\sin t\cos(\nu_4t)$ gives
\[
 \frac{A_6}{A_4}\ge
 \frac{(1+\cos\theta_6)/(1-\nu_6^2)}
 {(1+\cos\theta_4)/(1-\nu_4^2)}>.61,\qquad
 \frac{f_6}{f_4}\ge\frac{s_6 A_6}{s_4 A_4}>
 .87\,\frac{z_*-1.88}{z_*-1}\cdot .61>\frac18 .
\]

For the upper bounds take $\omega=5/6$ as permitted by \eqref{delta}.
The three enclosures are
\[
 \begin{array}{c|ccc}
 k&4&6&8\\ \hline
 K_\omega(\nu_k)&(1.507,1.509)&(1.833,1.834)&(1.785,1.786).
 \end{array}
\]
Thus \eqref{small:compare} gives $I_6/I_4<5/4$ and $I_8/I_6<1$.
Since $L_4<L_6$, \eqref{small:mix} gives
\[
 \frac{f_6}{f_4}\le\frac{F_6(\xi)}{F_4(\xi)}
 <\frac54+\frac14\beta_*<\frac43 .
\]
For $8$ versus $6$, first note that $F_8(0)<F_6(0)$ since
$s_8<s_6$ and $A_8<A_6$. Moreover
\[
 \frac{F_8(\xi)}{F_6(\xi)}
 \le\frac{z_*-1}{z_*+2\cos(16\pi/9)}(1+\beta_*/3)<1 ,
\]
since $z_*=r^{-1}+C$ with $C<r<1$ gives
$(z_*-1)\beta_*<r^{-1}r^4/(1+r)<1$.

To compare $F_8(H)$ and $F_6(H)$, the two endpoint inequalities
alone do not suffice because $H$ varies with $t$. The coefficient
of $UH$ in their difference is
\[
 |c_8|\sin(\nu_8t)-|c_6|\sin(\nu_6t).
\]
Since the ratio of the two sines decreases, the coefficient changes
sign at most once, from positive to negative. If it crosses at $t_0$,
replacing $H(t)$ by $H(t_0)$ increases the integral on both sides of
$t_0$ by monotonicity of $H$. If it has constant sign, use $\xi$
for a positive sign and $0$ for a negative sign. In either case
the difference is bounded above by $F_8(c)-F_6(c)$ for a constant
$c\in[0,\xi]$. This affine function is negative at both endpoints.
\end{proof}

\paragraph{Negativity on the plane.}
For $i=4,6,8$, combine \eqref{small:entries} and \eqref{b} with
$.19<i^2/81$ to obtain
\[
 \C_{ii}<
 1+V_{ii}-\frac{.67-1.43A}{1-A-i^2/81}.
\]
The right side increases with $A$ for $i=4,6$ and decreases for
$i=8$, since its derivative has the sign of $1.43(1-i^2/81)-.67$.
Evaluating at $17/81,17/81,0$, respectively, gives the form bound
\begin{equation}\label{majorant}
 \C\big|_{\{4,6,8\}}\ \preceq\
 M=\begin{pmatrix}
 .12&V_{46}&V_{48}\\
 V_{46}&.10&V_{68}\\
 V_{48}&V_{68}&-2
 \end{pmatrix}.
\end{equation}
On the left, we compress the form to the three modes in increasing
order. The off-diagonal entries satisfy
\[
 .375<V_{46}<.376,\qquad .179<V_{48}<.180,\qquad .124<V_{68}<.125.
\]

By Lemma~\ref{ratios}, the constrained plane in $g^\perp$ consists of the vectors
\[
 (-a(y+kz),y,z),\quad (y,z)\in\mathbb R^2,\qquad
 a=\frac{d_6 f_6}{d_4 f_4},\quad k=\frac{d_8 f_8}{d_6 f_6}.
\]
Since $53/33<d_6/d_4<9/4$ and $d_8/d_6<16/9$, we get
\[
 .2<a<3,\qquad 0<k<1.8.
\]
For fixed $(y,z)$, the quadratic form of $M$ on this vector is
convex separately in $a,k$. Indeed, the first coordinate is affine
in each variable and $M_{11}>0$. The maximum on the closed
rectangle is therefore attained at a corner.

In the coordinates $(y,z)$, the form of $-M$ has matrix
$\left(\begin{smallmatrix}X&Z\\Z&Y\end{smallmatrix}\right)$, where
\begin{align*}
 X&=2V_{46}a-.12a^2-.10,\qquad Y=2+2V_{48}ak-.12a^2k^2,\\
 Z&=V_{48}a+V_{46}ak-V_{68}-.12a^2k .
\end{align*}
Substitution of the bounds for the off-diagonal entries gives
\[
\begin{array}{c|rrrr}
 (a,k)&(.2,0)&(.2,1.8)&(3,0)&(3,1.8)\\ \hline
 X\text{ exceeds}&.045&.045&1.07&1.07\\
 XY-Z^2\text{ exceeds}&.08&.09&1.96&.21
\end{array}
\]
For example, at $(3,1.8)$ we have $Y>.434$ and $|Z|<.5024$.
Since $X+Y<4$ at each corner, the smaller eigenvalue there
exceeds $.08/4=.02$. By the separate convexity established above,
the same lower bound holds for the form of $-M$ relative to
$y^2+z^2$ throughout the rectangle.
Finally, $1+a^2(1+k^2)<40$, so
$\|(-a(y+kz),y,z)\|^2\le40(y^2+z^2)$.
Together with \eqref{majorant}, this yields
\[
 \ip{\C h}{h}\le-\|h\|^2/2000
\]
on the constrained plane.

In each of the four cases, we have constructed a subspace of
$g^\perp$ of dimension $m$ on which the form of $\C/\delta$
is strictly negative. Lemma~\ref{lem:constrained} therefore gives
$\lambda_{p,ss}>0$, and \eqref{curv:id} yields $\zeta<1$.
This completes the pointwise estimate for the positive wall branch.

\section{The ordinary branches and completion of the proof}\label{ord}

We first consider $n=2p+1$ with $p\ge2$. The ordinary lower
branches have labels $1\le j\le p-1$ for $\sigma=+1$ and
$1\le j\le p$ for $\sigma=-1$. The associated singular vectors admit
a trigonometric representation throughout $0<r<1$. The resulting
phase equations allow us to estimate the two first derivatives
in \eqref{loss} simultaneously. Since every such label satisfies
$j\le m_F$, Section~\ref{cell:high} rules out stationary contacts for $q\ge\sqrt3/2$.

We use three estimates to treat the remaining cases. For
$\delta\le1/20$, a variance bound controls the response near a
velocity minimum. For $q\le1/2$, in the positive orientation, we project
onto the subspace determined by stationarity. In the intermediate range
$1/2<q<\sqrt3/2$, $\delta\ge1/20$, we retain the value of the mode
at the center of the negative lobe as an independent variable.
This reduces the curvature estimate to the three inequalities in
\eqref{eq:mixedtargets}. We conclude by extending the argument
to even numbers of jets.

\subsection{The two phase derivatives}
Let $\phi=\phi_\sigma(r)$ be an ordinary singular value, $0<r<1$.
Write $d=1-r$, $T=\phi^2$, $D=2p+1$ and $X_\phi=(1-r^2)/T$.
We first show that each ordinary singular value lies in the open
band $d<\phi<1+r$. The triangle inequality for the two terms in
the matrix gives the upper bound, since equality would require
the shift to have a nonzero eigenvalue. To locate the roots in
the band, write $T=1+r^2-2r\cos z$ with $0<z<\pi$. The three-term
recurrence for the Gram determinant, with the modified last
diagonal entry, gives
\[
 r\sin((p+1)z)=\sin(pz)\quad(+),\qquad
 \sin((p+1)z)=r\sin(pz)\quad(-).
\]
In the positive orientation the largest $p-1$ singular values
correspond to angles $z>\pi/p$. Indeed, if
$\omega=\arg(1-r e^{-iz})\in(0,\pi/2)$, the equation
$pz-\omega=k\pi$ has a root in
$(k\pi/p,(k+1/2)\pi/p)$ for each $1\le k<p$.
The left-hand side is strictly increasing on each such interval.
Indeed, if $\omega_z=r(\cos z-r)/T>0$ at a point of such an interval,
then $\pi/p<z<\pi/2$. Hence
$\omega_z\le1/\sin z<1/\sin(\pi/p)\le p/2<p$.
Any remaining root in the open band must have $k=0$, and any
singular value outside the band must lie at or below its lower
edge. In either case the remaining singular value belongs to the
wall branch.

For the ordinary roots in the positive orientation, minimizing
$T$ over $r$ at fixed angle gives $\phi\ge1$ if $\cos z\le0$ and
$\phi\ge\sin z\ge\sin(\pi/p)$ otherwise. In the negative orientation
the strict reverse triangle inequality gives $\phi>d$, and
$\|(I+rS)^{-1}\|\le\sum_{i=0}^{p-1}r^i<p$. Thus $p\phi>1$
in both orientations.

\begin{lemma}[Derivatives of the finite phases]\label{lem:finitephase}
Let $\gamma=\phi'$, $\alpha_0=\phi-r\gamma$ and $\kap=\phi''$.
Set $m=p+(1-\sigma)/2$, $\gamma_B=(r-\cos z)/\phi$ and
$y=r/(m\phi)$. Then
\[
 \gamma=\frac{\gamma_B+\sigma y}{1+\sigma y\gamma_B},
 \qquad
 1-\alpha_0^2-r^2(1-\gamma^2)=2r\phi(\gamma-\gamma_B).
\]
The positive factors
\begin{equation}\label{eq:phase}
 c_N=\frac{\phi\kap}{1-\gamma^2},\qquad
 c_P=\frac{\phi r^2\kap}{1-\alpha_0^2}
\end{equation}
satisfy
\begin{align*}
 c_N&=\frac{2D}{D-\sigma X_\phi}-
 \begin{cases}
 p(p-1)/(p^2-r^2/T)&(+),\\
 (p+1)(p+2)/((p+1)^2-r^2/T)&(-),
 \end{cases}\\
 c_P&=\frac{2D}{D-\sigma X_\phi}-
 \begin{cases}
 (p+1)(p+2)/((p+1)^2-1/T)&(+),\\
 p(p-1)/(p^2-1/T)&(-).
 \end{cases}
\end{align*}
For plus, $c_P<c_N<2$. For minus, $c_N<c_P\le 1+1/p$ and $c_N<1$.
\end{lemma}

\begin{proof}
Both recurrences give $mz-\sigma\omega\in\pi\mathbb Z$.
Put $g=r-\cos z$ and
$D_0=mT+\sigma rg=[DT-\sigma(1-r^2)]/2$.
Since $|\gamma_B|<1$ and $0<y<1$, we have
$D_0=mT(1+\sigma y\gamma_B)>0$. Using $\omega_r=\sin z/T$ and
$\omega_z=-rg/T$ gives
\[
 z'=\frac{\sigma\sin z}{D_0},\qquad
 T'=2g+2r\sin z\,z',\qquad
 \gamma=\frac{\phi(mg+\sigma r)}{D_0}.
\]
This proves the first formula for $\gamma$. Equivalently,
with $Z=2D_0$,
\[
 \gamma=\frac{\phi}{rZ}
 \begin{cases}
 p(T-1)+(p+2)r^2 &(+),\\
 (p+1)(T-1)+(p-1)r^2 &(-).
 \end{cases}
\]
The second identity follows by expanding $\alpha_0^2$.
Since $\gamma-\gamma_B=\sigma y(1-\gamma_B^2)/(1+\sigma y\gamma_B)$
and $\kap>0$ by Section~\ref{sec:phase}, this also orders $c_N,c_P$.

To compute the curvature, differentiate
$\operatorname{arctanh}\gamma=\operatorname{arctanh}\gamma_B+
\sigma\operatorname{arctanh}y$.
Using $T-g^2=\sin^2 z$ and $y'=\alpha_0/(mT)$ yields
\[
 \frac{\gamma_B'}{1-\gamma_B^2}
 =\frac1\phi\left(1+\frac{(T-rg)z'}{\sin z}\right)
 =\frac{(m+\sigma)\phi}{D_0},\qquad
 \frac{\gamma'}{1-\gamma^2}
 =\frac{(m+\sigma)\phi}{D_0}+\frac{\sigma m\alpha_0}{m^2T-r^2}.
\]
Multiplying by $\phi$ and substituting $\alpha_0=\phi-r\gamma$
gives $c_N=DT/D_0-m(m-\sigma)T/(m^2T-r^2)$.

The reciprocal identity $\phi_\sigma(r)=r\phi_{-\sigma}(1/r)$
interchanges the slopes and gives
$\phi_\sigma''(r)=r^{-3}\phi_{-\sigma}''(1/r)$.
Thus $c_P$ is $c_N$ at the reciprocal root. Although $1/r>1$,
the same differentiation applies locally to this simple band root.
Its angle is unchanged and its new ratio is $1/(m'\phi)<1$
for $m'=p+(1+\sigma)/2\ge p$. The argument of $1-r^{-1}e^{-iz}$
is smooth there and the transformed $D_0$ is positive.
Substitution gives the displayed expression for $c_P$.

All denominators are positive by $p\phi>1$ and $D_0>0$.
For minus the common first term is below two, the subtraction in
$c_N$ exceeds one and that in $c_P$ is at least $1-1/p$.
For plus, maximizing $X_\phi$ over $r$ at fixed $z$ gives
$X_\phi\le1$ if $\cos z\le0$ and $X_\phi\le1/\sin z$ otherwise.
Hence $X_\phi\le1/\sin(\pi/p)\le p/2$ and
\[
 c_N\le\frac{2}{1-X_\phi/(2p+1)}-(1-1/p)<2.
\]
Indeed $X_\phi/(2p+1)<1/4$ for $p\ge3$, while $X_\phi<1$ at $p=2$.
\end{proof}

\paragraph{Joint control of the two factors.}
\begin{lemma}[A joint bound for the phase factors]\label{lem:jointphase}
For either ordinary family and every $p\ge2$, $0<r<1$, set
\[
 R=\frac{d\kap}{2(1+\gamma)},\qquad
 S_*=\frac{dr^2\kap}{2(1+\alpha_0)},\qquad d=1-r .
\]
Then
\[
 R+S_*<
 \begin{cases}
  1.29-.11r&(\sigma=+1),\\
  1&(\sigma=-1).
 \end{cases}
\]
\end{lemma}
\begin{proof}
Put $w=d/\phi<1$ and $\alpha_B=\phi-r\gamma_B$.
By \eqref{eq:phase},
\[
 2(R+S_*)=w[c_N(1-\gamma)+c_P(1-\alpha_0)] .
\]
For minus, Lemma~\ref{lem:finitephase} gives $c_N<1$,
$c_P\le 1+1/p\le3/2$ and $\gamma<\gamma_B$. Since
$\alpha_0>\alpha_B=(1-r\cos z)/\phi\ge w$ and
$\alpha_0+\gamma=\phi+d\gamma>0$, we obtain
$R+S_*<w(1+(1-w)/4)<1$. For plus at $p=2$ use
$\phi=(1+\sqrt{1+4r^2})/2$ to get
$R+S_*\le d(1+r^2)/(1+4r^2)^{3/2}<1$.

For plus at $p\ge3$ use $c_P<c_N$ and $\gamma>\gamma_B$ to obtain
\[
 R+S_*< c_N\frac{w(2-\phi-d\gamma_B)}{2}
  =c_N\left(w-\frac{1-r^2}{4r}(1-w^2)\right).
\]
For the rest of this proof set $x=1/(pd)$, $D=1+9rx^2$, $E=D-rx$.
Since $z>\pi/p$ and $p\sin(\pi/(2p))\ge3/2$, one has
$\phi^2>d^2+9r/p^2$ and hence $w<D^{-1/2}$. Lemma~\ref{lem:finitephase} gives
\[
 c_N=\frac{2+1/p}{1+r(r-\cos z)/(p \phi^2)}
       -\frac{1-1/p}{1-r^2/(p^2 \phi^2)}
 \le 1+2dx+\frac{(2+dx)rx}{E}.
\]
Here $r(r-\cos z)/(p\phi^2)\ge-rx/D$ and $E>0$.
If $x\ge2/3$, then $r\ge1/2$, $D\ge3$, and
$rx/E\le x/(1-x+9x^2)\le 2/13$. Consequently
$R+S_*<(5/3+14/39)/\sqrt3<1.18$.

Suppose $0<x\le2/3$. Using $D^{-1/2}\le(1+D^{-1})/2$, it remains to show
\[
 (1.29-.11r)DE-
 \left(\frac{1+D}{2}-\frac94(1-r^2)x^2\right)
 \big((1+2dx)E+(2+dx)rx\big)>0.
\]
For an elementary verification, expand $1200$ times the left side as
$\sum_{i=0}^4\binom4i r^i(1-r)^{4-i}P_i(x)$. The coefficients
of $P_i$ in ascending powers of $x$ are
\[
\begin{array}{c|rrrrrr}
 i&a&b&c&h&e&g\\\hline
 0&348&-2400&2700&5400&0&0\\
 1&315&-2487&5916&-3375&5400&12150\\
 2&282&-2552&8086&-10872&24948&0\\
 3&249&-2595&9210&-16119&49221&-24300\\
 4&216&-2616&9288&-18144&66096&0
\end{array}
\]
For $i=0$ use the tangent $x^3\ge3x/16-1/32$ at $x=1/4$.
The resulting quadratic has positive leading coefficient and
negative discriminant. For each other row put
$k=e+\frac23\min(g,0)>0$. Since $x\le2/3$,
$hx^3+ex^4+gx^5\ge x^2(hx+kx^2)\ge-h^2x^2/(4k)$.
Thus $P_i\ge a+bx+(c-h^2/(4k))x^2>0$ by
$k(4ac-b^2)-ah^2>0$ in each row.
\end{proof}

\subsection[Small values of the speed difference]{The variance estimate for $\delta\le1/20$}\label{ord:small}
When the first moment is positive, the next lemma improves the
Cauchy--Schwarz bound for its square by a factor of $5/7$.
We verify the sign of this moment below using stationarity.
\begin{lemma}[Variance at the velocity minimum]\label{varlem}
Let $1<s<1+\delta$, $0<\delta\le1/20$,
$M=\delta/(s-\cos x)$, $0<x<\pi/2$. Suppose $K\ge0$ is integrable
and $K(x)/\cos x$ is nondecreasing. Then
\[
 \tfrac75\left(\int M(M-1)K\right)_+^2\le
 \int MK\int M(M-1)^2 K.
\]
\end{lemma}
\begin{proof}
Represent $K/\cos x$ by the integral of its superlevel indicators.
Each nonempty layer is a terminal interval by monotonicity.
The positive part of the integral over layers is bounded by the
integral of the positive parts. Applying the desired bound on
each layer and then Cauchy--Schwarz in the layer parameter reduces
the proof to $K=\cos x\,\mathbf1_{[x_0,\pi/2]}$.
Put $\epsilon=s-1$, $D=\epsilon/\delta$ and make the change
\[
 w=\sin^2\theta=\epsilon/(s-\cos x),\qquad
 h=1-\cos x=\epsilon\cot^2\theta,\quad A=\theta(x_0).
\]
Then $M-1=(w-D)/D$. Up to a positive factor the measure
$MK\,\dd x$ becomes $\rho\,\dd\theta$ on $(0,A)$, where
$\rho=(1-h)/\sqrt{1-h/2}$ for $h<1$ and $\rho=0$ otherwise.
Use brackets for uniform averages on $(0,A)$. Put $m=\langle w\rangle$.
By concavity of the sine and $\sin\theta\le\theta$,
$\sin^2 A/3\le m\le A^2/3$. Also $\langle w^2\rangle\ge1.5m^2$.
Indeed, for $t=2A$ and $v=\sin t/t$, the difference equals
$v(2+\cos t-3v)/8\ge0$, since
$[t(2+\cos t)-3\sin t]'=2(1-\cos t)-t\sin t\ge0$.

Set $\xi=\sqrt{D/m}$, $U=\langle \rho\rangle$.
Since $h\le\epsilon/\theta^2$ and $1-\rho\le\min(1,.75h+.25h^2)$, we have
\[
 1-U\le\frac{1}{A}\left(\sqrt\epsilon+
 \int_{\sqrt\epsilon}^{\infty}
 \left(\frac{.75\epsilon}{\theta^2}
 +\frac{.25\epsilon^2}{\theta^4}\right)\dd\theta\right)
 =\frac{11\sqrt\epsilon}{6A}<.24\xi .
\]
Also $(1-\rho)w\le hw\le\epsilon$, whence
$\langle \rho w^2\rangle/m^2\ge 1.5-.05\xi^2$.

We may assume $\langle\rho(w-D)\rangle>0$. This implies
$D<\sin^2 A\le 3m$, hence $\xi<\sqrt3$. In particular
$Y=U\xi^2<V=\langle\rho w\rangle/m\le1$. Thus
\begin{align*}
 \frac{U\langle \rho(w-D)^2\rangle-1.4\langle \rho(w-D)\rangle^2}{m^2}
 &=\frac{U\langle \rho w^2\rangle}{m^2}-V^2-.4(V-Y)^2\\
 &\ge1.5U-.05Y-1-.4(1-Y)^2 .
\end{align*}
The lower bound increases in $U$ at fixed $\xi$ because $Y<1$ and $\xi^2<3$.
Replace $U$ by $1-.24\xi$, so $Y$ becomes $y=(1-.24\xi)\xi^2$.
Since $y$ increases up to $\sqrt3$ and $y(1.2)>1$, we have $\xi<1.2$.
It remains to check
\[
 F(\xi)=.1-.36\xi+.75y-.4y^2>0 .
\]
For $\xi\le.65$ use $y\le .65^2$ and $y\ge.844\xi^2$ to obtain
$F(\xi)\ge.1-.36\xi+.49\xi^2>0$. For $.65\le \xi\le1.2$,
$F''=(.75-.8y)y''-.8(y')^2<0$, since $0<y''\le1.064$,
$y'>.99$ and $y>.35$. At $.65$ and $1.2$ the values exceed $.08257$ and $.01648$, respectively.
\end{proof}

\paragraph{Preliminary bounds on the frequency.}
Consider a neutral mode on an ordinary lower branch. We first prove
$q^2<1/4+\delta$ and $q^2-\delta/s<1/4$.
Since $E_++O_-=u(\phi-d)>0$, using
$\sqrt{1+\cos x}$ and $\sqrt{1-\cos x}$ as trial functions for the
two responses gives, with $c=\cos x$,
\[
 0<E_++O_-\le 2L(1/4-q^2)
   +2\delta\int_0^L\frac{s-c^2}{s^2-c^2}\,\dd x
 <2L(1/4-q^2+\delta).
\]
To prove the sharper bound, suppose that $k=q^2-\delta/s\ge1/4$.
Using $\sqrt{1-\cos x}$ as a trial function for both odd responses
gives, with $t=\delta/s$,
\[
  O_++O_-\le1+2t\int_0^L\frac{c^2(1-c)}{s^2-c^2}\,\dd x
       \le1+2t\int_0^L\frac{c^2}{s+c}\,\dd x .
\]
On the positive lobe the kinetic parameter is $k+tc/(s+c)$.
We compare the logarithm of the transmission with its value at
$1/4$ using Lemma~\ref{detlem}. The reference Green diagonal is
$\sin t'$ in the coordinate $t'$ measured from the endpoint.
Along the linear interpolation from $1/4$ to $k+tc/(s+c)$, the
kinetic parameter is nondecreasing and stays below one. The
Dirichlet operator therefore remains positive and decreases in
form order, so its Green diagonal is at least $\sin t'$. In
integrating the variation formula for $\log u$, we may thus use
this lower bound and discard the nonnegative increment $k-1/4$.
The comparison gives
\[
  2u\ge\exp\left(2t\int_0^L\frac{c^2}{s+c}\,\dd x\right).
\]
This contradicts $O_++O_-=u(1+r+\phi)>2u$.

\paragraph{Monotonicity of the kernel ratio.}
Let $M=M_-$, $e=e_-$ and $o=o_-$. We show that $K=e^2-o^2$
satisfies the hypotheses of Lemma~\ref{varlem}. This kernel equals
$4v$ times the diagonal of the physical Green function. Let $t$
denote distance from the left endpoint and let $Y$ solve the
negative-lobe equation with initial data $(0,1)$. Set
$\Delta=Y'/Y-\tfrac12\cot(t/2)$. Then
\[
 \Delta'=1/4-q^2+\delta/(s-\sin t)-\cot(t/2)\Delta-\Delta^2 .
\]
Near zero, $\Delta(t)=(1/4-q^2+\delta/s)t/3+O(t^2)$.
On $(0,L)$ the forcing term is positive and increasing, whereas
$\cot(t/2)$ decreases. Hence $\Delta$ remains nonnegative and
nondecreasing. Indeed, at a first zero of $\Delta'$ in this
interval, differentiation would give $\Delta''>0$.
On $[L-x,L+x]$ the forcing term is bounded below by its value at
$L-x$ and $\cot(t/2)$ continues to decrease. At the constant value
$\Delta(L-x)$ the right-hand side is therefore at least
$\Delta'(L-x)\ge0$. Comparison gives
\[
 \frac{\dd}{\dd x}\log\frac{Y(L+x)Y(L-x)}{\cos x}
 =\Delta(L+x)-\Delta(L-x)\ge0 .
\]
Since the Green diagonal is $Y(L+x)Y(L-x)/Y(\pi)$, this proves
the required monotonicity.

\paragraph{Positivity of the first moment.}
The derivatives of $E_+$ and $O_+$ are positive because
$\dot M_+=\delta M_+(1-M_+)>0$. Stationarity, $\dot F=0$, therefore gives
\[
 \int M(M-1)\,[w_-e^2+(1-w_-)o^2]\,\dd x>0 .
\]
Since $o/e$ increases, the ratios of $e^2$ and $e^2-o^2$ to the
bracketed weight both decrease. The function $M-1$ changes sign
exactly once, from positive to negative, since $s-1<3\delta/4$
by Section~\ref{sec:wall} and $M(L)=\delta/s<1$. Comparing each
ratio with its value at the sign change shows that replacing the
bracketed weight by either numerator preserves positivity. In
particular, $2\dot v=\delta\int M(M-1)K\,\dd x>0$.

For $\delta\le .05$, Lemma~\ref{varlem} and $K\le e^2$ give
\[
 4\dot v^2\le \frac57\left(\int MK\,\dd x\right)
                    \left(\int\frac{\dot M^2}{M}e^2\,\dd x\right).
\]
Using this inequality in the proof of Lemma~\ref{detlem} improves
the bound \eqref{single} on the negative lobe by a factor of
$5/7$. We obtain
\begin{equation}\label{newscore}
 \boxed{\quad
 \zeta\le \frac57 R(1+X)+S_* X,\qquad
 X=\frac{g_0-u}{u-v}=\frac{W_0-1}{1-r}.\quad}
\end{equation}
Here $R,S_*$ are those of Lemma~\ref{lem:jointphase}.
If $X<1$ then $X\le(5/7)(1+X)$ and
$\zeta\le (5/7)(R+S_*)(1+X)$.

\paragraph{The curvature bound for small $\delta$.}
Suppose $\delta\le .05$. Put $a=\sqrt{s^2-1}$ and $x_0=W_0-1$.
In the full-lobe coordinate $0<t<\pi$ measured from an endpoint,
Lemma~\ref{detlem} and $\log(1+\lambda)\le\lambda$ for $\lambda\ge0$
give
\[
 \log W_0\le\int_0^\pi K_{q^2}(t,t)\frac{\delta}{s+\sin t}\,\dd t,
 \qquad K_{q^2}(t,t)\le\frac{\sin t}{1-4\delta/3}.
\]
Here $K_{q^2}$ is the Dirichlet Green kernel of
$-\partial_t^2-q^2$. This operator dominates
$(1-4\delta/3)(-\partial_t^2-1/4)$ because $q^2<1/4+\delta$
and the reference operator has spectral gap $3/4$. Since
$\int_0^\pi\sin t/(1+\sin t)\,\dd t=\pi-2$, the preceding
bounds and \eqref{trans} yield
\begin{equation}\label{actualx}
 x_0\le\exp\left(\frac{(\pi-2)\delta}{1-4\delta/3}\right)-1,\quad
 X=\frac{x_0}{1-r}
 \le x_0\left(1+\frac{2a(s+a)}{\pi^2\delta}\right).
\end{equation}
To sharpen the bound on $a$, recall that $q^2-M<1/4$.
Wronskian comparison then shows that $e/\cos(x/2)$ increases.
Since $\int M(M-1)e^2>0$, the same sign-change argument as above
gives $\int M(M-1)(1+\cos x)>0$. Setting
$\vartheta_s=\pi-\arctan a$, we obtain
\[
 a^2<\delta\frac{\vartheta_s+a/s}{\vartheta_s-\pi a/(2(s+1))}.
\]
Indeed, $\int_0^L (s-\cos x)^{-1}\,\dd x=\vartheta_s/a$, and
its negative $s$-derivative gives the second moment. We start
with $a<.321$, which follows from $s<1+\delta$. Bounding $a/s$
from above by $a$ and $s+1$ from below by two, we obtain
$a<.248$ on the first iteration and $a<.243$ on the second.
In particular, $s<1.03$.

For $q>1/2$, \eqref{actualx} gives $x_0<1.265\delta$.
Since $q^2-M_+\ge1/4-.05$, the same spectral gap comparison
bounds the positive-lobe operator from above by
$(16/15)(-\partial_t^2-1/4)$. Its Green diagonal is therefore
at least $(15/16)\sin t$. For $q\le1/2$, we have
$K_{q^2}(t,t)\le\sin t$, so the exponent in \eqref{actualx}
reduces to $(\pi-2)\delta$ and $x_0<1.176\delta$. Applying
\eqref{transplus} in the first range and \eqref{trans} in the
second gives
\[
 X\le\min\{A_0/(1-r),B_0\},\qquad
 (A_0,B_0)=
 \begin{cases}
 (.06325,.130)&q>1/2,\\
 (.0588,.133)&q\le1/2 .
 \end{cases}
\]
For each row the function
$(1.29-.11r)(1+\min\{A_0/(1-r),B_0\})$ is convex up to
$r=1-A_0/B_0$ and decreasing thereafter. Evaluating it at zero
and at the junction gives upper bounds of $1.393877$ and
$1.392040$ for the first and second rows, respectively.
Lemma~\ref{lem:jointphase} and \eqref{newscore} therefore give
$\zeta<1.395/1.4<1$ in both orientations.

\subsection[Projection onto the stationary constraint]{Projection onto the stationary constraint for $q\le1/2$}\label{cell:low}
Let $c=\cos(\pi q)\ge0$, $d=1-r$ and $w=d/\phi<1$.
Both odd responses strictly exceed the free value $g_0(1+c)$.
Since $O_++O_-=u(1+r+\phi)$, this gives
\[
 W_0=g_0/u< (1+r+\phi)/2=1+(\phi-d)/2 .
\]
For $\sigma=-1$ the proof of Lemma~\ref{lem:jointphase} gives
$R+S_*<w(1+(1-w)/4)$. Thus by \eqref{det}
\[
 \zeta\le R+(R+S_*)\frac{W_0-1}{d}
 <\frac{1+w}{2}\left(1+\frac{1-w}{4}\right)<1 .
\]

For $\sigma=+1$, we use stationarity to sharpen the Cauchy--Schwarz
estimate. Write $g_+=u,g_-=v$, $a_+=\alpha_0,a_-=\gamma$ and
$h_i=O_i-g_i$, and set
\[
 L_i=\dot h_i-a_i\dot g_i,\quad
 V_i=\frac{h_i-cg_0+a_i(g_i-g_0)}{1-a_i^2},\quad
 A_i=h_i-cg_0-a_i(g_i-g_0).
\]
By \eqref{gram}, $\Bres$ dominates the positive diagonal form
\[
 \sum_{i=\pm}\left\{
 \frac{w_i\dot E_i^2}{E_i-E^0}
 +\frac{(1-w_i)\dot O_i^2}{O_i-O^0}\right\}.
\]
Regard $L_i$ and $\dot g_i$ as linear forms on the four response
derivatives. In the inner product dual to this diagonal form,
their squared norms are $A_i$ and $V_i$, respectively, and their
inner product is $g_i-g_0$. These identities follow by substituting
$L_i=w_i\dot E_i+(1-w_i)\dot O_i$ and
$\dot g_i=(\dot O_i-\dot E_i)/2$.

At the contact, \eqref{stat:raw} gives $L_++L_-=0$, and
$A_++A_-=g_0(\alpha_0+\gamma-2c)>0$.
The inner product of $\dot v-r\dot u$ with $L_++L_-$ is
$(v-g_0)-r(u-g_0)=-g_0d$. Subtracting the orthogonal projection
onto the span of $L_++L_-$ leaves the value of
$\dot v-r\dot u$ unchanged at the contact. Applying Cauchy--Schwarz
to the resulting linear form gives
\[
 \frac{(\dot v-r\dot u)^2}{\Bres}
 \le r^2V_++V_- -\frac{g_0 d^2}{\alpha_0+\gamma-2c}.
\]
We substitute this bound into \eqref{loss}, use $c_P<c_N$ in the
nonnegative term arising from $r^2V_+$, and recall that
$h_++h_-=u\phi$. This gives
\begin{align*}
 \zeta&\le\frac{c_N}{2\phi}\left[
  2\phi-W_0\left(\alpha_0+\gamma+2c+
             \frac{(1-\gamma^2)d^2}{\alpha_0+\gamma-2c}\right)\right]\\
 &\le \frac{c_N}{2\phi}\frac{\phi^2-d^2}{\phi+d\gamma}.
\end{align*}
The second step uses $W_0\ge1$, $c\ge0$ and
$\alpha_0+\gamma=\phi+d\gamma$. By Lemma~\ref{lem:finitephase},
\[
 \phi+d\gamma>\phi+d\gamma_B
  =\frac{(1+r)(\phi^2-d^2)}{2r\phi}.
\]
We conclude that $\zeta<rc_N/(1+r)<1$, since $c_N<2$.

\subsection{The response at the center of the negative lobe}\label{mixedsection}
It remains to treat stationary contacts on ordinary branches
with $1/2<q<\sqrt3/2$ and $\delta\ge.05$. To control the loss
$\zeta$ in \eqref{loss}, we derive three inequalities for the
transmission coefficients. Two involve only the full lobes.
For the third, we retain the value of the mode at the center of
the negative lobe as an independent variable.

Let $L=\pi/2$. On a free half-lobe the diagonal response is
$H=q\cot(qL)$ and the transmission is $J=q/\sin(qL)$. On the
negative half-lobe, write $G=o_-'(0)$ for the transmission, with
the coordinate measured from the center. Thus $G,H,J$ denote
scalars in Sections~\ref{mixedsection}--\ref{upperordinary}.
Since $J^2/(2H)=g_0$, we can compare the full-lobe and half-lobe
transmissions by setting
\[
 W_0=\frac{g_0}{u},\qquad
 \Lambda=\frac{G^2}{2uH}=W_0\left(\frac GJ\right)^2 .
\]
We aim to prove the three bounds
\begin{equation}\label{eq:mixedtargets}
 \boxed{\quad r\le.58,\qquad r(W_0-1)\le.60(1-r),\qquad
                 r\le\Lambda\le.765+.235r.\quad}
\end{equation}
The first bound separates the two transmission coefficients
enough to apply the phase estimates. The second controls the
relative change in the positive transmission through the ratio
\[
 \frac{r(W_0-1)}{1-r}=\frac{v}{u}\,\frac{g_0-u}{u-v}.
\]
This ratio multiplies the positive-lobe contribution to the loss.
The third bound is equivalent to $0\le\Lambda-r\le.765(1-r)$.
By retaining the center value on the negative lobe, we can
replace $W_0-r$ in \eqref{det} by a term controlled by
$\Lambda-r$. We first derive this sharper estimate and combine
it with the phase bounds. Sections~\ref{mid} and~\ref{upperordinary}
then establish the three inequalities on either side of $q=3/4$.

\paragraph{The two boundary values.}
In the following matrix formulas $d$ denotes the diagonal entry
at the center. We write $1-r$ for the difference previously
denoted by $d$. With the interface value first and the center
value second, the Dirichlet-to-Neumann matrices for the negative
half-lobe and its free counterpart are
\[
 M=\begin{pmatrix}a&-G\\-G&d\end{pmatrix},\qquad
 M_0=\begin{pmatrix}H&-J\\-J&H\end{pmatrix}.
\]
With the interface value fixed at one, the energy at center value
$\xi$ is $a-2G\xi+d\xi^2$. The odd problem imposes $\xi=0$.
In the even problem the energy is minimal at $\rho=G/d$. Hence
\[
 O_-=a,\qquad E_-=a-G^2/d,\qquad
 v=\frac{G^2}{2d},\qquad r=\Lambda\frac Hd .
\]
By \eqref{matrixgram}, $D=M-M_0>0$, so $Y=d-H=D_{22}>0$.
Thus $r<\Lambda$, which proves the lower bound in the third
inequality. With $w=(1+\gamma)/2$, we claim that
\begin{equation}\label{mixedestimate}
 \boxed{\quad
 \phi\zeta\le c_N\left(\Lambda-r-w\frac{(\Lambda-r)^2}{\Lambda}\right)
           +c_P\frac{1-\alpha_0}{2}(W_0-1).\quad}
\end{equation}

The center component of the differentiated response controls
both derivatives in $\dot v$.
By \eqref{matrixgram}, $\ddot M/2\succeq\dot M D^{-1}\dot M$.
With $\mathbf e_2=(0,1)^T$, Cauchy--Schwarz gives
\[
 z_2^2=\big((D^{1/2}\mathbf e_2)^TD^{-1/2}z\big)^2
 \le Y\,z^TD^{-1}z .
\]
For the even problem let $x=(1,\rho)^T$. Since $(Mx)_2=0$, we have
$\dot E_-=x^T\dot Mx$ and $\dot\rho=-(\dot Mx)_2/d$. Hence
\[
 \frac{\ddot E_-}{2}
   =x^T\frac{\ddot M}{2}x-\frac{(\dot Mx)_2^2}{d}.
\]
Applying the Cauchy--Schwarz bound with $z=\dot Mx$ shows that
the first term is at least $(\dot Mx)_2^2/Y$. This lower bound
exceeds the subtracted term whenever $(\dot Mx)_2\ne0$, since
$Y=d-H<d$. In the odd problem the center value is fixed, so we
take $z=\dot M(1,0)^T$. Together these estimates give
\[
 \frac{\ddot E_-}2\ge
 \left(\frac1Y-\frac1d\right)(\dot G-\rho\dot d)^2,\qquad
 \frac{\ddot O_-}2\ge\frac{\dot G^2}{Y}.
\]

Split the response in \eqref{loss} as
$\Bres=B_-+B_+$, with
$B_-=w\ddot E_-/2+(1-w)\ddot O_-/2$. Since
$2\dot v=\rho[(\dot G-\rho\dot d)+\dot G]$, weighted
Cauchy--Schwarz gives
\[
 4\dot v^2\le \rho^2 B_-
 \left(\frac{dY}{wH}+\frac{Y}{1-w}\right).
\]
Using $1-\gamma^2=4w(1-w)$ and $r=\Lambda H/d$ yields
\[
 \frac{(1-\gamma^2)\dot v^2}{2uB_-}
 \le \Lambda(1-H/d)(1-w+wH/d)
 =\Lambda-r-w\frac{(\Lambda-r)^2}{\Lambda}.
\]
On the positive lobe, \eqref{single} and
$B_+\ge(1+\alpha_0)\ddot E_+/4$ give
\[
 \frac{(1-\alpha_0^2)\dot u^2}{2uB_+}
 \le \frac{1-\alpha_0}{2}(W_0-1).
\]
A final application of Cauchy--Schwarz gives
\[
 \frac{(\dot v-r\dot u)^2}{\Bres}
 \le\frac{\dot v^2}{B_-}+\frac{r^2\dot u^2}{B_+}.
\]
Multiplying by $\phi\kap/(2u)$ and using \eqref{loss} and
the definitions of $c_N,c_P$ in \eqref{eq:phase}, we obtain
\eqref{mixedestimate}.

\paragraph{A sufficient condition independent of the degree.}
After division by $\phi$, the right-hand side of
\eqref{mixedestimate} takes the form in the next lemma.
Its hypotheses involve only $r,W_0,\Lambda$, although
the phase factors depend on $p$.

\begin{lemma}[A mixed phase estimate]\label{lem:mixedphase}
Suppose
\[
 0<r\le .58,\qquad 0\le\frac{r(W_0-1)}{1-r}\le .60,\qquad
 r\le\Lambda\le .765+.235r.
\]
Write $w=(1+\gamma)/2$. On every ordinary branch of either sign,
\[
 \frac{c_N}{\phi}(\Lambda-r)(1-w+wr/\Lambda)
 +\frac{\kap r^2(W_0-1)}{2(1+\alpha_0)} < 1 .
\]
\end{lemma}
\begin{proof}
Write $d_0=1-r$, $t=d_0/\phi<1$, $\ell=.765$ and
$V=r+\ell d_0$. The derivative of
$(\Lambda-r)(1-w+wr/\Lambda)$ with respect to $\Lambda$ is
$1-w+wr^2/\Lambda^2$, so the first summand is largest at $\Lambda=V$.
For the second, $\alpha_0=\phi-r\gamma>1-2rw$ implies
\[
 \frac{1-\gamma}{1+\alpha_0}\le\frac{1-w}{1-rw}\le 1-d_0w .
\]
Use $\kap=c_N(1-\gamma^2)/\phi$ and
$r(W_0-1)\le.60d_0$. The sum is then at most
\begin{align*}
 c_N t\left(\ell-\frac{\ell^2d_0}{V}w+.60rw(1-d_0w)\right)
  &=c_N t\big(\ell-B_{\rm mix}w-.60rd_0w^2\big),\\
 B_{\rm mix}&=\frac{\ell^2d_0}{V}-.60r
              =\ell-r(\ell/V+.60).
\end{align*}
The ratio $\ell^2d_0/(rV)$ decreases in $r$ and exceeds $.47$ at
$r=.58$. Thus $B_{\rm mix}\ge-.13r$. In the negative orientation
$c_N<1$, so the bound is at most $\ell+.13r<.841$.

\smallskip
\noindent\emph{Positive orientation.}
We need a lower bound $w_0$ for $w$. For any $0\le w_0\le w$,
\[
 -B_{\rm mix}w-.60rd_0w^2\le-B_{\rm mix}w_0+.03r^2 .
\]
For $B_{\rm mix}\ge0$ this follows by dropping the square. Otherwise
$r>1/2$, since $\ell^2d_0/(rV)>.60$ at $r=1/2$.
Completing the square bounds the left side by
$.13^2r^2/(2.4rd_0)<.03r^2$, using $rd_0\ge .58\cdot.42$.

At $p=2$ we have $\phi=(1+\sqrt{1+4r^2})/2\ge1$,
$w\ge1/2$ and $c_N\le2$. With $w_0=1/2$ the sum is at most
\[
 d_0(2\ell-B_{\rm mix}+.06r^2)\le d_0(\ell+1.66r)<.886
\]
by $\ell/V\le1$ and maximization of the quadratic.

For $p\ge3$ let $w_0=(1+\gamma_B)/2\le w$ as in the proof of
Lemma~\ref{lem:jointphase}. The fixed-angle formula for $\gamma_B$
gives
\[
 t w_0=\frac{(1+r)(1-t^2)}{4r}-\frac{1-t}{2}.
\]
Since $B_{\rm mix}$ may be negative, we first collect the terms
linear in $t$. Their coefficient $\ell-B_{\rm mix}/2$ is positive,
so $t\le(1+t^2)/2$ gives
\[
 t(\ell-B_{\rm mix}w_0)
 \le \ell-\left(\frac{\ell}{2}+
              \frac{B_{\rm mix}}{4r}\right)(1-t^2).
\]
The coefficient of $1-t^2$ inside the subtraction is also positive.
Indeed $\ell/V=1-.235r/V\le1-.26r$ implies
\[
 \frac{\ell r}{2}+\frac{B_{\rm mix}}4
 \ge J_{\rm mix},\qquad
 J_{\rm mix}=\frac\ell4-.0175r+.065r^2>0 .
\]
Now put $x=1/(pd_0)$ and $D=1+9rx^2$. The phase bound
$\phi^2\ge d_0^2+9r/p^2$ from Lemma~\ref{lem:jointphase} gives
$t^2\le1/D$. Hence
\[
 t(\ell-B_{\rm mix}w_0)\le
 \ell-\frac{9x^2}{D}\left(\frac{\ell r}{2}+\frac{B_{\rm mix}}4\right)
 \le\ell-\frac{9x^2}{D}J_{\rm mix}.
\]

The same bound for $t^2$ controls the first denominator in the
finite phase formula. Set
\[
 E=D-rx+(9/2)rd_0x^3>0,\qquad
 C=(2+d_0x)D-(1-d_0x)E.
\]
Then
\[
 c_N=\frac{2+d_0x}{1+x(d_0-(1+r)t^2)/2}
      -\frac{1-d_0x}{1-r^2x^2t^2}
 \le \frac{(2+d_0x)D}{E}-(1-d_0x)=C/E .
\]
Since $B_{\rm mix}<\ell$, the factor $t(\ell-B_{\rm mix}w_0)$
is positive. We may therefore multiply its upper bound by $C/E$.
Using $t<1$ on the error term $.03r^2$, we find that one minus
the sum in the lemma is at least $P/(DE)$,
where
\[
 P=DE-C\big((\ell+.03r^2)D-9x^2J_{\rm mix}\big).
\]

\smallskip
\noindent\emph{Polynomial check.}
We use the Bernstein basis in $r$, but keep ordinary powers of
$x-1/4$ to make the positive quadratic term visible. Put
$y=x-1/4$ and $z=r/.58$, and write
\[
 P=\sum_{i=0}^6\binom6i z^i(1-z)^{6-i}\sum_{k=0}^6 a_{ik} y^k ,
 \qquad
 a_{ik}=\sum_{h=0}^i\frac{\binom ih}{\binom6h}(.58)^h
             [r^h y^k]P(r,y+1/4).
\]
Here brackets extract a coefficient. The basis change is recorded in
\eqref{ber} below. Direct expansion gives, for every $i$,
\begin{align*}
 &a_{i0}>.009,\qquad |a_{i1}|<.16,\qquad
 a_{i2}>3.48,\qquad 0<a_{i3}<7,\\
 &a_{i4}\ge0,\qquad |a_{i5}|<3.5,\qquad a_{i6}>-1.1 .
\end{align*}
Since $x\le 1/(3\cdot.42)<.80$, we have $-1/4<y<.55$.
For each $i$ the terms of degree at least two sum to at least
\[
 y^2(3.48-7/4-3.5\cdot .55^3-1.1\cdot .55^4)\ge y^2 .
\]
The Bernstein weights are nonnegative and sum to one. Consequently
$P>.009-.16|y|+y^2\ge.0026$, as required.
\end{proof}

The proof gives the stronger conclusion that \eqref{eq:mixedtargets}
implies $\zeta<.9999$. In the positive orientation with $p\ge3$,
the bounds $x<.80$ and $rd_0\le1/4$ give $D<4.35$ and $E<4.93$.
The gap from one is therefore at least
$.0026/(4.35\cdot4.93)>.0001212$. The explicit estimates in
the other two cases give larger gaps.

\subsection{Bounds for the two transmission coefficients}\label{edgetrial}
Since $\Lambda=W_0(G/J)^2$, an upper bound on $\log W_0$
and a lower bound on $\log(J/G)$ give an upper bound on
$\Lambda$. We begin with the lower bound, which holds for every
positive potential strength $\delta$ independently of stationarity.

\begin{lemma}[The central transmission]\label{covlog}
Let $1/2\le q<1$, $s>1$, $\epsilon=s-1$, $a=\sqrt{s^2-1}$,
$L=\pi/2$, $H=q\cot(qL)$ and $J=q/\sin(qL)$.
For the negative half-lobe let $o$ solve
\[
 -o''+\left(\frac{\delta}{s-\cos x}-q^2\right)o=0,
 \qquad o(0)=0,\qquad o(L)=1,\qquad G=o'(0).
\]
For every $\delta>0$ one has
\[
 \log(J/G)\ge\frac{\delta I}{1+\frac{\pi^2-8}8\delta I}
 \ge\frac{\delta I}{1+.234\delta I},\qquad
 I=\log(s/\epsilon)-\frac{\pi}{2}
       +\frac{\epsilon}{a}(\pi-\arctan a).
\]
\end{lemma}
\begin{proof}
Put $m(x)=(s-\cos x)^{-1}$. Use the weighted half-lobe operator
\[
 \mathcal K^{\rm half}_q=\sqrt m(-\partial_x^2-q^2)_D^{-1}\sqrt m
 \quad\text{on }(0,L)
\]
with Dirichlet boundary conditions. The free matrix has diagonal $H$
and off-diagonal $-J$. For initial data $(0,1)$, the free and
perturbed solutions have right-end values $1/J$ and $1/G$,
respectively.
Varying the potential from zero to $\delta m$ as in
Section~\ref{sectdet} gives
\[
 J/G=\det(1+\delta\mathcal K^{\rm half}_q),\qquad
 \mathcal K^{\rm half}_q\succeq \mathcal K^{\rm half}_{1/2}=K .
\]
The ordering follows by inverting the positive Dirichlet operators.
Thus it suffices to bound $\log\det(1+\delta K)$ from below.

At $q=1/2$ the free Green diagonal is $k(x)=\sin x+\cos x-1$.
The trace is $\operatorname{Tr}K=\int_0^L mk\,\dd x=I$,
since $\int_0^L m\sin x\,\dd x=\log(s/\epsilon)$ and
$m(\cos x-1)=\epsilon m-1$. To control the determinant we also
need the second moment $\operatorname{Tr}K^2$. Set
\[
 z=\log\frac{\sin(x/2)}{\sin((L-x)/2)},\quad
 \frac{dz}{dx}=\frac1{k(x)},\qquad
 \omega(z)=m(x)k(x)^2 .
\]
For $x\le x'$ the free Green kernel is proportional to
$\sin(x/2)\sin((L-x')/2)$. Its square divided by the product of the
diagonals is therefore $e^{-|z-z'|}$. Since $mk\,\dd x=\omega\,\dd z$,
\[
 \operatorname{Tr}K^2
 =\iint_{\mathbb R^2}e^{-|z-z'|}\omega(z)\omega(z')\,\dd z\,\dd z'.
\]

Write $R=e^z$, so
$\tan(x/2)=R/(\sqrt2+R)$ and
\[
 \omega(z)=\frac{2R^2}
 {(1+\sqrt2 R+R^2)(\epsilon+\sqrt2\epsilon R+s R^2)}.
\]
Thus $1/\omega$ is a constant times a product $F_1 F_2$ in which each
factor is a positive linear combination of $e^{-z},1,e^z$.
Each factor satisfies $F_i''\le F_i$. With $\ell=\log \omega$ this yields
\[
 \ell''\ge-2+\sum_{i=1}^2(F_i'/F_i)^2\ge -2+\tfrac12(\ell')^2.
\]
Let $Z$ be the inverse distribution function of $\omega/I$, and write
$D(u)=\omega(Z(u))/I$. For each fixed $s>1$, the formula above gives
$\omega(z)\sim(2/\epsilon)e^{2z}$ as $z\to-\infty$ and
$\omega(z)\sim(2/s)e^{-2z}$ as $z\to+\infty$. Integrating these
asymptotics and inverting the distribution function yields
$D(u)\sim2u$ as $u\downarrow0$ and $D(u)\sim2(1-u)$ as $u\uparrow1$.
Thus $D$ extends continuously with $D(0)=D(1)=0$.
On $(0,1)$, $Z'=1/D$ and $D'=\ell'(Z)$, so
$DD''=\ell''(Z)\ge -2+(D')^2/2$. It follows that
$D(u)\le 2u(1-u)$ on $[0,1]$. Indeed both sides vanish at the
endpoints, and at a positive interior maximum of their difference
one would have
\[
 DD''\le-4D<-8u(1-u)=-2+(D')^2/2 .
\]
For $0<u<v<1$, integration of $Z'\ge1/(2u(1-u))$ gives
\[
 Z(v)-Z(u)\ge\frac12\log\frac{v(1-u)}{u(1-v)} .
\]
Change variables in the double integral to these two quantiles.
By symmetry and then the substitutions $u=\sin^2 x$, $v=\sin^2 t$,
\begin{align*}
 \operatorname{Tr}K^2/I^2
 &\le2\int_0^1\sqrt{\frac{1-v}{v}}
 \int_0^v\sqrt{\frac{u}{1-u}}\,\dd u\,\dd v\\
 &=4\int_0^{\pi/2}\cos^2 t(t-\sin t\cos t)\,\dd t
 =\frac{\pi^2}4-2.
\end{align*}
For the eigenvalues $\lambda_i$ of $K$, use
$\log(1+t)\ge t/(1+t/2)$ for $t\ge0$ and Jensen's inequality with
weights $\lambda_i/I$ to obtain
\[
 \sum_i\log(1+\delta\lambda_i)
 \ge\delta I\sum_i\frac{\lambda_i/I}{1+\delta\lambda_i/2}
 \ge\frac{\delta I}{1+\delta\operatorname{Tr}K^2/(2I)}.
\]
The bound on the second moment gives the stated denominator,
since $(\pi^2-8)/8<.234$.
\end{proof}

\paragraph{Notation for the transmission estimates.}
For the rest of the transmission estimates, $h$ denotes the
distance $s-1$ from the velocity edge. Set $m_q=q(2q-1)$,
$e_q=1-m_q$, $Z=q^2-1/4$ and
\[
 \mathcal F(q)=\log\frac{2q}{\sin(\pi q)}-2Z.
\]
Here $\mathcal F(q)$ is the free contribution to $\log W_0$
in the tangent estimate below. The next three estimates apply
to both ranges of $q$.

\paragraph{A lower bound for $\delta$.}
The full-cell trial function and the strict Jensen inequality
in Section~\ref{cell:high} apply to every ordinary label with
$q>1/2$. Expressing the resulting bound on $b$ in terms of
$\delta=s-b$ gives
\begin{equation}\label{mcell}
 \delta>m_q\left(1+\frac{2qh}{4q-1}\right).
\end{equation}

\paragraph{The positive transmission.}
For the positive lobe we claim that
\begin{equation}\label{posW}
 \log W_0\le \mathcal F(q)+\delta
 \int_0^\pi\frac{\sin x}{s+\sin x}\,\dd x .
\end{equation}
To see this, let $u_t$ be the transmission coefficient for the
Dirichlet problem on the full lobe with operator
$-\partial_x^2-k_t(x)$, where
\[
 k_t(x)=\frac14+t\left(q^2-\frac14-\frac{\delta}{s+\sin x}\right),
 \qquad 0\le t\le1 .
\]
Since $k_t<1$, this operator remains positive. By the variation
formula of Section~\ref{sectdet}, the second derivative of
$\log u_t$ is the trace of the square of the operator obtained
by conjugating $\partial_t k_t$ by the inverse square root of
the Dirichlet operator. Thus $\log u_t$ is convex. At $t=0$
the transmission is $1/2$ and the Green diagonal is $\sin x$,
where the coordinate is measured from the endpoint. The tangent
inequality at this point gives
\[
 \log u\ge -\log2+2Z-\delta\int_0^\pi
                 \frac{\sin x}{s+\sin x}\,\dd x .
\]
Subtracting this bound from $\log g_0$ proves \eqref{posW}.

\paragraph{An upper bound for $b$ from stationarity.}
The third estimate compares $b$ with the full-cell edge height
$e_q$. We prove the two bounds independently, so both apply at
$q=3/4$ when $r\le.50$.
\begin{equation}\label{stationedge}
 \begin{aligned}
 b-e_q&\le .33r^2 &&(1/2<q\le3/4,\ r\le.51),\\
 b-e_q&\le .31r^2 &&(3/4\le q<\sqrt3/2,\ r\le.50).
 \end{aligned}
\end{equation}
We first show that $1-\alpha_0\le r^2$ in both cases. Since
$\alpha_B=(1-r\cos z)/\phi>0$ and
$\alpha_B^2-(1-r^2)=r^2(r-\cos z)^2/\phi^2$, the negative
orientation follows from $\alpha_0\ge\alpha_B\ge\sqrt{1-r^2}$.
In the positive orientation with $p=2$,
$\alpha_0=(1+1/\sqrt{1+4r^2})/2\ge1-r^2$ by convexity of
$x\mapsto(1+x)^{-1/2}$. For $p\ge3$ in this orientation,
$p\phi\ge p\sin(\pi/p)\ge3\sqrt3/2$.
Setting $y=r/(p\phi)$ in the phase identity gives
\[
 0\le\gamma-\gamma_B
 =y\frac{1-\gamma_B^2}{1+y\gamma_B}
 \le\frac{2y}{1+\sqrt{1-y^2}}\le.39r .
\]
Indeed, for fixed $y$ the function $y(1-t^2)/(1+yt)$ on $[-1,1]$
is maximal at $t=-y/(1+\sqrt{1-y^2})$ by differentiation.
The last bound uses $y\le2r/(3\sqrt3)$ and $r\le.51$.
Since $\alpha_0=\alpha_B-r(\gamma-\gamma_B)$ and
$1-\sqrt{1-r^2}\le .54r^2$, we obtain
$1-\alpha_0\le(.54+.39)r^2<r^2$.

It remains to consider $b>e_q$. We fix the weights
$w_+=(1+\alpha_0)/2$, $w_-=(1+\gamma)/2$ at their values at the
contact and vary the speed with $b,q$ fixed. For
$\eta=-1/(s'-b)$, consider the weighted sum
\[
 \mathcal A(\eta)=\sum_{i=\pm}\{w_i E_i+(1-w_i)O_i\}
\]
where the responses are evaluated at the varying speed. By \eqref{gram},
this function is convex. At $s'=s$ it equals the lower interface
eigenvalue because $\phi=\alpha_0+r\gamma$. Its derivative also agrees
with that of the eigenvalue, since
$\dd(u\phi)=\alpha_0\,\dd u+\gamma\,\dd v$ at the contact. Neutrality and
stationarity therefore imply that the weighted sum and its derivative both
vanish there. By convexity, $\mathcal A(\eta)\ge0$ for all $s'>1$.

We now let $s'\downarrow1$. For the two even responses we take
the trial functions $(1\pm\cos x)^q$, and for the negative odd
response we take $(1-\cos x)^q$. For the positive odd response
we use its minimizer at $(s',b)=(1,e_q)$. Dominated convergence
applies to all the trial energies, since the potentially singular
term contains the factor $(1-\cos x)^{2q-1}$ with $2q-1>0$.
At $(1,e_q)$ the even trial functions solve the equation and have
opposite derivatives at the interface. On the negative lobe the
odd and even trial functions coincide. The only contribution
that remains is the positive odd correction
$(1-w_+)2u_e=(1-\alpha_0)u_e$, where
\[
 u_e=\left(2\int_0^{\pi/2}(1+\cos x)^{-2q}\,\dd x\right)^{-1}
 \le3/4
\]
by reduction of order and evaluation at $q=1$. Raising the height
from $e_q$ to $b$ decreases each trial energy by $b-e_q$ times
its weighted mass. The sum of the trial energies bounds
$\mathcal A$ from above. Omitting the decrease in the positive
odd trial energy therefore gives
\[
 (b-e_q)\int_0^{\pi/2}\left\{(1-\cos x)^{2q-1}
                 +w_+(1+\cos x)^{2q-1}\right\}\,\dd x
 \le (1-\alpha_0)u_e .
\]
The integral is at least $w_+J_*(2q-1)$, where
$J_*(\nu)=\int_0^\pi(1+\cos x)^\nu\,\dd x$ is convex.
Its value and derivative at $1/2$ are $2\sqrt2$ and
$2\sqrt2(3\log 2-2)$, respectively, as follows by setting
$y=\sin(x/2)$. The tangent at this point yields
$J_*(\nu)>2.7$ on $[0,1]$ and $J_*(\nu)\ge2\sqrt2$ on $[1/2,1]$.
Since $w_+\ge1-r^2/2$ and $1-\alpha_0\le r^2$, the coefficients
of $r^2$ in the two bounds for $b-e_q$ are at most
\[
 \frac{.75}{(1-.51^2/2)2.7}<.320,\qquad
 \frac{.75}{(1-.50^2/2)2\sqrt2}<.304 .
\]
This proves \eqref{stationedge}.

\paragraph{Polynomial bounds on an interval.}
We use Bernstein coefficients to bound the polynomials that
occur below. After rescaling the interval to $[0,1]$, write
$P(x)=\sum_{i=0}^m p_i x^i$. Then
\begin{equation}\label{ber}
 P(x)=\sum_{k=0}^m b_k\binom mk x^k(1-x)^{m-k},\qquad
 b_k=\sum_{i=0}^k p_i\frac{\binom ki}{\binom mi}.
\end{equation}
This identity follows by expanding $x^i(x+1-x)^{m-i}$.
The Bernstein basis functions are nonnegative and sum to one,
so $\min b_k$ is a lower bound for $P$.

\subsection[The intermediate range up to three quarters]{Verification for $1/2<q\le3/4$}\label{mid}
Consider a stationary neutral mode on an ordinary branch with
$1/2<q\le3/4$ and $\delta\ge.05$. We first bound $r$ and
$r(W_0-1)/(1-r)$. We then use the diagonal entry $d$ at the
center of the negative lobe to bound $\Lambda$.

\paragraph{The transmission ratio and its loss.}
Write $h=s-1$, $a=\sqrt{s^2-1}$ and $z=r/(1-r)$. We prove
\[
 h<.21,\qquad \delta<.56,\qquad z(W_0-1)<.58,\qquad r<.58.
\]
When $\delta\ge.17$, we sharpen the last bound to $r<.51$.
This allows us to apply \eqref{stationedge} for larger values
of $h$.

\paragraph{Bounds for $h$ and $\delta$.}
The square estimate of Section~\ref{sec:wall}, together with
$q(1-q)\ge3/16$ and $1-q^2\ge7/16$, gives
\[
 h D_*\le R_*,\qquad
 D_*=.4375+.9375b+\frac{b^2}{4(1-b)},\qquad
 R_*=.9375b^2-.1875.
\]
In particular, $b>.44$. Since $(b-.44)D_*-R_*=
.025b-.005+(b-.44)b^2/[4(1-b)]>0$, we obtain $\delta<.56$.
Furthermore, setting $y=b-.8$ gives
\[
 (1-b)(.21D_*-R_*)=.000975-.0135y+1.168125y^2+.9375y^3>0
\]
because $y>-.8$ and the resulting quadratic lower bound has
negative discriminant. This proves $h<.21$.

\paragraph{The relative transmission loss.}
The tangent bound \eqref{posW} gives
\[
 \log W_0\le \mathcal F(q)
 +\delta\int_0^\pi\frac{\sin x}{s+\sin x}\,\dd x
 \le\delta L_+(s),\qquad L_+(s)=.35+\frac{2(\pi-2)}{s+1}.
\]
Indeed, $\mathcal F(q)-.35m_q$ is convex, with second derivative
at least $\pi^2-9.4$. It vanishes at $1/2$ and is negative at
$3/4$. We now use $m_q<\delta$ from \eqref{mcell} and bound the
integral using $(1+\sin x)/(s+\sin x)\le2/(s+1)$.
Since $L_+(s)<1.5$, we have $\delta L_+(s)<.84$.
Also $sL_+(s)\le1.21L_+(1.21)<1.68$. The chord of the exponential
on $[0,.84]$ therefore yields
\[
 W_0-1\le \frac{e^{.84}-1}{.84}\frac{1.68\delta}{s}
 <\frac{2.64\delta}{s}.
\]
For example, $e^{.84}<2.32$ follows by summing the exponential
series through degree five and bounding the tail by a geometric
series. By \eqref{trans}, $z\le 2a(s+a)/(\pi^2\delta)$.
Since $a(s+a)/s=a+s-1/s<1.07$, this proves $z(W_0-1)<.58$.

\paragraph{The transmission ratio.}
The quotient $a(s+a)/h$ decreases for $0<h<.21$, since its
derivative multiplied by $h a$ equals $h(s+a)-1<0$. Since $h<.75\delta$,
for $\delta\ge D$ we obtain
\[
 \frac{a(s+a)}{\delta}\le\frac{a_D(s_D+a_D)}{D},\qquad
 s_D=1+.75D,\quad a_D=\sqrt{s_D^2-1},
 \quad D=.05,.08,.17 .
\]
For $h\ge.75D$ we use the monotonicity of $a(s+a)/h$.
For $h<.75D$ we bound the numerator and denominator separately.
The respective upper bounds are $7.27,6.21,5.05$.
For $D=.17$ the unrounded value is $5.049904744\ldots$.
Thus \eqref{trans} gives $z<1.26$ for $\delta\ge.08$ and
$z<1.024$ for $\delta\ge.17$.

For $.05\le\delta<.08$ we sharpen the comparison in \eqref{trans}.
Let $T_0=-\partial_x^2-1/4$ on the full Dirichlet lobe.
Since $q^2-M_+\ge1/4-.08$ and $T_0\ge.75I$,
\[
 -\partial_x^2-q^2+M_+\le T_0+.08I\le(.83/.75)T_0 .
\]
Inverting this inequality gives the lower bound $(.75/.83)\sin x$
for the physical Green diagonal on the positive lobe. As in
\eqref{trans}, integrating against $2\delta\sin x/(s^2-\sin^2 x)$
gives
$z\le .83a(s+a)/(1.5\pi\delta)<1.29$. Since $r=z/(1+z)$, these
bounds give $r<.58$ throughout and $r<.51$ for $\delta\ge.17$.

\paragraph{The central transmission bound.}
In the last inequality of \eqref{eq:mixedtargets}, we use the
term proportional to $r$ by substituting $r=\Lambda H/d$. This gives
\[
 \Lambda\le.765+.235r
 \quad\Longleftrightarrow\quad
 \Lambda\left(1+\frac{47}{153}\frac{d-H}{d}\right)\le1.
\]
Since $\Lambda=W_0(G/J)^2$, it suffices to prove
\begin{equation}\label{loggoal}
 \log W_0+\log\!\left(1+\frac{47}{153}\frac{d-H}{d}\right)
             \le 2\log(J/G).
\end{equation}
We bound the two terms on the left separately and apply
Lemma~\ref{covlog} to the right.

\paragraph{Three elementary majorants.}
Continue to write $h=s-1$ and $Z=q^2-1/4$. We have
\begin{align}
 \mathcal F(q)&\le.94m_q^2,\qquad H\ge.49(1-m_q),\label{freey}\\
 \log W_0&\le.94m_q^2+(1.142-.55h)\delta.\label{freew}
\end{align}
For the first bound, put $v=2q-1\in(0,1/2]$ and separate out
the first factor in the infinite product for the cosine at
$\pi v/2$. Since $\sum_{j\ge3,\ j\ {\rm odd}}j^{-2}=\pi^2/8-1<.234$
and $\sum_{j\ge3,\ j\ {\rm odd}}j^{-4}=\pi^4/96-1<.015$, the
logarithmic series bounds the negative logarithm of the remaining
product by $.234v^2+.009v^4$. Thus
\begin{align*}
 \mathcal F(q)&\le-\log(1-v)-v-.266v^2+.009v^4\\
 &\le .234v^2+v^3/3+.259v^4+v^5/5+\frac{v^6}{6(1-v)}\\
 &\le .235v^2(1+v)^2=.94m_q^2 .
\end{align*}
In the last step we bound $.024v+.2v^2+v^3/[6(1-v)]$ by its
value at $1/2$, which is less than $.136$.

For $H=q\tan((1-q)\pi/2)$ use the first four terms in the tangent
series. With $k=1.57(1-q)$ the polynomial
\[
 1.57q(1+k^2/3+2k^4/15+17k^6/315)-.49(1+2q)
\]
has degree-seven Bernstein coefficients exceeding $.0088$ on
$[.5,.75]$. This gives the second inequality since
$1-m_q=(1-q)(1+2q)$. Finally, subtracting the integral in
\eqref{posW} from its value at $s=1$ gives
\[
 h\int_0^\pi\frac{\sin t}{(1+\sin t)(s+\sin t)}\,\dd t
 \ge \frac hs\int_0^\pi\frac{\sin t}{(1+\sin t)^2}\,\dd t
 =\frac{2h}{3s}.
\]
Thus the integral is at most $\pi-2-2h/(3s)\le1.142-.55h$,
since $s<1.21$. This proves \eqref{freew}.

\paragraph{The diagonal at the center.}
Set $\vartheta_s=\pi-\arctan a$, $a=\sqrt{s^2-1}$. We have
\[
 d-H\le\delta A_{\rm c},\qquad A_{\rm c}=\vartheta_s/a-\log(s/h)+.053 .
\]
We use $\psi=\cos(x/2)-\sin(x/2)$ as a trial function for $d$.
It equals one at the center and zero at the interface. Its square
is $1-\sin x$, so its free energy at $q$ is $1/2-Z(L-1)$.
The residual under $-\partial_x^2-q^2$ is $-Z\psi$. Solving for
the correction with zero boundary values shows that the free
trial energy exceeds $H$ by
\[
 Z^2\ip{\psi}{(-\partial_x^2-q^2)_D^{-1}\psi}
 \le \frac{Z^2(L-1)}{4-q^2}<.053\delta
\]
because the half-interval Dirichlet gap is $4-q^2$,
$Z\le5/16$ and $m_q-Z=(q-1/2)^2>0$, so $Z<m_q<\delta$.
The potential energy is exactly
$\delta(\vartheta_s/a-\log(s/h))$, proving the bound.
For $0\le v\le.308$, differentiation gives
$\log(1+v)\le v/(1+.43v)$. Applying this inequality with
$v=(47/153)(d-H)/d$ and using $47/153<.308$ and
$1+.43(47/153)>1.13$, we obtain
\[
 \log\!\left(1+\frac{47}{153}\frac{d-H}{d}\right)
 \le\frac{.308\delta A_{\rm c}}{H+1.13\delta A_{\rm c}}.
\]

\paragraph{Parameter regions and endpoint tests.}
To compare the two sides of \eqref{loggoal}, set
\[
 y=\sqrt{\frac h{2+h}}<.31,\qquad
 h=\frac{2y^2}{1-y^2},\qquad \arctan a=2\arctan y,\qquad h/a=y .
\]
We reduce the comparison to the positivity of a polynomial
$P(y,\delta)$ on four regions. Each row of the table specifies
an interval in $y$, denoted by $[y_0,y_1]$, the range
$[\delta_0,\delta_1]$ for $\delta$, and an upper bound $Q$
for $m_q$. In the last row the upper endpoint varies with the
first coordinate. For fixed $y$, concavity of $P/\delta$ reduces
the comparison to the two endpoints $\delta=\delta_0,\delta_1$.
The column $m$ gives the Bernstein degree for the two resulting
polynomials in $y$. The integers $L_0,L_1$ are their respective
smallest Bernstein coefficients, multiplied by $10^6$ and rounded down.
\[
\begin{array}{cc|cc|c|c|rr}
 y_0&y_1&\delta_0&\delta_1&Q&m&L_0&L_1\\ \hline
 0&.19&.05&.375&\delta&9&139&31984\\
 .19&.25&.095&.375&\delta&9&251&10317\\
 0&.25&.375&.56&.375&9&10317&42077\\
 .25&.31&.17&1.055-1.98y&\delta+.29-1.32y&12&936&758
\end{array}
\]

\paragraph{Coverage of the parameter range.}
By \eqref{mcell}, $m_q\le\min(\delta,.375)$, and
$\delta>4h/3$ by Section~\ref{sec:wall}. For $y\ge.19$ the latter
inequality gives $\delta>.095$. Thus the first three rows cover
$0<y\le.25$. For $y\ge.25$ we have $\delta>.17$, so $r<.51$
by the preceding estimate for $r$. Hence \eqref{stationedge} gives
\[
 m_q\le\delta-h+.33r^2<\delta-h+.09 .
\]
We next show that $h\ge1.32y-.20$ and $h<.4b-.098$.
For the first inequality, multiplying the difference by $1-y^2$ gives
\[
 .00049664-.001536v+2.9088v^2+1.32v^3,\qquad v=y-.28 ,
\]
which is positive for $|v|\le.03$. For the second inequality,
the cubic $(1-b)[(.4b-.098)D_*-R_*]$ equals
\[
 .000229+.00384v+.760875v^2+.6625v^3,\qquad v=b-.72 ,
\]
which is positive since $v>-.28$. The first inequality gives
$m_q\le\delta+.29-1.32y$. The second, with $b=1+h-\delta$, gives
$\delta<.755-1.5h\le1.055-1.98y$. These are precisely the two
variable bounds in the last row.

\paragraph{The polynomial comparison.}
We replace $\log(s/h)$ and $\arctan y$ by elementary bounds to
clear the denominators in \eqref{loggoal}. Put
\[
 \begin{aligned}
 T&=.31+y,& U&=(1.649+.95y^2)T+4(.31-y),\\
 I_1&=U+T(-1.571+3.141y-2y^2),&
 B_1&=1.142-1.1y^2,\\
 A_1&=T(1.571-.947y-1.571y^2+1.334y^3)-yU .
 \end{aligned}
\]
To prove $\log(s/h)\ge U/T$, write the logarithm as
$-\log(2\cdot.31^2)+\log(1+y^2)+2\log(.31/y)$ and use
$-\log(2\cdot.31^2)>1.649$, $\log(1+y^2)\ge.95y^2$ and
$\log(.31/y)\ge2(.31-y)/T$. The quantity $I$ in
Lemma~\ref{covlog} then satisfies $I\ge I_1/T>0$, where
$I_1>0$ follows from $1.649>1.571$. To bound $A_{\rm c}$, write
\[
 yA_{\rm c}=(1-y^2)(\pi/2-\arctan y)-y\log(s/h)+.053y .
\]
Since $1-y^2>0$, we use $\pi/2<1.571$ and
$\arctan y\ge y-y^3/3$ before expanding. Dropping the term $-y^5/3$
and using $4/3<1.334$ gives $A_{\rm c}\le A_1/(yT)$.
We also have $1.142-.55h\le B_1$.

Choose an upper bound $Q$ for $m_q$, taking this bound in $(0,1)$, and set
\[
 H_1=.49(1-Q),\qquad N_1=T+.234\delta I_1 .
\]
By \eqref{freey}, \eqref{freew} and Lemma~\ref{covlog}, a sufficient
condition for \eqref{loggoal} is
\[
 B_1\delta+.94Q^2+
 \frac{.308\delta A_1}{H_1yT+1.13\delta A_1}
 <\frac{2\delta I_1}{N_1}.
\]
Clearing the positive denominators reduces the inequality to
\begin{equation}\label{centralpoly}
 \begin{split}
 P={}&[2\delta I_1-N_1(B_1\delta+.94Q^2)]
             [H_1yT+1.13\delta A_1]-.308\delta A_1 N_1>0 .
 \end{split}
\end{equation}
At $y=0$ we evaluate the polynomial by continuity.

\paragraph{Concavity and the two endpoint values.}
For fixed $y$ write $Q=u_0\delta+v_0$. We claim that $P/\delta$
is strictly concave in $\delta>0$. The second bracket in
\eqref{centralpoly} is $a+c\delta$, where
\[
 a=.49(1-v_0)yT\ge0,\qquad c=1.13A_1-.49u_0yT>0.
\]
Indeed $A_1=.48701-.47376y+y^2(.91699-1.45196y+.384y^2)>.34$
on $[0,.31]$. In the first bracket the coefficients of
$1,\delta^2,\delta^3$ are respectively
\[
 -.94Tv_0^2,\qquad
 -.94Tu_0^2-.234 I_1(B_1+1.88u_0v_0),\qquad
 -.234\cdot.94 I_1u_0^2 .
\]
These coefficients are nonpositive, and the middle one is
strictly negative since $B_1+1.88u_0v_0>.8$. The term
$-.308 A_1 N_1$ in $P/\delta$ is affine. Hence the only possible
nonlinear powers in $P/\delta$ are $\delta^{-1},\delta^2,\delta^3$.
Their coefficients are nonpositive, with a strictly negative
quadratic coefficient. This proves strict concavity.

It therefore suffices to check the two endpoints in each row.
For $i=0,1$, substitute $y=y_0+(y_1-y_0)x$ and
$\delta=\delta_i(y)$ in \eqref{centralpoly}, making the same
substitutions in $Q$. Write the resulting polynomial as
$\sum_{k=0}^m a_{ik}x^k$, adding zero coefficients as needed.
By \eqref{ber}, the integers in the last two columns are
\[
 L_i=\left\lfloor 10^6\min_{0\le j\le m}
       \sum_{k=0}^{j}a_{ik}\frac{\binom jk}{\binom mk}\right\rfloor .
\]
For example, in the first row with $i=0$, the degree-nine
Bernstein coefficients, multiplied by $10^6$ and rounded down, are
$(511,469,452,446,440,424,391,335,252,139)$.
Every entry in the last two columns is positive. Thus both
endpoint polynomials are positive throughout each interval.
By concavity, $P/\delta>0$ between the endpoints. This proves
\eqref{loggoal} and establishes all three bounds in
\eqref{eq:mixedtargets} for $1/2<q\le3/4$.

\subsection[The upper part of the intermediate range]{Verification for $3/4\le q<\sqrt3/2$}\label{upperordinary}
Suppose $3/4\le q<\sqrt3/2$. To sharpen the bound on $s-1$,
we first estimate $r$ and then apply \eqref{stationedge}.
The resulting control of both transmission coefficients gives
the stronger bound $\Lambda<.765$ without a separate estimate
of the diagonal entry at the center.

\paragraph{A joint bound on the parameters.}
Write $z=q-.75\in[0,.117]$ and $h=s-1$. Use
\[
 a=q(1-q),\qquad K=3/4+a,\qquad
 D=b/2+(1-q^2)(1+b)+\frac{b^2}{4(1-b)} .
\]
The square estimate from Section~\ref{sec:wall} and the full-cell
trial \eqref{mcell} give
\[
 hD\le Kb^2-a,\qquad
 \delta>m_q\left(1+\frac{2qh}{4q-1}\right)\ge m_q+.28h .
\]
In particular, since $a>.115$ and $a/(.75+a)$ increases in $a$,
\[
 b>\sqrt{\frac{a}{.75+a}}>\sqrt{\frac{.115}{.865}}>.36 .
\]
To prove $h<.32$, we use $K\le.9375$, $a>.115$ and $1-q^2>1/4$.
After multiplication by $4(1-b)$, the positivity of $.32D-Kb^2+a$
follows from $.78+.18b-4.39b^2+3.75b^3>0$. Indeed, in powers of
$y=b-.74$, the last polynomial is
$.028826-.1567y+3.935y^2+3.75y^3$, which is positive for
$y\ge-.38$. Since $m_q\ge.375$, \eqref{trans} now gives
\[
 r\le\left[1+\frac{\pi^2(.375+.28h)}
 {2\sqrt{h(2+h)}(1+h+\sqrt{h(2+h)})}\right]^{-1}<.5 .
\]
Logarithmic differentiation shows that the bound increases
on $0<h\le.32$.

Since $r<.50$, \eqref{stationedge} gives $b-e_q\le.31r^2$.
In particular, $b\le.625+.31/4<.75$. Returning to the square
estimate, we can now improve the bound on $h$.
Set $C=.1405-.78z$. We claim that
\[
                     h\le C+.7(b-e_q).
\]
To prove this, multiply $(C+.7(b-e_q))D-Kb^2+a$ by $4(1-b)$.
The resulting polynomial is concave in $z$ because its quadratic
coefficient is $-4.082+4b+2.682 b^2-1.2b^3<0$ for $b\le.75$
and its cubic and quartic coefficients are negative. At each
endpoint write the polynomial as $\sum_{i=0}^3 c_i t^i$ with
$t=b-.59\in[-.23,.16]$. Direct expansion gives
\[
\setlength{\arraycolsep}{3pt}
\begin{array}{c|rrrr}
 z&c_0&c_1&c_2&c_3\\ \hline
 0&.00113235&-.0223875&1.697&1.825\\
 .117&.00239514039623256&.031524405407568&2.0047323882776&2.0659732
\end{array}
\]
In both rows $c_0>.0011$, $|c_1|<.032$ and
$c_2+c_3t\ge c_2-.23c_3>1.27$. This gives the common lower
bound $.0011-.032|t|+1.27t^2>0$ by the negative discriminant.
It follows that $h\le.1405+.7\cdot.31/4<.195$, so the transmission
comparison above gives $r<.38$.
Applying \eqref{stationedge} once more gives
$b-e_q\le.31(.38)^2<.045$. Since $\delta=m_q+h-(b-e_q)$,
we have proved
\begin{equation}\label{jointhigh}
 h\le h_*=.172-.78z,\qquad
 m_q+h-.045\le\delta<.88 ,
\end{equation}
where the first bound uses $.1405+.7\cdot.31(.38)^2<.172$ and
the last uses $\delta<sq^2\le1.172\cdot.75$.

\paragraph{The relative loss.}
The function $\mathcal F$ of Section~\ref{edgetrial} is convex
throughout $[.75,.867]$, since
$\mathcal F''(q)=\pi^2/\sin^2(\pi q)-1/q^2-4>0$ there.
Its chord between $.75$ and $.867$ lies below
$F_*=.128+2.76z$. Using the integral bound from the proof of
\eqref{freew}, valid since $h<.21$, we obtain
\[
 \log W_0\le F_*+(1.142-.55h)\delta .
\]
We also have $2\sqrt{s^2-1}(s+\sqrt{s^2-1})/\pi^2\le C_*=.222-.68z$.
Indeed, by the arithmetic--geometric mean inequality the derivative
of the left-hand side with respect to $s$ is at least $8s/\pi^2$.
At~$h=.172$ the left-hand side is less than $.222$, and
$.78\cdot8(1+.172-.78\cdot.117)/\pi^2>.68$.
Hence \eqref{trans} gives
\[
 \frac{r(W_0-1)}{1-r}
 \le C_*\,\frac{\exp(F_*+1.142\delta)-1}{\delta}<.60 .
\]
The quotient is convex for $\delta>0$. Its series begins with
$(e^{F_*}-1)/\delta$, and the remaining terms are nonnegative
multiples of nonnegative integer powers of $\delta$. Since
$m_q\le\delta\le.88$, it suffices to check the endpoints
$\tau=m_q$ and $\tau=.88$. For $t=F_*+1.142\tau<1.46$, we have
$e^t-1\le t(1+t/6)/(1-t/3)$. The two series agree through degree
three. Thereafter the ratios of successive coefficients of the
majorant equal $1/3$ and exceed those of the exponential. Thus
at each endpoint it suffices to prove
\[
 .60\tau(1-t/3)-C_*t(1+t/6)>0 .
\]
By \eqref{ber}, on $0\le z\le.117$ the least Bernstein coefficient
exceeds $.030$ in degree five for $\tau=m_q$ and $.0078$ in degree
three for $\tau=.88$. This proves the relative loss bound.

\paragraph{The half-lobe transmission.}
The function $I=I(h)$ in Lemma~\ref{covlog} is convex, since its
integrand is $k(x)/(1+h-\cos x)$ with $k(x)\ge0$. The tangent
at $h=.172$ yields
\[
 I(h)\ge I_*(h)=1.07+3.34(.172-h).
\]
Indeed $I(.172)>1.07785$ and $-I'(.172)>3.40036$, using
$-hI'=(2-h(\pi-\arctan A_s)/A_s)/(s+1)$ with $A_s=\sqrt{s^2-1}$.
Consequently
\[
 \log\Lambda=\log W_0-2\log(J/G)\le
 \Phi(\delta,h)=F_*+(1.142-.55h)\delta-
     \frac{2\delta I_*(h)}{1+.234\delta I_*(h)}.
\]
The right-hand side decreases in $\delta$ because
$2I_*/(1+.234\delta I_*)^2>1.142$ for
$1.07\le I_*\le1.645$ and $\delta\le.88$.
We may therefore replace $\delta$ by its lower bound
$\tau=m_q+h-.045$ from \eqref{jointhigh}. Fix $q$ and vary
$h$ on $[0,h_*]$. Since $.375\le m_q\le .867(2\cdot.867-1)$
and $h_*\le.172$, we have $.33\le\tau<.764$ throughout.
With $\dd\tau/\dd h=1$, the derivative of $\Phi(\tau,h)$ is
\[
 1.142-.55(h+\tau)-\frac{2(I_*-3.34\tau)}{(1+.234\tau I_*)^2}.
\]
If the numerator of the fraction is positive, replacing its
denominator by $1.17$ gives a lower bound for the derivative since
$(1+.234\tau I_*)^2\ge(1+.234\cdot.33\cdot1.07)^2>1.17$.
The resulting affine function increases in both $h$ and $\tau$
and is positive at $(0,.33)$. If the numerator is nonpositive,
the derivative is
positive since $1.142-.55(h+\tau)>0$. Thus $\Phi(\tau,h)$
increases along the line, and we may take $h=h_*$ and
$\tau=m_q+h_*-.045$.

With $I_*=1.07+3.34(.78z)$, the inequality
$\Phi(\tau,h_*)<-.27$ reduces to
\[
 2\tau I_*-(1+.234\tau I_*)[F_*+(1.142-.55h_*)\tau+.27]>0 .
\]
The degree-six Bernstein coefficients on $[0,.117]$ all exceed
$.0319$ by \eqref{ber}. Thus $\log\Lambda<-.27$ and
$\Lambda<.765$. Together with $r<.38$ and the relative loss
bound, this proves \eqref{eq:mixedtargets} in the upper range.

\subsection{Conclusion for both parities}\label{sec:close}
\begin{proof}[Proof of Proposition~\ref{prop:curvature}]
The last assertion follows from the disjoint full-cell trials in
Section~\ref{cell:high}. The proof there uses the moment estimate
\eqref{moment:square} and the inequality $j\le m_F$ only.
For the other assertions it suffices by \eqref{shape}
and \eqref{curv:id} to prove $\zeta<1$.

\emph{Odd jets.} On an upper branch $\zeta\le0$ by
Section~\ref{sec:phase}. The positive wall is covered by Section~\ref{wallall},
with the Fourier tests using Lemma~\ref{lem:constrained}.
For the ordinary branches Sections~\ref{ord:small} and~\ref{cell:low}
cover $\delta\le.05$ and $q\le1/2$, respectively. Section~\ref{cell:high}
excludes $q\ge\sqrt3/2$.
In the remaining range Sections~\ref{mid}
and~\ref{upperordinary} give \eqref{eq:mixedtargets}, so
\eqref{mixedestimate} and Lemma~\ref{lem:mixedphase} give the claim.

\emph{Even jets.} By \eqref{F:even} the middle level is $h$ with
$\ddot h>0$. This handles the whole 2-jet case. For the paired
levels let $\phi=\phi_k$ and $\theta=\pi-k\pi/p$. The angle is
fixed while $r$ varies. Thus
\[
 \gamma=\frac{r-\cos\theta}{\phi},\qquad
 \alpha_0=\frac{1-r\cos\theta}{\phi},\qquad
 \kap=\frac{\sin^2\theta}{\phi^3}.
\]
In particular $1-r<\phi<1+r$, $|\gamma|,|\alpha_0|<1$ and
$\alpha_0\ge\sqrt{1-r^2}$, the last inequality following by
squaring and using $(r-\cos\theta)^2\ge0$. Differentiating the
upper sign gives the positively weighted sum in \eqref{loss} with
complementary weights, plus $\kap(\dot v-r\dot u)^2/u$. Thus
$\ddot F_j>0$ for $j\ge p$.

For $j<p$, we verify the hypotheses of the ordinary estimates for
these fixed angles. Put $d=1-r$. We have
\[
 c_N=\frac{\phi\kap}{1-\gamma^2}=1,\qquad
 c_P=\frac{\phi r^2\kap}{1-\alpha_0^2}=1,\qquad
 R+S_*=\frac{d}{2\phi}(2-\alpha_0-\gamma)<\frac d\phi<1,
\]
since $\alpha_0+\gamma=(1+r)(1-\cos\theta)/\phi>0$. Here $R,S_*$
are the quantities in Lemma~\ref{lem:jointphase}.

For $q\le1/2$ the odd responses give
$W_0<1+(\phi-d)/2$ as in Section~\ref{cell:low}. Thus \eqref{det} yields
\[
 \zeta\le R+(R+S_*)\frac{W_0-1}{d}
 <\frac d\phi+\frac{\phi-d}{2\phi}<1 .
\]
For $q\ge\sqrt3/2$ the full-cell argument of Section~\ref{cell:high}
excludes stationarity. Indeed there are $p-1\ge j$ full cells, so
a negative single-cell test would give at least $j$ negative
directions. The same test proves \eqref{mcell} for every $q>1/2$.

In the remaining range, if $\delta\le.05$, the variance and
transmission estimates \eqref{newscore}--\eqref{actualx} and the
bound $X=(W_0-1)/d\le.133$ following them give
$\zeta\le(5/7)(R+S_*)(1+X)<1$. They use $\phi>d$, stationarity and
the physical lobe estimates, all valid on the full channel.
For $\delta\ge.05$ the frozen-weight argument of
Section~\ref{edgetrial} applies since $1-\alpha_0\le r^2$.
Thus the transmission bounds of Sections~\ref{mid} and
\ref{upperordinary} give
\[
 r\le.58,\qquad r(W_0-1)\le.60d,\qquad
 0<\Lambda-r\le.765d .
\]
Dropping the negative square in \eqref{mixedestimate} now gives
$\phi\zeta\le(.765+.30r)d\le.939d<\phi$. This proves positive curvature at every
stationary neutral for the even channel.
\end{proof}

This establishes the curvature criterion used in the spectral
count in Section~\ref{sec:odd} and completes the proofs of the
results stated in the introduction.

\clearpage
\appendix
\section{Further consequences of the curvature estimate}\label{app:uniform}
The index argument uses only the sign of the curvature at each
stationary neutral mode. For odd jets we obtain two further results.
First, the normalized ratio $\zeta$ stays uniformly below one.
Second, we construct a negative subspace of maximal dimension
under the constraint imposed by the physical mode. This construction
requires only the pointwise curvature inequality.

\subsection{A uniform gap for odd jets}
For odd $n=2p+1$ with $p\ge2$ and labels satisfying
\eqref{selected}, the pointwise estimate in
Proposition~\ref{prop:curvature} admits the following uniform
strengthening. The normalization in \eqref{curv:id} is essential.

\begin{theorem}\label{main}
For both orientations, over all stationary neutrals with
\eqref{selected}, $s>1$, $0<b<1$ and $0<q<1$, the ratio defined
in \eqref{loss} and the convention following it satisfies
\[
 \sup\zeta<1,\qquad
 \zeta<.9999\quad\text{on the ordinary lower branches}.
\]
\end{theorem}
The uniform bound applies to the ratio $\zeta$. The prefactor
$2\Bres/(\delta^4\|f_x\|^2)$ in the expression for $\lambda_{j,ss}$
may vary from one contact to another.

\paragraph{Cases with explicit bounds.}
On the upper branches, $\zeta\le0$. On the ordinary lower branches,
Lemma~\ref{lem:mixedphase} and the estimate following its proof give
$\zeta<.9999$ for $1/2<q<\sqrt3/2$ and $\delta\ge.05$.
For $\delta\le.05$, Section~\ref{ord:small} gives the upper bound
$1.395/1.4$. No full-cell label is stationary for $q\ge\sqrt3/2$.

For $q\le1/2$ and $\delta\ge.05$, inequality \eqref{trans} with
$s<1.52$ gives $r<.93$. In the positive orientation
Section~\ref{cell:low} gives $\zeta<2r/(1+r)$. In the negative
orientation the determinant formula for the positive lobe gives
\[
 W_0-1\ge\operatorname{Tr}K
 \ge\frac{\delta}{s+1}\int_0^\pi\frac{t(\pi-t)}{\pi}\,\dd t
 >.032 .
\]
Here $K$ is the operator of Lemma~\ref{detlem}. Thus
$\phi-(1-r)>2(W_0-1)$ implies $w=(1-r)/\phi<.97$.
The bound $(1+w)(1+(1-w)/4)/2$ in Section~\ref{cell:low}
is increasing on this range and is below $.9999$ at $.97$.

\subsection{The four Fourier tests at their endpoints}
The scalar bounds in Section~\ref{wallall} already give uniform
gaps. For example, the last polynomial in Section~\ref{wall:poly}
and the corresponding denominator are both positive on a compact
interval. In the lower nine-jet interval with $k\ge.41$,
Section~\ref{wall:poly} gives the upper bound
\[
 \frac{6(.34)^2}{1+(.34)^2}\big(1.72-.34+.76(.34)^2\big)<.913.
\]
We now show that the four strict Fourier inequalities also give a
uniform bound on $\zeta$. Suppose, to the contrary, that
$\zeta\to1$ along a sequence of contacts in these cases. Passing
to a subsequence, we may assume that all contacts belong to one
row of the table below and that $q,s,b$ converge. Here $N,m$ are
the values along the sequence, and $q_0$ is the left endpoint
of the indicated interval. In the third row, $k=q^2-\delta/s$.
\[
\begin{array}{c|c|cc|c|c}
 n & q & N & m & \text{lower bound for }\delta
     &\ker G\text{ at }q_0\\ \hline
 5 &(4/5,1) &4&1&.085&\R e_4\\
 7 &(5/7,6/7] &5&1&.06&\R e_5\\
 9 &(2/3,7/9],\ k\le.41 &6&1&.034&\R e_6\\
 9 &(8/9,1)&8&2&.36&\R e_8
\end{array}
\]
In particular $s<1.52$ and $\delta$ stays bounded away from zero.

\paragraph{A singular velocity limit.}
Suppose $s\to1$. On the negative half-lobe, let $Y$ be the
solution with initial data $(0,1)$ at the interface, and set
$L=\pi/2$. Comparison with $-\partial_t^2-1$ gives $Y(t)\ge\sin t$.
Variation of constants then yields
\[
 \frac1{G_-}=Y(L)\ge 1+\delta\int_0^L
 \frac{\cos t\sin t}{s-\sin t}\,\dd t
 =1+\delta\left(s\log\frac{s}{s-1}-1\right)\longrightarrow\infty .
\]
With $c=\frac12\inf\delta>0$, the potential on the half-lobe is
bounded below by $-1+c$. Minimizing at fixed center value therefore
gives $d\ge\sqrt{1-c}\cot(\pi\sqrt{1-c}/2)>0$ for the center
diagonal entry. Since $u\ge1/\pi$, it follows that
$v=G_-^2/(2d)\to0$ and $r=v/u\to0$.

We use the response calculation in Section~\ref{high} up to the
point where the numerical bounds for large $q$ enter. For fixed
$p\ge2$, the slopes $\alpha_0,\gamma$ tend to zero by
Section~\ref{sec:exception}. Hence both weights and their complements
eventually exceed $1/3$. In the notation of Section~\ref{high},
$M=1-G_-\to1$ and $a/u\le1+r+\phi$. The same two
Cauchy--Schwarz inequalities, with $3$ in place of $2.02$, give
\[
 \frac{\dot v^2}{u\Bres}=O(G_-^2+r)\to0,\qquad
 \frac{(\dot O_++\dot O_-)^2}{u\Bres}=O(1).
\]
Stationarity gives
$(1+\alpha_0)\dot u+(1+\gamma)\dot v=\dot O_++\dot O_-$.
Hence $(\dot v-r\dot u)^2/(u\Bres)\to0$. As $\kap$ stays bounded,
\eqref{loss} contradicts $\zeta\to1$.

\paragraph{A regular velocity limit, possibly at a free resonance.}
Suppose now that the limit of $s$ exceeds one. The potentials $P$
converge uniformly and have a common positive lower bound. The
physical problems with zero values at the cuts remain coercive
even at $q=1$. Simplicity of the physical eigenvalue ensures
continuity of the mode and of the eigenvalue derivatives. By
coercivity, an $L^2$-normalized limiting mode cannot vanish at
every cut. We may therefore normalize the trace to have unit
length throughout. The physical response matrices and their
first two derivatives with respect to $\eta$ converge. It follows
that $\Bres=x^T\ddot{\mathsf H}x/2$ stays bounded even if the free
cut resolvent diverges. With this normalization, the lift satisfies
$\|f_x\|^2\to\|f_*\|^2>0$, and $\delta$ stays bounded away from
zero. Thus $\delta^4\|f_x\|^2\lambda_{j,ss}=2\Bres(1-\zeta)\to0$
by \eqref{curv:id}. Passing to the limit gives
\[
 \lambda_j=\lambda_{j,s}=\lambda_{j,ss}=0,\qquad
 \lambda_{j,\eta\eta}=\delta^4\lambda_{j,ss}
                         +2\delta^3\lambda_{j,s}=0 .
\]

These identities rule out both endpoints of the $b$-interval.
At $b=1$, we have $\lambda_{j,s}>0$ because the integrand
$(1+V)f_*^2/W^2$ is positive almost everywhere. At $b=0$, the
positive function $W$ solves $-W''-(V/W)W=0$. Writing $f_*=Ww$
gives
\[
 \ip{Q_{s,0}f_*}{f_*}
 =\int W^2\big(|w'|^2+(1-q^2)|w|^2\big)>0
\]
by the Dirichlet conditions, even if $q=1$.

\paragraph{Loss of a free direction.}
At the limit, take $Z,\Pi,C_Z$ as in Lemma~\ref{lem:constrained},
retaining the original parity. By \eqref{CZ:inertia}, the dimension
required in the lemma is
\[
 n^-(C_Z)=n^-(G)-n^{\le0}(Q)=m-\dim\ker G .
\]
Indeed, the number of nonpositive physical eigenvalues remains
$\lceil j/2\rceil$. The number of strictly negative free eigenvalues
drops by one precisely at $q=q_0$, where the eigenvalue of the
mode $e_N$ reaches zero. At all four right endpoints, the free
mode reaching zero has the opposite parity. The required dimensions
at the left endpoints are therefore $0,0,0,1$, in that order.

\paragraph{Passing the constrained spaces to the limit.}
At the limit, let $g=\delta(I+G)f=(b+V)Pf$. The last expression
shows that the corresponding normal vectors converge in $L^2$.
For the one-dimensional tests, pass to a subsequence along which
the bounded coefficient $\tau$ converges. For the three-mode test,
do the same for the two bounded coefficients $a,k$ defining the
plane in Section~\ref{wall:three}. This avoids division by a
limiting Fourier coefficient.

At a nonresonant limit, the last coordinates of the trial vectors
ensure that they retain their rank, and the vectors remain
orthogonal to $g$. The quadratic upper bounds are strictly negative
on the closed coefficient ranges, and the estimate following
\eqref{majorant} holds on the closed rectangle. On these vectors
the limiting form of $\C/\delta$ agrees with that of $C_Z$.

At a resonant limit in the first three rows, the zero subspace
suffices. In the last row, when $q=8/9$, retain only the vector
$(-a,1,0)$ in the ordered basis $e_4,e_6,e_8$. Its $e_8$ component
vanishes, so the form involves only the finite $4,6$ compression.
The estimate $X\ge.045$ persists in the limit. In every case we
obtain a strictly negative subspace $E_0\subset Z\cap g^\perp$ of
dimension $n^-(C_Z)$. Lemma~\ref{lem:constrained} now gives
$\lambda_{j,ss}>0$ at the limit, contradicting $\lambda_{j,ss}=0$.
This proves Theorem~\ref{main}.

\subsection{A negative subspace adapted to the physical mode}\label{app:subspace}
For the exceptional branch at small degrees, we selected a negative
subspace using bounds on the Fourier coefficients of the physical mode. We
now construct such a subspace for every odd-jet label in \eqref{selected},
including those on the ordinary and upper branches. The curvature estimate
determines its dimension without a Fourier cutoff.

We work on the half-channel $I$ with the parity conditions of
Section~\ref{small} and use the operator $\C$ from \eqref{Cfree}.
The operator $G$ is invertible on this half-channel. We denote the
restriction of the physical mode by $f$.

\paragraph{Decomposition at the cuts.}
Cut $I$ at $t_i=i\pi$, $1\le i\le p$. Let $G_D$ be the direct sum
of the free operators with Dirichlet conditions at the cuts and the
original conditions at the outer endpoints. Then $G_D>0$, since the
lowest kinetic eigenvalue on each piece is at least one. Let $Jx$
denote the continuous function solving $GJx=0$ on each open piece,
taking the values $x_i$ at the cuts and satisfying the original
endpoint conditions. Define $H_0$ by $x^TH_0x=G[Jx]$, where brackets
denote the quadratic form. Similarly, $H$ represents the minimum
of the form of $Q$ at the prescribed cut values. All adjoints are
taken with respect to the Euclidean and $L^2(I)$ inner products.

Put $\eta=-1/\delta$, $k=b+V$ and
\[
 L=G_D^{-1}+P^{-1}=G_D^{-1}+I-\eta k .
\]
Decomposing the form domain into free lifts and functions that
vanish at the cuts gives
\begin{equation}\label{split}
 G^{-1}=G_D^{-1}+JH_0^{-1}J^*,\qquad
 H=H_0+J^*L^{-1}J,\qquad
 \C/\delta=L+JH_0^{-1}J^* .
\end{equation}
The two summands are orthogonal with respect to the free form.
Since $G$ is invertible, the restriction of its form to the space
of lifts is nondegenerate. Hence $H_0$ is invertible, and solving
on each summand gives the first identity. For the second, the
physical lift $f_x$ satisfies $f_x=Jx-G_D^{-1}P f_x$, so
$P f_x=L^{-1}Jx$. Pairing $f_x$ with $Jx$ in the physical form
gives the identity. The operator $L^{-1}$ acts separately on each
piece, since
\[
 L^{-1}=P-P(G_D+P)^{-1}P .
\]

Normalize the trace $x$ of $f$ on the half-channel to have unit
length. Reflection with the prescribed parity followed by division
by $\sqrt2$ maps the half-channel trace space isometrically onto
the corresponding sector of the full matrix $\mathsf H$. The
reflected lift, divided by $\sqrt2$, likewise has the same norm as
the half-channel lift. With this normalization, $\ker H=\R x$
and $\Bres=x^T\ddot Hx/2$.

Differentiating \eqref{split} at fixed $b,q$ gives
\begin{align}
 g&=kL^{-1}Jx=kPf=\delta(I+G)f,\qquad
 y=\dot Hx=J^*L^{-1}g,\label{g}\\
 \Bres&=\ip{g}{L^{-1}g}>0,\qquad
 x^Ty=\dot F=0 .\notag
\end{align}
Let $H^\dagger$ be the inverse on $x^\perp$ extended by zero on
$\R x$. The derivative of the unit eigenvector is $-H^\dagger y$,
so $\ddot F=2\Bres-2y^TH^\dagger y$. Comparison with
\eqref{curv:id} gives $\zeta=y^TH^\dagger y/\Bres$.

\paragraph{A rank-one correction for the orthogonality constraint.}
Set
\begin{equation}\label{rdef}
 R=L^{-1}-\frac{(L^{-1}g)\otimes(L^{-1}g)}{\Bres},
 \qquad K=J^*RJ,\qquad T=I_p+K^{1/2}H_0^{-1}K^{1/2}.
\end{equation}
Here $(a\otimes a)h=a\ip{a}{h}$. The operator $R$ is nonnegative
and satisfies $Rg=0$ and $RLR=R$. To see that $K>0$, observe that
the kernel of $R$ is spanned by $g$, and $g$ cannot be a free lift.
Indeed, on the initial lobe,
\[
 g''(0)=2\sigma\delta^2 f'(0)/s^2\ne0,
\]
whereas the second derivative of every free lift vanishes there.

We use the negative eigenspace of the finite matrix $T$ to define
\begin{equation}\label{space}
 \boxed{\qquad \E=RJ K^{-1/2}\,\ran{\bf1}_{(-\infty,0)}(T).\qquad}
\end{equation}
The vector $h=RJK^{-1/2}z$ is orthogonal to $g$ and satisfies
$J^*h=K^{1/2}z$. Hence
\begin{equation}\label{congruence}
 \delta^{-1}\ip{\C h}{h}
   =\ip{Lh}{h}+(J^*h)^TH_0^{-1}(J^*h)=z^TTz .
\end{equation}
It remains to count the negative eigenvalues of $T$.

\begin{proposition}\label{count}
At every stationary neutral satisfying \eqref{selected},
the space \eqref{space} has dimension $m=(N-j)/2$ and is maximal
in dimension among strictly negative subspaces for $\C$ contained
in $g^\perp$. In particular
\[
 \dim\E=m,\quad \E\perp(I+G)f,\quad
 \ip{\C h}{h}<0\qquad(0\ne h\in\E).
\]
\end{proposition}
\begin{proof}
Writing $n^-$ and $n^{\le0}$ for strict and weak negative counts,
take the two Schur complements of
$\left(\begin{smallmatrix}H_0&K^{1/2}\\ K^{1/2}&-I_p\end{smallmatrix}\right)$.
Counting positive eigenvalues gives
\[
 n^-(T)=n^-(H_0)-n^{\le0}(H_0+K),\qquad
 H_0+K=H-yy^T/\Bres .
\]
The vector $x$ remains a zero. On $x^\perp$ the determinant of
$H-t yy^T/\Bres$ is the initial determinant times $1-t\zeta$.
As $t$ increases from zero to one, the weak negative count increases
by one exactly when $\zeta\ge1$. All eliminated interiors are positive.
In this parity the free strict count is $\lceil N/2\rceil$ and the
physical weak count is $\lceil j/2\rceil$. Indeed $N$ and $j$ have
the selected parity, and an integer $nq=N+1$ has the other parity.
Thus $n^-(H_0)-n^{\le0}(H)=m$.
It follows that $n^-(T)$ is $m$ for $\zeta<1$ and $m-1$ for
$\zeta\ge1$. Proposition~\ref{prop:curvature} and \eqref{curv:id}
give the first alternative. This step uses only pointwise curvature.
The map defining $\E$ is injective since $J^*h=K^{1/2}z$ in
\eqref{congruence}.

Finally every $h\in g^\perp$ splits uniquely as $RJ K^{-1}J^*h+h_0$
with $h_0\in g^\perp\cap\ker J^*$. The summands are orthogonal for
$\C$ by \eqref{split} and $RLh_0=h_0$. The second has positive form
$\delta\ip{Lh_0}{h_0}$. This proves maximality.
\end{proof}

\subsection{Finite Fourier approximation and the Pr\"ufer transformation}
Let the vectors $h_i$ form a basis of \eqref{space}, and let
$\Pi_M$ project onto the first $M$ free modes of the prescribed
parity. To preserve the constraint, set
\[
 h_{i,M}=\Pi_M h_i-
 \frac{\ip{\Pi_M h_i}{g}}{\|\Pi_M g\|^2}\Pi_M g .
\]
For sufficiently large $M$, these vectors are well defined, are
orthogonal to $g$ and converge to $h_i$ in $L^2$. Since $\C$ is
bounded, their Gram matrix for its quadratic form is then negative
definite. The cutoff may depend on the contact. The construction
in \eqref{space} itself requires no truncation.

\paragraph{The image in the Pr\"ufer variable.}
Choose $f'(0)>0$, set $T_I=n\pi/2$ and write
\[
 f=a\sin\theta,\qquad f'/q=a\cos\theta,\qquad
 a>0,\quad \theta(0)=0,\quad \rho(t)=qt-\theta(t).
\]
The equation gives $\theta'=q-P\sin^2\theta/q$. At each zero
of $f$, the phase crosses a multiple of $\pi$ with derivative
$q>0$. The nodal count and the boundary condition at $T_I$ thus
give $\theta(T_I)=j\pi/2$. It follows that $\rho$ is a strictly
increasing map from $[0,T_I]$ onto $[0,D]$, with
\[
 \rho'=P\sin^2\theta/q,\qquad D=(nq-j)\pi/2 .
\]
Its derivative vanishes at the zeros of $f$, which we treat separately.

For $h\in\E$ let $Y=G^{-1}h$, $z=QY$ and put
\[
 Z=Y\cos\theta-(Y'/q)\sin\theta,\qquad
 v=Y\sin\theta+(Y'/q)\cos\theta .
\]
We also write $Z$ for the resulting function of $\rho$. Primes
continue to denote derivatives with respect to $t$. Substituting
$Y''=(P-q^2)Y-z$ and $Y=Z\cos\theta+v\sin\theta$ gives
\[
 qZ'=\sin\theta\,(z-PZ\cos\theta),\qquad
 qv'=-q\rho' Z+(PY-z)\cos\theta.
\]
On every open interval where $f\ne0$ these equations imply
\[
 q\rho' Z_\rho^2=P(z/P-Z\cos\theta)^2,\qquad
 z^2/P-zY=q\rho'(Z_\rho^2-Z^2)-q(Zv)' .
\]
In particular
\[
 q\int_0^D |Z_\rho|^2\,\dd\rho
  =\int_I P(z/P-Z\cos\theta)^2\,\dd t<\infty .
\]
To justify this change of variables, first integrate over compact
subintervals of each nodal interval and then exhaust the interval.
The right-hand side is finite since $z\in L^2$, $P,P^{-1}$ are
bounded and $Y\in H^2$. Continuity of $Y,Y'$ and $\theta$ gives
matching traces, so the finitely many pieces define a single
$H^1(0,D)$ function. The common endpoint conditions on $Y,f$
give $Z(0)=Z(D)=0$ in the new variable. Hence $Z\in H^1_0(0,D)$.

Integrating the second identity and using $z=h+PY$ and the
vanishing of the boundary term, we obtain
\[
 q\int_0^D (Z_\rho^2-Z^2)\,\dd\rho
 =\int_I (h^2/P+hY)\,\dd t=\delta^{-1}\ip{\C h}{h}.
\]
By \eqref{congruence}, the map $h\mapsto Z$ is injective on $\E$.
Since $0<nq-N\le1$, we have $m\pi<D\le(m+1/2)\pi$. Hence exactly
$m$ Dirichlet eigenvalues of $-\partial_\rho^2-1$ are negative,
and the image is a negative subspace of maximal dimension whenever
$\zeta<1$.

\clearpage
\section*{Acknowledgments and declarations}
\addcontentsline{toc}{section}{Acknowledgments and declarations}

\paragraph{Funding.}
A.~C. was supported by the Austrian Science Fund (FWF)
[grant number \mbox{Z~387-N}].
Z.~L. was supported in part by the National Natural Science Foundation
of China (Grant No.~12494544).
H.~Z. was supported in part by the National Natural Science Foundation
of China (Grant Nos.~12471229 and~12622117) and the Natural Science
Foundation of Jiangsu Province, China (Grant No.~BK20250169).

\paragraph{Data availability.}
No external datasets were used. Section~\ref{diag:analytic} describes
how we computed the stability diagrams and the values in
Table~\ref{tab:checks}.

\paragraph{Computational assistance.}
The authors used OpenAI's ChatGPT and Codex to revise the structure
and exposition, locate primary sources, check citations, develop and
examine mathematical arguments, carry out numerical and symbolic
checks, and prepare the \LaTeX{} files. The authors take responsibility
for the final statements, proofs, computations, references~and~exposition.

\phantomsection

\end{document}